\documentclass[reqno,10pt]{amsart}
\usepackage{amsthm,amsfonts,amssymb,amsmath,latexsym,graphicx,xcolor}
\usepackage[margin=1.2in]{geometry}
\usepackage{hyperref}
\hypersetup{colorlinks=true,linkcolor=red!70!black,citecolor=blue!60!black,urlcolor=black}
\numberwithin{equation}{section}

\newtheorem{theorem}{Theorem}[section]
\newtheorem{lemma}[theorem]{Lemma}
\newtheorem{proposition}[theorem]{Proposition}
\newtheorem{corollary}[theorem]{Corollary}
\newtheorem{definition}[theorem]{Definition}
\newtheorem{remark}[theorem]{Remark}

\makeatletter
\newcommand{\labelitem}[2]{\item[#1]\phantomsection\protected@edef\@currentlabel{#1}\label{#2}}
\makeatother

\def\T{{\mathbb T}}
\def\R{{\mathbb R}}
\def\C{{\mathbb C}}
\def\Z{{\mathbb Z}}
\def\Cm{{\mathbb C}_-}
\def\eps{\varepsilon}
\def\vt{\vartheta}
\def\sgn{\mathrm{sgn}}
\def\Im{\mathrm{Im}\,}
\def\Re{\mathrm{Re}\,}
\def\HM{\mathrm{HM}}
\def\ED{\mathrm{ED}}

\def\HH{\mathcal H}
\def\pv{\mathrm{p.v.}}
\newcommand{\dc}{\mathfrak d_c}
\newcommand{\ds}{\mathfrak d_s}
\newcommand{\dcs}{\mathfrak d_{cs}}
\newcommand{\pc}{\mathfrak p_c}
\newcommand{\ps}{\mathfrak p_s}
\newcommand{\qs}{\mathfrak q_s}
\newcommand{\Dm}{\mathfrak D}
\newcommand{\Wc}{\mathcal W}

\newcommand{\CC}{\mathsf C}
\renewcommand{\SS}{\mathsf S}
\newcommand{\BBox}{\mathcal{BB}}
\newcommand{\germ}{{}_g\mathcal B_g}

\newcommand{\fn}{\mathfrak n}
\newcommand{\Jc}{\mathcal I}
\newcommand{\cE}{\mathcal E}
\newcommand{\cK}{\mathcal K}
\newcommand{\cC}{\mathcal C}

\newcommand{\Hs}{\mathfrak H}
\newcommand{\Hst}{\mathfrak H_{\mathfrak S}}

\begin{document}

\title[Small inhomogeneous steady states of Vlasov--HMF]{Stability and instability of small inhomogeneous steady states of the Vlasov--HMF model}

\author{Dongfen Bian}
\address{Beijing Institute of Technology}
\email{biandongfen@bit.edu.cn}
\author{Emmanuel Grenier}
\address{Chinese Academy of Sciences}
\email{emmanuelgrenier@amss.ac.cn}
\author{Wenrui Huang}
\address{Brown University}
\email{wenrui\_huang@brown.edu}
\author{Benoit Pausader}
\address{Brown University}
\email{benoit\_pausader@brown.edu}
\date{November 30, 2026}
\subjclass[2020]{35Q83, 35B35, 35B40, 35P25, 82C22}
\keywords{Vlasov-HMF model, inhomogeneous steady states, linear stability, Landau damping, dispersion relation, trapped particles}

\begin{abstract}
We study the linearized Vlasov-HMF (Hamiltonian mean-field) model, attractive or repulsive, around its inhomogeneous (so-called ``magnetized'') steady states. 

We first prove a complete linear stability theory for steady states of the attractive model with a monotone energy distribution, of any amplitude. We then consider the {small} inhomogeneous steady states which bifurcate from a marginally stable homogeneous equilibrium called the ``germ'', with no monotonicity assumption, and show that their stability is decided by the germ alone: they are spectrally unstable when the dielectric function of the germ vanishes in the lower half-plane, and linearly stable up to modulation otherwise. 

The proof follows the analysis of small BGK waves of the Vlasov-Poisson system in our earlier work, of which the present model is an exactly solvable toy-model. The singular expansion of the dispersion matrix at the trapping scale is expressed through two universal functions of the nonlinear pendulum
which are computed explicitly in terms of elliptic functions.
\end{abstract}

\maketitle
\setcounter{tocdepth}{1}
\tableofcontents

\section{Introduction}\label{SecIntro}

We consider the Vlasov--HMF (Hamiltonian mean-field) model on the torus $\T=\R/2\pi\Z$,
\begin{equation}\label{VHMF}
\partial_t\mu+\{\mu,\HH[\mu]\}=0,\qquad \HH[\mu]:=\frac{v^2}{2}-\phi[\mu](x),\qquad
\phi[\mu](x):=-\frac{\sigma}{\pi}\int_{\T\times\R}\cos(x-y)\,\mu(y,w)\,dy\,dw,
\end{equation}
where $\{f,g\}=\partial_xf\partial_vg-\partial_vf\partial_xg$, $\mu(x,v,t)\ge0$ is the distribution function and $\sigma\in\{-1,+1\}$ is the sign of the interaction.

The Vlasov-HMF model is the restriction of the one-dimensional Vlasov--Poisson system
\begin{equation}\label{VP}
\partial_t\mu+\{\mu,\HH\}=0,\qquad\HH=\frac{v^2}2-\phi,\qquad
\sigma\Delta\phi=\int_\R\mu\,dv-1,
\end{equation}
to its first Fourier mode. Indeed,
$$
\phi[\mu]= \sigma \Pi_1\Delta^{-1}\left(\int\mu\,dv-1\right)
$$  
where $\Pi_1$ is the orthogonal projection onto $\mathrm{Span}\{\cos x,\sin x\}$. Writing
\begin{equation}\label{DefMagn}
\CC[\mu]:=\frac1\pi\iint_{\T\times\R}\cos y\,\mu(y,w)\,dy\,dw,\qquad \SS[\mu]:=\frac1\pi\iint_{\T\times\R}\sin y\,\mu(y,w)\,dy\,dw,
\end{equation}
the potential is the trigonometric polynomial 
$$
\phi[\mu]=-\sigma(\CC[\mu]\cos x+\SS[\mu]\sin x),
$$
and the vector $(\CC[\mu],\SS[\mu])$ is called the \emph{magnetization}. The system \eqref{VHMF} is globally well-posed in any reasonable class since it is a transport equation by a smooth and divergence-free vector field. 
It is Hamiltonian and preserves the mass $\iint\mu$, the momentum $\iint v\mu$, the Casimir functionals $\iint\Psi(\mu)$ and the energy
\begin{equation}\label{DefEnergy}
\mathcal E[\mu]:=\iint_{\T\times\R}\frac{v^2}2\,\mu\,dx\,dv-\frac12\iint_{\T\times\R}\phi[\mu]\,\mu\,dx\,dv=\iint_{\T\times\R}\frac{v^2}2\,\mu\,dx\,dv+\frac{\pi\sigma}2\big(\CC[\mu]^2+\SS[\mu]^2\big),
\end{equation}
the interaction energy being negative in the attractive case. It is also invariant under translations, Galilean boosts and reflections (see Section~\ref{SecSymmetries}).

\medskip

The case $\sigma=-1$ is the attractive HMF model \cite{AntRuf,CDFR}, a standard toy model for self-gravitating systems and, more generally, for systems with long-range interactions \cite{Barre-Bouchet,BOY10,BOY11,Barre-Yamaguchi,BMY16,FR16,FHR21,FRS26,Orbital}.
It is the mean-field limit of $N$ particles on the circle, called ``rotators'', interacting through the pair potential $\sigma\cos(x_i-x_j)/N$.
It is the simplest Hamiltonian system with long-range interactions, and it has become the standard testing ground of the statistical mechanics and the kinetic theory of such systems (see the reviews \cite{CDR09,CDFR}). Its simplicity comes from the fact that the potential has a single Fourier mode: the mean field is described by the two numbers $(\CC,\SS)$, and each particle moves in the potential of a pendulum whose amplitude is set self-consistently by the whole distribution. 

For the attractive sign $\sigma=-1$, the model displays a second order phase transition \cite{AntRuf,CDR09}: the Maxwell--Boltzmann equilibrium is homogeneous above a critical temperature and \emph{magnetized}, $(\CC,\SS)\ne0$, below it, and the magnetized Maxwell--Boltzmann states $\alpha e^{-\beta\HH}$ are the equilibria of the low temperature phase. 

More generally, every nonnegative function of the energy $F(\HH)$ which satisfies the self-consistency condition \eqref{SC} below is a steady state of \eqref{VHMF}, and these inhomogeneous steady states are the \emph{quasi-stationary states} in which the $N$-body dynamics is trapped for times growing with $N$ \cite{Barre-Bouchet,CDR09,YBBDR04}.

\medskip

Mathematically, the homogeneous case is by now well understood, including nonlinear Landau damping in Sobolev regularity \cite{FR16}, whereas the Vlasov-Poisson system requires analytic or Gevrey regularity \cite{BMM,GNR,IPWWSharp,Villani,Bedrossian-echoes}. The inhomogeneous case is more delicate: the linearized operator is the transport along the orbits of the nonlinear pendulum, and the natural coordinates are the action-angle variables of the pendulum, which are singular both at the separatrix and at the bottom of the well. Linear damping around inhomogeneous states was studied in \cite{BOY10,BOY11,FHR21}, where algebraic decay rates for the magnetization are proved under a Penrose-type condition, and in \cite{FRS26} at the nonlinear level. 
Stability criteria were obtained in \cite{Barre-Yamaguchi,CC10,Orbital,Ogawa13}. These stability results concern energy distributions which are \emph{decreasing}, as the Maxwell--Boltzmann states are, and rely on this monotonicity. Without monotonicity, the general statements we are aware of are the growing mode of \cite{LLM20} when $\dc(0)<0$, and the expansion of the susceptibility near the critical point of \cite{OPY14} (see also \cite{OY12,PGNR12}). The states which bifurcate from a homogeneous equilibrium at the threshold of its instability, whose amplitude is the square of the growth rate (the \emph{trapping scaling} \cite{Crawford,delCastillo,BMY16,BMY20,OY14,OY15,YB26}), need not be monotone, and their stability was open.

We also refer to \cite{Despres,HM26,HRSS25,Weder26} for the linearized Vlasov--Poisson system around inhomogeneous equilibria, and to \cite{DFG18,Dietert16} for the partially locked states of the Kuramoto model, a one-harmonic mean-field model with a rotation invariance.

\medskip

The purpose of this paper is twofold. First, we give a complete description of the linear dynamics around a general inhomogeneous steady state $\mu_S=F(\HH)$ in terms of two explicit scalar functions of the Fourier--Laplace variable, the \emph{dispersion functions} $\dc(\theta)$ and $\ds(\theta)$ of the state (Section~\ref{SecDispersion}). A central observation is that
\begin{equation}\label{GoldstoneIntro}
\ds(0)=0\qquad\text{for every inhomogeneous steady state,}
\end{equation}
and more precisely $\ds$ vanishes to second order at $\theta=0$. The zero mode itself was noted in \cite{Ogawa13}, but the second-order vanishing and its consequences below seem to be new. This is the dispersive signature of the translation invariance of \eqref{VHMF} and of its Galilean invariance, which generate a two-dimensional Jordan block in the linearized dynamics (the translation mode $\partial_x\mu_S$ and the ``boost mode" $(\partial_v+t\partial_x)\mu_S$). As a consequence, the magnetization of a solution of the linearized equation does \emph{not} decay in general: 
it converges to a constant, or grows linearly in time, depending on the momentum and on the odd orbit averages of the initial perturbation. The correct notion of stability is thus the \emph{stability up to modulation}, in which the asymptotic state is a nearby steady state, translated and ``boosted". 

For steady states whose energy distribution is monotone, we prove in Theorem~\ref{ThmMonotone} that for $\dc(0)\ne0$, linear stability up to modulation holds if and only if $\dc(0)>0$, which is the criterion of  \cite{Barre-Yamaguchi,CC10,FHR21,Orbital,Ogawa13}.

\medskip

Second, and this is the main part of the paper, we study the \emph{small} inhomogeneous steady states, which bifurcate from a marginally stable homogeneous equilibrium, \emph{without any monotonicity assumption}. For these, the sign arguments break down, and the question is decided at the \emph{trapping scale} $\vert\theta\vert\simeq\sqrt\eps$, $\eps$ being the magnetization, where the trapped particles and the particles near the separatrix compete with the bulk of the distribution. 

Our main result, Theorem~\ref{ThmMain}, is that the stability of a small inhomogeneous steady state is determined on the homogeneous state it bifurcates from (the \emph{germ}): the state is spectrally and linearly unstable when the dielectric function of the germ vanishes somewhere in the open lower half-plane, and it is linearly stable up to modulation when it does not. 
This is the analogue, for the HMF model, of the main theorem of \cite{BGHP} on small BGK waves of \eqref{VP}.

The dispersion functions admit a singular expansion at the trapping scale $\sqrt\eps$,
\begin{equation}\label{TwoScaleIntro}
\mathfrak d_j(\theta)=\HM_\sigma[\mu_F](\theta)+\sigma\sqrt\eps\,F'(0)\Big[\mathfrak p_j\Big(\frac{\theta}{\sqrt\eps}\Big)-i\pi\frac{\theta}{\sqrt\eps}\Big]+O(\eps),\qquad j\in\{c,s\},
\end{equation}
in which $\HM_\sigma[\mu_F]$ is the dielectric function of the free part of the state and $\pc,\ps$ are two \emph{universal} functions of the nonlinear pendulum. The whole point is that $\pc$ and $\ps/\vt^2$ have no zero in the closed lower half-plane. 

Since the potential has a single harmonic, the Schur complement of \cite{BGHP} \emph{is} here the dispersion relation, and the whole analysis becomes explicit in terms of elliptic functions (Section~\ref{SecIdeas}, Appendix~\ref{AppPendulum}). We also treat the general one-well steady states, which are not even in $v$ and may carry a current. The dispersion matrix is then a full $2\times2$ matrix, and the result is similar (Theorem~\ref{ThmNonEven}).

\subsection{Homogeneous equilibria}\label{SecHomIntro}

A homogeneous profile $\mu_h(v)$ has zero magnetization and is a steady state of \eqref{VHMF} with $\phi\equiv0$. The linearization of \eqref{VHMF} at $\mu_h$ is 
$$
\partial_tf+v\partial_xf+\mu_h'(v)\partial_x\psi=0, \qquad \psi=\phi[f],
$$
and only the first Fourier mode of $f$ in $x$ is coupled to the field. The classical analysis of Landau \cite{Landau} and Penrose \cite{Pe} shows that the stability of $\mu_h$ is governed by the zeros of the \emph{dielectric function}
\begin{equation}\label{DefHM}
\HM_\sigma[\mu_h](\theta):=1-\sigma\int_\R\frac{\mu_h'(v)}{v+\theta}\,dv,\qquad\Im\theta<0,
\end{equation}
which is holomorphic in $\Cm:=\{\Im\theta<0\}$ and extends continuously to the real axis by the Plemelj formula,
\begin{equation}\label{DefHMreal}
\HM_\sigma[\mu_h](x)=1-\sigma\,\pv\!\!\int_\R\frac{\mu_h'(v)}{v+x}\,dv-i\pi\sigma\,\mu_h'(-x),\qquad x\in\R,
\end{equation}
as soon as the following norm of $\mu_h$  
\begin{equation}\label{DefED0norm}
\Vert\mu_h\Vert_{\ED_0}:=\Vert\langle v\rangle^2\mu_h'\Vert_{W^{1,\infty}(\R)}\approx \sup_{v\in\R}\langle v\rangle^2\big(\vert\mu_h'(v)\vert+\vert\mu_h''(v)\vert\big)
\end{equation}
is finite.

The mode $e^{i(x+\theta t)}$ is a solution of the linearized equation if and only if $\HM_\sigma[\mu_h](\theta)=0$, so that $\mu_h$ is spectrally unstable if $\HM_\sigma[\mu_h]$ vanishes in $\Cm$.
On the contrary, under the \emph{Penrose condition}
\begin{equation}\label{DefStableSet}
\mu_h\in\Hst:=\Bigl\{\mu_h:\ \HM_\sigma[\mu_h](\theta)\ne0\ \text{ and }\HM_\sigma[\check\mu_h](\theta)\ne0\ \text{ for all }\Im\theta\le0\Bigr\},\quad\check\mu_h(v):=\mu_h(-v),
\end{equation}
the field of every solution of the linearized equation is damped (see Proposition~\ref{PropStable} below for precise statements and \cite{FR16} for the nonlinear theory). 

Here $\HM_\sigma[\check\mu_h]$ is the dielectric function of the reflected mode $e^{i(-x+\theta t)}$. For even profiles, which are our main concern, $\HM_\sigma[\check\mu_h]=\HM_\sigma[\mu_h]$ and $\HM_\sigma[\mu_h](-\bar\theta)=\overline{\HM_\sigma[\mu_h](\theta)}$. We note that \eqref{DefHM} is the function $\HM[\mu_h](\xi,\theta)$ of \cite{BGHP} at $\xi=1$ when $\sigma=1$, and that for $\sigma=-1$ it is the function $1-\widehat K_{\mathcal C}$ of \cite{FHR21} at $M_0=0$, up to normalization.

\subsection{Inhomogeneous steady states}\label{SecSteadyIntro}
Since \eqref{VHMF} is invariant under translations, a steady state with nonzero magnetization may be centered, $\SS[\mu]=0$, and its potential is then $\phi[\mu]=-\sigma\CC[\mu]\cos x$. Since the dynamics only involves $\partial_x\phi$, we may add a constant to the potential and normalize it as
\begin{equation}\label{DefPsiEps}
\psi_\eps(x):=\eps(1+\cos x),\qquad\eps=-\sigma\CC[\mu]>0,\qquad \HH_\eps:=\frac{v^2}2-\psi_\eps(x),
\end{equation}
which is the Hamiltonian of the nonlinear pendulum, with its well at $x=0$ and its separatrix at $\HH_\eps=0$. The orbits of $\HH_\eps$ are the trapped orbits $\{\HH_\eps<0\}$, on which $v$ changes sign, and the two families of free orbits $\{\HH_\eps>0,\ \pm v>0\}$. 

A steady state which is constant on the trapped orbits and even in $v$ is a nonnegative function of the energy,
\begin{equation}\label{DefSteadyState}
\mu_S(x,v)=F(\HH_\eps(x,v)),\qquad F:[-2\eps,\infty)\to [0,\infty),
\end{equation}
and the self-consistency condition $\CC[\mu_S]=-\sigma\eps$ becomes, 
\begin{equation}\label{SC}
\eps=-\frac\sigma\pi\int_\T G[F]\big(\eps(1+\cos x)\big)\cos x\,dx 
\end{equation}
where
 $$
G[F](y):=\int_\R F(v^2/2-y)\,dv
$$
is called the ``Sagdeev potential''.

In the HMF literature \cite{AntRuf,Barre-Yamaguchi,FHR21}, with $\sigma=-1$, the number $\eps$ is called the magnetization $M_0$ of the state and \eqref{SC} is the self-consistency equation for $M_0$. 
Conversely, every nonnegative function $F$ for which \eqref{SC} holds defines a steady state. 

The general one-well steady state, constant on every orbit but not necessarily even in $v$, has the form $$
\mu_S=F(\HH_\eps)+\sgn(v) \widetilde{F}(\HH_\eps)\mathbf 1_{\HH_\eps>0}.
$$
Its odd part carries no density and does not enter \eqref{SC}, see Section~\ref{SecNonEven}. 

We call $F|_{(0,\infty)}$ the \emph{free part} and $F|_{[-2\eps,0)}$ the \emph{trapped part} of the energy distribution, and we write
\begin{equation}\label{DefMuF}
\mu_F(v):=F(v^2/2)
\end{equation}
for the homogeneous profile built from the free part.

The norm we use on energy distributions is
\begin{equation}\label{DefEDnorm}
\Vert F\Vert_{\ED(I)}:=\sup_{0\le a\le4}\big\Vert\langle e\rangle^{1+a}\partial_e^aF\big\Vert_{L^\infty(I)},
\end{equation}
which is the norm of \cite{BGHP}. In the case $I=(0,\infty)$ it controls the norm \eqref{DefED0norm} of $\mu_F$: $\Vert\mu_F\Vert_{\ED_0}\lesssim\Vert F\Vert_{\ED((0,\infty))}$, since $\mu_F'=vF'(v^2/2)$ and $\mu_F''=F'(v^2/2)+v^2F''(v^2/2)$. 

\subsection{The dispersion functions}\label{SecDispIntro}
Let $\mu_S=F(\HH_\eps)$ be a steady state with $\Vert F\Vert_{\ED([-2\eps,\infty))}<\infty$.
The linearization of \eqref{VHMF} at $\mu_S$ is
\begin{equation}\label{LVHMF}
\partial_tf+\{f,\HH_\eps\}-\{\mu_S,\psi\}=0,\qquad\psi=\phi[f]=-\sigma(\CC[f]\cos x+\SS[f]\sin x).
\end{equation}
Taking the Laplace transform in time of the magnetization $(\CC[f](t),\SS[f](t))$ of a solution leads (Proposition~\ref{PropDispersionRelation}) to the algebraic relation
\begin{equation}\label{AlgebraicIntro}
\begin{pmatrix}\dc(\theta)&0\\0&\ds(\theta)\end{pmatrix}\begin{pmatrix}\widehat{\CC}(\theta)\\ \widehat{\SS}(\theta)\end{pmatrix}=\begin{pmatrix}\widehat{\CC^o}(\theta)\\ \widehat{\SS^o}(\theta)\end{pmatrix},\qquad\Im\theta\ll-1,
\end{equation}
where $(\CC^o,\SS^o)(t)$ is the magnetization of $f_0\circ\Phi_\eps^{-t}$, the initial perturbation transported by the flow $\Phi_\eps^t$ of $\HH_\eps$. The dispersion functions $\dc(\theta)$ and $\ds(\theta)$ are explicit in terms of the orbits of the pendulum. On each orbit, parametrized by its energy $H$ and by an angle $\varphi\in\T$ in which the flow is the rotation at the frequency $\omega(H)$, let $X(\varphi,H)$ be the position of the particle and let
\begin{equation}\label{DefOrbitFourierIntro}
c_n(H):=\frac1{2\pi}\int_\T\cos X(\varphi,H)\,e^{-in\varphi}\,d\varphi,\qquad s_n(H):=\frac1{2\pi}\int_\T\sin X(\varphi,H)\,e^{-in\varphi}\,d\varphi,\qquad n\in\Z,
\end{equation}
be the Fourier coefficients of $\cos x$ and $\sin x$ along the orbit. Then, for $\Im\theta<0$,
\begin{equation}\label{DefDispIntro}
\begin{split}
\dc(\theta)&=1+4\sigma\sum_{n\ge1}\int_{\mathfrak M}F'(H)\,\vert c_n(H)\vert^2\,\frac{n^2\omega(H)^2}{\theta^2-n^2\omega(H)^2}\,\frac{dH}{\omega(H)},\\
\ds(\theta)&=1+4\sigma\sum_{n\ge1}\int_{\mathfrak M}F'(H)\,\vert s_n(H)\vert^2\,\frac{n^2\omega(H)^2}{\theta^2-n^2\omega(H)^2}\,\frac{dH}{\omega(H)},
\end{split}
\end{equation}
where $\int_{\mathfrak M}\cdots\frac{dH}{\omega}$ denotes the integral over the three families of orbits, see \eqref{DefOrbitSpace}. 
Since $dx\,dv=d\varphi\,dH/\omega$, this is nothing but an integral over phase space. 

In the words of \cite{BGHP}, $\dc$ is the dispersion function of the odd sector (odd electric field, potential proportional to $\cos x$: it governs the {amplitude} of the wave) and $\ds$ that of the even sector (potential proportional to $\sin x$: it governs its {position}).
In the words of \cite{FHR21}, $\dc=1-\widehat K_{\mathcal C}$ and $\ds=1-\widehat K_{\mathcal S}$.

Both functions are holomorphic in $\Cm$, continuous up to the real axis, tend to $1$ at infinity, and satisfy $\mathfrak d_j(-\bar\theta)=\overline{\mathfrak d_j(\theta)}$. At $\theta=0$,
\begin{equation}\label{StaticIntro}
\ds(0)=0,\qquad\dc(0)=1-\frac\sigma\pi\iint_{\T\times\R}F'(\HH_\eps)\cos x\,\big[\cos x-\langle\cos x\rangle_{\HH_\eps}\big]\,dx\,dv,
\end{equation}
where $\langle\cos x\rangle_H=c_0(H)$ is the average of $\cos x$ along the orbit of energy $H$. The first identity is \eqref{GoldstoneIntro}, a consequence of the translation invariance (Lemma~\ref{LemGoldstone}). The second is the static dielectric constant of the amplitude channel, which appears in the stability criteria of \cite{Barre-Yamaguchi,CC10,FHR21,Orbital,Ogawa13}.

As for homogeneous states, the state is spectrally unstable if and only if $\dc$ or $\ds$ vanishes in $\Cm$ (Proposition~\ref{PropGrowingMode}): a zero $\theta_*$ gives rise to a growing mode $e^{i\theta_*t}(f_*,\psi_*)$. The stable case is more subtle, because of the double zero of $\ds$ at the origin, and requires the modulation theory of Section~\ref{SecModulation}, which we now describe.

\subsection{Linear stability up to modulation}\label{SecStabIntro}

The manifold of steady states near $\mu_S$ is infinite-dimensio\-nal: any perturbation $(F,\eps)\mapsto(F+\delta F,\eps+\delta\eps)$ compatible with \eqref{SC} gives a new steady state, and so do the translates of $\mu_S$. The tangent vectors to this manifold at $\mu_S$ are time-independent solutions of \eqref{LVHMF}. Together with the Galilean boost $(\partial_v+t\partial_x)\mu_S$ and the stationary directions $\sgn(v)g(\HH_\eps)\mathbf 1_{\HH_\eps>0}$ with zero density (which are tangent to the manifold of one-well steady states of Section~\ref{SecNonEven}), they form the generalized kernel of the linearized dynamics, and they have to be removed from the initial data before any decay can take place. 

We thus say that $\mu_S$ is \emph{linearly stable up to modulation} if every solution $f$ of \eqref{LVHMF} with $\langle v\rangle^3f_0\in L^\infty(\T\times\R)$  decomposes as
\begin{equation}\label{Decomposition}
f=f^{st}+f^{odd}+f^{gal}+f^{dyn},
\end{equation}
where
\begin{itemize}
\item $f^{st}=g(\HH_\eps)-aF'(\HH_\eps)\cos x$ is a time-independent solution of \eqref{LVHMF}, with potential $\psi^{st}=a\cos x$, where $(g,a)$ satisfies the linearized self-consistency condition \eqref{TangentConstraint} and it is tangent to the manifold of steady states \eqref{DefSteadyState} at $\mu_S$;

\item $f^{odd}=\sgn(v)\,\tilde g(\HH_\eps)\mathbf 1_{\HH_\eps>0}$ is a time-independent solution of \eqref{LVHMF} with zero density and zero potential; it vanishes when $f_0$ is even in $v$;
\item $f^{gal}=\big[\alpha\partial_x+\beta(\partial_v+t\partial_x)\big]\mu_S$ is the Galilean part, with potential $\psi^{gal}=(\alpha+\beta t)\partial_x\psi_\eps$; the coefficient $\beta$ vanishes when $f_0$ is even in $v$;
\item $f^{dyn}$ is a solution of \eqref{LVHMF} whose magnetization is square integrable in time:
\begin{equation}\label{Damping}
\int_0^\infty\Big(\vert\CC[f^{dyn}](t)\vert^2+\vert\SS[f^{dyn}](t)\vert^2\Big)\,dt<\infty .
\end{equation}
\end{itemize}
The decomposition is unique and explicit (Theorem~\ref{ThmModulation}): $g$, $\tilde g$, $a$, $\alpha$, $\beta$ are given by the averages of $f_0$ along the orbits of the pendulum and by its momentum, see \eqref{ModulationFormulas}. In particular, the magnetization of the solution is
\begin{equation}\label{MagnetizationAsymptotics}
\big(\CC[f],\SS[f]\big)(t)=\big(-\sigma a,\ \sigma\eps(\alpha+\beta t)\big)+\big(\CC[f^{dyn}],\SS[f^{dyn}]\big)(t).
\end{equation}
The last term is in $L^2(0,\infty)$: in the $L^2$ sense, the magnetization of the perturbation converges to $(-\sigma a,\sigma\eps\alpha)$ when $\beta=0$ (for instance for data even in $v$) and grows linearly in time otherwise. The bound \eqref{Damping} is a mild form of decay. Under additional regularity of $f_0$, it upgrades to pointwise algebraic decay, as proved for even data in \cite{FHR21} (see Remark~\ref{RemPointwise}).

\subsection{Main results}\label{SecMainIntro}
Our first result concerns steady states of arbitrary magnetization whose energy distribution is monotone, which is the setting of \cite{FHR21}.

\begin{theorem}[Monotone steady states]\label{ThmMonotone}
Let $\sigma = -1$.
Let $\mu_S=F(\HH_\eps)$ be a steady state of \eqref{VHMF} with $\eps>0$, $\Vert F\Vert_{\ED([-2\eps,\infty))}<\infty$ (the norm \eqref{DefEDnorm}), and
\begin{equation}\label{Monotone}
 F'(e)<0\qquad\text{for all }e\ge-2\eps.
\end{equation}
Then $\ds$ does not vanish on $\{\Im\theta\le0\}\setminus\{0\}$, $\dc$ does not vanish on $\{\Im\theta\le0\}\setminus i\R_-$, where $i\R_-=\{-i\beta:\beta\ge0\}$ is the closed negative imaginary axis, and
\begin{enumerate}
\item[(i)] if $\dc(0)>0$, then $\dc$ does not vanish on $\{\Im\theta\le0\}$, and $\mu_S$ is linearly stable up to modulation;
\item[(ii)] if $\dc(0)<0$, then $\dc(-i\beta_*)=0$ for some $\beta_*>0$, and $\mu_S$ is spectrally and linearly unstable: \eqref{LVHMF} has a solution $e^{\beta_*t}(f_*,\psi_*)$ with $\psi_*=\cos x$.
\end{enumerate}
\end{theorem}

The main novelty here is (i), for general perturbations. For perturbations which are even in $x$, the damping in (i) was proved in \cite{FHR21}, with pointwise algebraic rates. For odd perturbations, the Goldstone identity $\ds(0)=0$ rules out a Penrose condition in the sine channel, and Theorem~\ref{ThmMonotone} completes the picture: the double zero of $\ds$ at the origin only produces the modulation of the steady state. The condition $\dc(0)>0$ is the criterion of \cite{CC10,Ogawa13}, in the form of \cite[Definition 2.7]{FHR21}; it is satisfied, for instance, by the magnetized Maxwell-Boltzmann states of the attractive model \cite[Proposition 6.5]{FHR21}, see Appendix~\ref{AppExamples}. For $\sigma=-1$ the growing mode of (ii) is in \cite{LLM20}. For $\sigma=1$, there are no steady states with $F^\prime<0$.

\medskip

Our main result concerns the \emph{small} inhomogeneous steady states, for which no monotonicity is assumed. These are the steady states lying in a neighbourhood of a homogeneous equilibrium. As in \cite[Lemma 1.1]{BGHP}, such an equilibrium is necessarily \emph{marginal} in the sense that $\HM_\sigma[\mu_0](0)=0$ (Lemma~\ref{LemGermsHMF}), and we restrict our attention to the generic ones.

\begin{definition}[Generic bifurcation germs]\label{DefGerm}
An even nonnegative homogeneous profile $\mu_0(v)=F_0(v^2/2)$ is a {generic bifurcation germ} for \eqref{VHMF} and we write $\mu_0\in\germ$, if
\begin{enumerate}
\labelitem{(G1)}{G1} (marginality) $\HM_\sigma[\mu_0](0)=0$, that is 
$$
\sigma\int_\R F_0'(v^2/2)\,dv=1;
$$
\labelitem{(G2)}{G2} (nondegeneracy) $F_0'(0)=\mu_0''(0)\ne0$;
\labelitem{(G3)}{G3} (no other neutral mode) $\HM_\sigma[\mu_0](\theta)\ne0$ for every $\theta\in\R\setminus\{0\}$;
\labelitem{(G4)}{G4} (regularity and decay) $\Vert\mu_0\Vert_{\ED}:=\Vert F_0\Vert_{\ED([0,\infty))}<\infty$, with the norm \eqref{DefEDnorm}.
\end{enumerate}
\end{definition}

In contrast with the Vlasov--Poisson case, the marginal mode is necessarily the first one, since the potential has only one harmonic. In particular there is no analogue of the waves with several wells per period.
We now define small neighborhoods of $\mu_0$, called ``boxes".

\begin{definition}[The $\eps_0$-small box]\label{DefBox}
Let $\mu_0\in\germ$. A steady state $\mu_S=F(\HH_\eps)$ belongs to the box $\BBox_{\eps_0}(\mu_0)$ if
\begin{enumerate}

\labelitem{(B1)}{B1} (free part close to the germ) $\Vert\mu_F-\mu_0\Vert_{\ED_0}\le\eps_0$;

\labelitem{(B2)}{B2} (small magnetization) $0<\eps\le\eps_0$;

\labelitem{(B3)}{B3} (uniform bounds) $\Vert F\Vert_{\ED([-2\eps,\infty))}\le2\Vert\mu_0\Vert_{\ED}$.
\end{enumerate}
\end{definition}

\begin{figure}[ht]
\centering
\includegraphics[width=\textwidth]{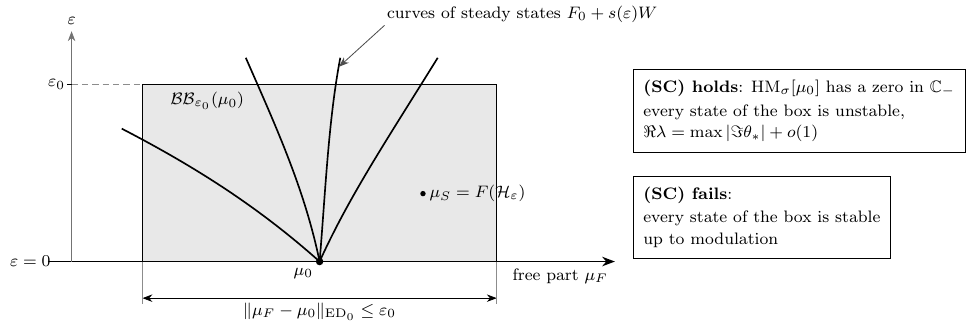}
\caption{The box $\BBox_{\eps_0}(\mu_0)$ of a germ $\mu_0\in\germ$ and the alternative of Theorem~\ref{ThmMain}. All the steady states of the box, whatever their trapped part, are stable up to modulation or unstable together: the germ alone decides, through \eqref{SCcond}. The curves are those of Proposition~\ref{PropCurves}.}
\label{FigBox}
\end{figure}

Every small box is nonempty, and in fact contains many curves of steady states bifurcating from $\mu_0$ (Proposition~\ref{PropCurves} and Figure~\ref{FigBox}). Given $\mu_0\in\germ$ we define the spectral condition
\begin{equation}\label{SCcond}\tag{\bf SC}
\exists\,\theta_*\in\Cm:\qquad\HM_\sigma[\mu_0](\theta_*)=0 .
\end{equation}

\begin{theorem}[Small inhomogeneous steady states]\label{ThmMain}
Let $\mu_0\in\germ$. There exists $\eps_1=\eps_1(\mu_0)>0$ such that for every $\eps_0\le\eps_1$ and every steady state $\mu_S=F(\HH_\eps)\in\BBox_{\eps_0}(\mu_0)$:
\begin{enumerate}
\labelitem{\bf(I)}{I} {\bf Instability.} If \eqref{SCcond} holds, then $\mu_S$ is spectrally and linearly unstable: \eqref{LVHMF} has a solution $e^{\lambda t}(f_*,\psi_*)$ with $\Re\lambda>0$ and
\begin{equation}\label{GrowthRate}
\Re\lambda=\max\Bigl\{\vert\Im\theta_*\vert:\ \HM_\sigma[\mu_0](\theta_*)=0,\ \theta_*\in\Cm\Bigr\}+o(1)\qquad(\eps_0\to0).
\end{equation}
\labelitem{\bf(S)}{S} {\bf Stability up to modulation.} If \eqref{SCcond} fails, then $\mu_S$ is linearly stable up to modulation, and the dynamical part of \eqref{Decomposition} satisfies
\begin{equation}\label{DampingQuant}
\int_0^\infty\Big(\vert\CC[f^{dyn}](t)\vert^2+\vert\SS[f^{dyn}](t)\vert^2\Big)\,dt\le C(\mu_0)\,\eps^{-1}\Vert w\Vert_{L^2(\T\times\R)}^2,
\end{equation}
where $w=f^{dyn}(0)$ is the well-prepared part of the data \eqref{ModulationFormulas}.
\end{enumerate}
\end{theorem}

The alternative is exhaustive: the only configuration it would miss is a real zero of $\HM_\sigma[\mu_0]$ other than $\theta=0$, which \ref{G3} forbids. The trapped part of the energy distribution is invisible to the criterion, within the regularity class \ref{B3}: a wave with a given free part is stable or unstable regardless of what happens inside the separatrix. 

For even profiles the zeros of $\HM_\sigma[\mu_0]$ come in pairs $\theta_*,-\bar\theta_*$, and counting them gives the following sign criterion, which extends \cite[Corollary 2.2]{BGHP}.

\begin{corollary}[The sign criterion]\label{CorSign}
Let $\mu_0=F_0(v^2/2)\in\germ$ and $\eps_0\le\eps_1(\mu_0)$. The number $N$ of zeros of $\HM_\sigma[\mu_0]$ in $\Cm$, counted with multiplicity, is odd if and only if $\sigma F_0'(0)<0$. In particular:
\begin{enumerate}
\item[(i)] if $\sigma F_0'(0)<0$, every steady state of $\BBox_{\eps_0}(\mu_0)$ is linearly and spectrally unstable;
\item[(ii)] if $\sigma F_0'(0)>0$, the steady states of $\BBox_{\eps_0}(\mu_0)$ are linearly stable up to modulation if and only if $N=0$;
\item[(iii)] if $\sigma=+1$, $F_0\ge0$ and $F_0'$ has at most two sign changes on $(0,\infty)$, or if $\sigma=-1$ and $F_0'$ has at most one sign change on $(0,\infty)$, then $N\le1$, and the steady states of $\BBox_{\eps_0}(\mu_0)$ are stable if $\sigma F_0'(0)>0$ and unstable if $\sigma F_0'(0)<0$.
\end{enumerate}
\end{corollary}

Note that, for the attractive model $\sigma=-1$, if $F_0'<0$ on $[0,\infty)$, all the small magnetized states near $\mu_0$ are stable up to modulation, while if $F_0'(0)>0$ (a ``dimple'' at $v=0$) they are all unstable. On the other hand, an attractive germ with $F_0'(0)<0$ and two sign changes of $F_0'$ (a decreasing profile with two symmetric bumps in the tails) can have $N=2$, in which case the steady states near it are unstable (Appendix~\ref{SecUnstableGerms}).

The last assertion of the Corollary for decreasing profiles is consistent with Theorem~\ref{ThmMonotone}, but it is not implied by it: a small state in the box of a decreasing germ need not be monotone inside the separatrix, and \ref{B3} does not control the sign of $F'$ there. Conversely, Theorem~\ref{ThmMain} contains the small magnetization limit of Theorem~\ref{ThmMonotone}, since $\dc(0)=\kappa\,\sigma\sqrt\eps F'(0)+O(\eps)$ with $\kappa>0$ (Proposition~\ref{PropTwoScale}). Every branch of magnetized states bifurcating from a decreasing germ is therefore stable near its tip, see Appendix~\ref{AppExamples} for the Maxwell-Boltzmann branch. We refer to Section~\ref{VPtoVHMF} for the relation with the Vlasov-Poisson system and to Appendix~\ref{AppExamples} for examples of germs with $\sigma F_0'(0)>0$ which satisfy \eqref{SCcond}, so that both halves of the alternative occur in each model.

\medskip

The proof of Theorem~\ref{ThmMain} rests on the expansion \eqref{TwoScaleIntro}, which we now state precisely. Let 
$$
h=\frac{w^2}{2}-(1+\cos x)
$$ 
be the normalized pendulum. All the orbit quantities of $\HH_\eps$ are obtained from those of $h$ by the scaling $H=\eps h$, $\omega=\sqrt\eps\,\Omega$ (see Section~\ref{SecPendulum}). For $j\in\{c,s\}$, we define the universal weights and functions
\begin{equation}\label{DefUniversalIntro}
\begin{gathered}
W_j(r):=\sum_{n\ge1}\frac1n\sum_{\sharp}\Big[\vert b^j_n(h)\vert^2\,\vert D(\Omega)\vert\Big]_{\Omega=r/n}\ ,\qquad b^c_n=c_n,\ b^s_n=s_n,\qquad D(\Omega):=\frac1\Omega\frac{dh}{d\Omega},\\
\ps(\vt):=4\int_0^\infty W_s(r)\frac{\vt^2}{\vt^2-r^2}\,dr,\quad
\pc(\vt):=\kappa+4\int_0^\infty W_c(r)\frac{\vt^2}{\vt^2-r^2}\,dr,\quad\kappa:=2\int_{\mathfrak M}\vert c_0(h)\vert^2\,\frac{dh}{\Omega(h)},
\end{gathered}
\end{equation}
where the sum over $\sharp$ runs over the three families of orbits of $h$ (the two free families giving equal contributions, whence the factor $2$ in \eqref{DefWeights}), and $D$ is the density of orbits in the frequency variable. These are the functions $m_e=\ps$, $m_o=\pc$ of \cite{BGHP}, in the normalization in which the scalars are $\sqrt\eps\,\partial_eF(0)\,\mathfrak p_j$. They are holomorphic in $\Cm$, continuous up to the real axis, $\ps(\vt)=\vt^2\qs(\vt)$ with $\qs$ continuous on $\{\Im\vt\le0\}$, and $\mathfrak p_j(\vt)-i\pi\vt\to0$ as $\vert\vt\vert\to\infty$ in $\{\Im\vt\le0\}$. Their numerical values at the origin are (Appendix~\ref{AppPendulum})
\begin{equation}\label{NumericalConstants}
\kappa=\pc(0)=1.6454\ldots,\qquad\qs(0)=-4\int_0^\infty\frac{W_s(r)}{r^2}\,dr=-6.1715\ldots,
\end{equation}
which coincide with the constants of \cite{BGHP}.
 See Remark~\ref{RemUniversalBGHP} for more details.

\begin{theorem}[Two-scale expansion of the dispersion functions]\label{ThmTwoScale}
Let $\mu_0\in\germ$. There exist $\eps_*>0$ and $C$, depending only on $\mu_0$, such that for every $\eps_0\le\eps_*$ and every $\mu_S=F(\HH_\eps)\in\BBox_{\eps_0}(\mu_0)$, with $\vt:=\theta/\sqrt\eps$:
\begin{enumerate}
\item[(i)] for all $\Im\theta\le0$ and $j\in\{c,s\}$,
\begin{equation}\label{TwoScaleUniform}
\Big\vert\mathfrak d_j(\theta)-\HM_\sigma[\mu_F](\theta)-\sigma\sqrt\eps\,F'(0)\big[\mathfrak p_j(\vt)-i\pi\vt\big]\Big\vert\le C\eps,
\end{equation}
and in particular,
\begin{equation}\sup_{\Im\theta\le0}\vert\mathfrak d_j(\theta)-\HM_\sigma[\mu_F](\theta)\vert\le C\sqrt\eps ;
\end{equation}
\item[(ii)] $\ds(0)=0$, $\dc(0)=\kappa\sigma\sqrt\eps F'(0)+O(\eps)$, and, for every $K\ge1$ and all $\vert\vt\vert\le K$, $\Im\vt\le0$,
\begin{equation}\label{TwoScaleSoft}
\mathfrak d_j(\sqrt\eps\,\vt)=\mathfrak d_j(0)+\sigma\sqrt\eps\,F'(0)\big[\mathfrak p_j(\vt)-\mathfrak p_j(0)\big]+O_K\big(\eps\min\{\vert\vt\vert^2,1\}\big);
\end{equation}
\item[(iii)] (coercivity of the universal functions) for every $K\ge1$ there is $c_K>0$ such that, for $\vert\vt\vert\le K$ and $\Im\vt\le0$,
\begin{equation}\label{CoercivityIntro}
\vert\ps(\vt)\vert\ge c_K\min\{\vert\vt\vert^2,1\},\qquad\vert\pc(\vt)\vert\ge c_K .
\end{equation}
\end{enumerate}
\end{theorem}

Theorem~\ref{ThmTwoScale} (iii) is the heart of our approach: it says that the trapped particles never produce a growing mode at the trapping scale, for either sign of $F'(0)$ and either sign of the interaction. It holds because the imaginary parts of $\qs$ and $\pc$ have, off the imaginary axis, the sign of $\Re\vt$, while on the imaginary axis $\qs<0<\pc$ (Proposition~\ref{PropCoercivity}). The whole spectral question is then decided at $\vert\theta\vert\simeq1$, by the germ.

Finally, the general one-well steady states $\mu_S=F(\HH_\eps)+\sgn(v)\widetilde F(\HH_\eps)\mathbf 1_{\HH_\eps>0}$ bifurcate from general (non-even) homogeneous profiles, at a possibly nonzero phase velocity. After a Galilean boost they are at rest, and the following holds (see Section~\ref{SecNonEven} for the definitions).

\begin{theorem}[Non-even steady states]\label{ThmNonEven}
Let 
$$
\mu_0=F_0(v^2/2)+\sgn(v) \widetilde F_0(v^2/2)
$$
be a generic bifurcation germ in the sense of Definition~\ref{DefGermAsym}, in the frame where its phase velocity vanishes, and let $\BBox_{\eps_0}(\mu_0)$ be the box of Definition~\ref{DefBoxAsym}. 

Then the alternative \ref{I}/\ref{S} of Theorem~\ref{ThmMain} holds for every steady state of $\BBox_{\eps_0}(\mu_0)$, $\eps_0\le\eps_1(\mu_0)$, where \eqref{SCcond} may be read on $\HM_\sigma[\mu_0]$ or on $\HM_\sigma[\check\mu_0]$ indifferently (their zeros are reflections of each other through the imaginary axis), and where in \ref{S} the centering of the wave drifts: the decomposition \eqref{Decomposition} holds with the Galilean part 
$$
f^{gal}=[(\alpha+\alpha(t))\partial_x+\beta(\partial_v+t\partial_x)]\mu_S, \quad \alpha(0)=0, \quad \vert\alpha(t)\vert\lesssim \varepsilon^{-1}\|w\|_{L^2} \sqrt t,
$$
and with $f^{gal}+f^{dyn}$ (rather than $f^{dyn}$ alone) a solution of \eqref{LVHMF}, the magnetization of $f^{dyn}$ being square integrable in time. The drift $\alpha(t)$ is given by \eqref{DefDrift} (see Section~\ref{SecAsymProof}).
\end{theorem}

The dispersion matrix of a non-even state is a full $2\times2$ matrix, whose off-diagonal entries are $\pm\dcs(\theta)$ with 
$$
\dcs(\theta)=i\sigma\tilde c\,\theta+O\Bigl((\sqrt\eps\,\vert\log\eps\vert+\vert\theta\vert)\vert\theta\vert\Bigr),
\qquad
\tilde c=\int_0^\infty \tilde{F}^\prime(e)e^{-1}de.
$$ 
At the trapping scale its determinant is
\begin{equation}\label{DetIntro}
\det\Dm(\sqrt\eps\vt)=\eps\,\vt^2\Big[F'(0)^2\,\qs(\vt)\,\pc(\vt)-\tilde c^{\,2}\Big]+O\big(\eps^{3/2}\vert\log\eps\vert\,\vert\vt\vert^2\langle\vt\rangle^2\big),
\end{equation}
and the bracket has no zero in $\{\Im\vt\le0\}$ for $F^\prime(0)\neq 0$ and every real $\widetilde{c}$ (Proposition~\ref{PropBracket}). For the corresponding expansion of the Schur determinant, see  \cite[(D.47)]{BGHP}. 

\subsection{Relation with the Vlasov-Poisson system, and strategy of the proof}\label{SecIdeas}

\subsubsection*{From the Vlasov--Poisson system to the HMF model}\label{VPtoVHMF}
Near a marginally stable homogeneous equilibrium, the Vlasov--Poisson dynamics reduces, at the trapping scale, to a single-wave model of Hamiltonian mean-field type \cite{Balmforth-Morrison-Thiffeault,Crawford,delCastillo,Crawford-Jayaraman,ONeil-Winfrey-Malmberg,TMM94}, whose stationary states are analogues of the small BGK waves \cite{BGK}. Earlier mathematical results on periodic BGK waves include the instability results of \cite{GuoStrauss,LinUnstab,Lin05}, the existence of small BGK waves arbitrarily close to homogeneous states in low regularity \cite{LZ2011}, and the stable waves of \cite{GuoLin}. The main theorem of \cite{BGHP} is the alternative of Theorem~\ref{ThmMain} for the small BGK waves of \eqref{VP}: a wave bifurcating from a generic germ $\mu_0$ is spectrally and linearly unstable if the dielectric function of $\mu_0$ vanishes in the open lower half-plane at some wave number, and linearly stable up to modulation otherwise. 
Its proof relies on 

\begin{itemize}
    \item a dispersion \emph{operator} $\mathbf M(\theta)$ on $L^2(\T)$, which couples all the harmonics of the potential,
    
    \item the comparison of $\mathbf M(\theta)$ with the homogeneous dispersion operator away from the trapping scale,
    
    \item at the trapping scale, a Schur complement of $\mathbf M(\sqrt\eps\vt)$ on the two-dimensional reduced subspace spanned by the first harmonics, whose entries are, to leading order, $\sqrt\eps\,\partial_eF(0)$ times two functions $m_e$ and $m_o$ \cite[(6.11)]{BGHP}, built on the trajectories of the wave, which are close to those of the pendulum,
    
    \item the proof that $m_o$ and $m_e/\vartheta^2$ have no zero in the closed lower half-plane,
    
    \item a modulation theory which removes from the data the directions tangent to the manifold of BGK waves and the Galilean modes, the manifold being parametrized, through an Abel inversion, by the free part of the energy distribution and the potential. 
    \end{itemize}

In the HMF model the potential has only one harmonic, the trajectories of the particles are \emph{exactly} those of the pendulum $\HH_\eps$, and the whole structure collapses onto the reduced subspace: the dispersion operator is the $2\times2$ matrix $\mathrm{diag}(\dc,\ds)$, the Schur complement {\it is} the dispersion relation, and $\pc$ and $\ps$ are the pendulum counterparts of $m_o$ and $m_e$ (Remark~\ref{RemUniversalBGHP}). There is no coupling of the modes $\pm 1$ to the modes $|\xi|\geq 2$ and only the modes $\xi=\pm 1$ enter the Penrose condition. We also do not need the Abel inversion or the elliptic operator $-\partial_x^2+\Pi_{\geq 1}G^\prime (\phi)$ of \cite[Proposition 4.4]{BGHP}. The transition region $K\sqrt{\varepsilon}\leq |\theta|\leq r_0$ in \cite{BGHP} needs no separate estimate here (Lemma~\ref{LemLowerBounds}).

In the HMF model the trapped part of the energy distribution is a free parameter, subject to the single scalar equation \eqref{SC}. The elliptic operator is replaced by the number 
$$
\Lambda_F=1-\frac\sigma\pi\iint F'(\HH_\eps)\cos^2x\,dxdv=O(\eps^2),
$$ 
(cf Lemma~\ref{LemBox}). The modulation theory of \cite[Section 7]{BGHP} becomes a set of explicit formulas (Theorem~\ref{ThmModulation}) and the universal functions, which in \cite{BGHP} are defined through the pendulum and estimated, are here computed in closed form in terms of complete elliptic integrals (Section~\ref{SecPendulum}, Appendix~\ref{AppPendulum}), so that their properties, including the sum rules \eqref{WeightsSumRules} which fix the constant $\kappa$, can be proved directly. 

We have organized the paper so that it can be read independently of \cite{BGHP}, but we have kept its notation whenever possible, and we refer to it for some of the properties of the pendulum.

\subsubsection*{Strategy of the proof}
The linearized equation is solved by Duhamel's formula along the pendulum flow, and the magnetization satisfies two decoupled Volterra equations whose Laplace transforms give \eqref{AlgebraicIntro} (Section~\ref{SecDispersion}). 

In the angle-energy coordinates of the pendulum, the dispersion functions are Cauchy transforms, in the Laplace variable, of {weighted densities of frequencies} (density of the orbits in the frequency variable, weighted by $F'$ and by the squared orbit Fourier coefficients of $\cos x$ and $\sin x$, summed over the harmonics). This representation gives at once the holomorphy, the Plemelj boundary values, the static values \eqref{StaticIntro}, and, for monotone $F$, the sign properties which prove Theorem~\ref{ThmMonotone} (Section~\ref{SecMonotone}). 

The stable cases rest on the modulation decomposition of Section~\ref{SecModulation}: once the stationary, odd and Galilean parts are removed, the free magnetization of the remaining ``well-prepared'' part is square integrable, its sine component is the second derivative of a square integrable function (this is where the centering conditions \eqref{CenteringConditions} enter), and the Paley--Wiener theorem converts lower bounds on $\dc$ and on $\ds/\theta^2$ into the damping \eqref{Damping}. 

For small states, the weighted densities are compared, at the trapping scale $\theta=\sqrt\eps\vt$, with $F'(0)$ times the universal weights $W_j$ of the normalized pendulum. The difference has a small Cauchy transform, and the ``homogeneous part''
is matched through the term $-i\pi\vt$ of \eqref{TwoScaleIntro} and the sum rules (Section~\ref{SecSmall}). The lower bounds then come from the germ for $\vert\theta\vert\ge K\sqrt\eps$ and from the coercivity of the universal functions for $\vert\theta\vert\le K\sqrt\eps$.

In the unstable case, Rouch\'e's theorem locates a zero of $\dc$ (and one of $\ds$) near each zero of the dielectric function of the germ, and each zero yields a growing mode. 

For non-even states the same steps go through with the full $2\times2$ matrix, the determinant at the trapping scale being $\eps\vt^2[F'(0)^2\qs\pc-\tilde c^{\,2}]$, and the only new feature is a simple pole of the inverse matrix at the origin, which is removed by letting the centering of the wave drift (Section~\ref{SecNonEven}).

\subsubsection*{Organization of the paper}
Section~\ref{SecPrelim} collects notation, the symmetries of the model, and the action-angle description of the pendulum. Section~\ref{SecDispersion} derives the dispersion relation \eqref{AlgebraicIntro} and the properties of $\dc,\ds$ valid for any magnetization.
Section~\ref{SecSteady} studies the homogeneous equilibria and the small steady states (bifurcation curves and the expansions which \eqref{SC} provides). Section~\ref{SecMonotone} proves Theorem~\ref{ThmMonotone} and Section~\ref{SecSmall} proves Theorems~\ref{ThmTwoScale} and~\ref{ThmMain}; both rely, for the stable cases, on the modulation decomposition and on the abstract damping statement of Section~\ref{SecModulation}, which is independent of the smallness of $\eps$ and may be read first. Section~\ref{SecNonEven} treats the non-even states. Appendix~\ref{AppPendulum} gathers the explicit formulas and estimates on the pendulum, Appendix~\ref{AppCauchy} the lemmas on Cauchy transforms, and Appendix~\ref{AppExamples} some examples.

\section{Preliminaries}\label{SecPrelim}

\subsection{Notation and conventions}\label{SecNotation}

Throughout, $\T=\R/2\pi\Z$ carries the Lebesgue measure $dx$, $\Cm=\{\theta\in\C:\Im\theta<0\}$, $\overline{\Cm}=\{\Im\theta\le0\}$ and we write $i\R_-:=\{-i\beta:\ \beta\ge0\}$ for the closed negative imaginary axis. 

For $f\in L^1(\R)$ we use the Cauchy transform $\cC f$ and the Plemelj formula
\begin{equation}\label{DefCauchy}
\cC f(\theta):=\int_\R\frac{f(u)}{\theta-u}\,du,\quad\Im\theta<0,\qquad
\cC f(x-i0)=\pv\!\!\int_\R\frac{f(u)}{x-u}\,du+i\pi f(x),\quad x\in\R,
\end{equation}
the boundary value being continuous as soon as $f$ is H\"older continuous and integrable (Lemma~\ref{LemCauchyBound}). Note that $$
\HM_\sigma[\mu_h](\theta)=1+\sigma\,\cC[\check\mu_h'](\theta)
$$ 
with $\check\mu_h(v)=\mu_h(-v)$, which gives \eqref{DefHMreal}. 

We write $A\lesssim B$ when $A\le CB$ for a constant $C$ depending only on the quantities indicated in the statement and $\langle x\rangle=(1+x^2)^{1/2}$. We use the letter $\theta$ for the Fourier--Laplace variable and $\varphi$ for the angle variable on the orbits. 

The norms $\Vert F\Vert_{\ED(I)}$ on energy distributions and $\Vert\mu_h\Vert_{\ED_0}$ on homogeneous profiles are those of \eqref{DefEDnorm} and \eqref{DefED0norm}, and $\Vert\mu_0\Vert_{\ED}=\Vert F_0\Vert_{\ED([0,\infty))}$ for a germ $\mu_0=F_0(v^2/2)$, as in \ref{G4}.

For a function $u(t)$ on $[0,\infty)$ with at most exponential growth, we write
\begin{equation}\label{DefLaplace}
\widehat u(\theta):=\int_0^\infty e^{-it\theta}u(t)\,dt,\qquad\Im\theta<-b,
\end{equation}
so that growing modes $e^{\lambda t}$, $\Re\lambda>0$, correspond to $\theta=-i\lambda\in\Cm$. By the Paley--Wiener theorem, $u\in L^2(0,\infty)$ if and only if $\widehat u$ is holomorphic in $\Cm$ with 
$$
\sup_{b>0}\int_\R\vert\widehat u(x-ib)\vert^2dx<\infty,
$$
and then 
$$
\Vert u\Vert_{L^2}^2=\frac1{2\pi}\int_\R\vert\widehat u(x-i0)\vert^2dx.
$$

\subsection{Symmetries and conservation laws}\label{SecSymmetries}
The system \eqref{VHMF} is the Hamiltonian flow of the mean-field energy \eqref{DefEnergy}. Since $\phi$ is linear in $\mu$ with a symmetric kernel, 
$$
\frac d{dt}\mathcal E[\mu]=\iint \HH[\mu]\,\partial_t\mu \, dx dv =-\iint \HH[\mu]\{\mu,\HH[\mu]\} \, dx dv =0,
$$
and the momentum is preserved because 
$$
\frac d{dt}\iint v\mu \, dx dv 
=\iint\mu\,\partial_x\phi[\mu] \, dx dv 
=\frac\sigma\pi\iint\!\!\iint\sin(x-y)\,\mu(x,v)\mu(y,w)
\, dx dvdydw =0,
$$
by antisymmetry. The mass and the Casimir functionals $\iint\Psi(\mu) \, dx dv$ are preserved for any function $\Psi$. The system  enjoys  Galilean symmetry: if $\mu$ is a solution, so is $\mu(x-x_0-v_0(t-t_0),v-v_0,t-t_0)$. 

The translations $x_0$ and the boosts $v_0$ will play an important role: they generate the two modes
\begin{equation}\label{GalileanModes}
\tau_S:=\partial_x\mu_S=\eps F'(\HH_\eps)\sin x,\qquad
b_S(t):=(\partial_v+t\partial_x)\mu_S=F'(\HH_\eps)\big(v-t\partial_x\psi_\eps\big),
\end{equation}
which are exact solutions of \eqref{LVHMF} for every steady state $\mu_S=F(\HH_\eps)$, with potentials $\partial_x\psi_\eps$ and $t\partial_x\psi_\eps$ respectively. Note that $\tau_S$ is time-independent, and $\partial_tb_S=\tau_S$. 

The equation is also invariant under the reflections $(x,v)\mapsto(-x,-v)$ and, for time-reversal, $(x,v,t)\mapsto(x,-v,-t)$.

\subsection{The nonlinear pendulum}\label{SecPendulum}
\begin{figure}[ht]
\centering
\includegraphics[width=0.88\textwidth]{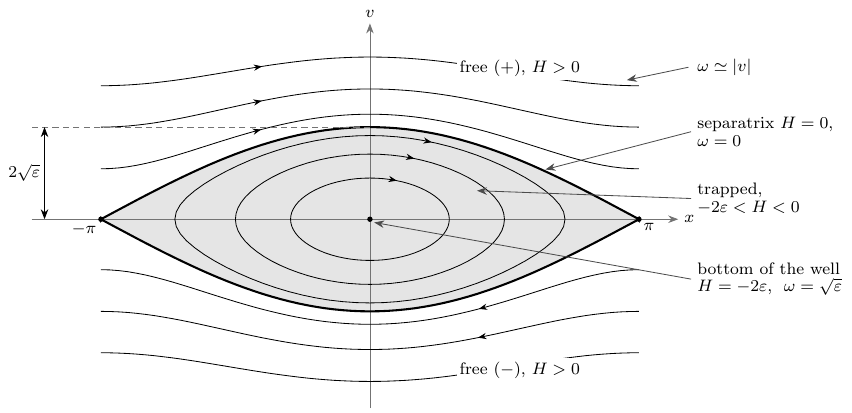}
\caption{The phase portrait of $\HH_\eps$. The trapped region (shaded) is bounded by the separatrix $\{H=0\}$, $v=\pm2\sqrt\eps\cos(x/2)$. The frequency $\omega(H)$ vanishes at the separatrix; it increases to $\sqrt\eps$ at the bottom of the well on the trapped orbits, and to infinity on the free orbits. In the scaled variables $H=\eps h$, $\omega=\sqrt\eps\,\Omega$, the trapped orbits are those with $0<\Omega<1$.}
\label{FigPhase}
\end{figure}

Fix $\eps>0$ and let 
$$
\HH_\eps= v^2/2-\eps(1+\cos x).
$$
The energy $H=\HH_\eps(x,v)$ ranges in $[-2\eps,\infty)$, the bottom of the well is $(x,v)=(0,0)$, $H=-2\eps$, and the separatrix is $\{H=0\}$. We call \emph{trapped} the orbits with $-2\eps<H<0$ and \emph{free} the orbits with $H>0$, which come in two families, denoted with a $+$ or $-$ index, according to the sign of $v$. Every orbit, except the separatrix, is periodic. We denote by $T(H)$ its period, the time of a full oscillation on a trapped orbit and the time to cross the period $2\pi$ on a free orbit, and by $\omega(H)=2\pi/T(H)$ its frequency. See Figure~\ref{FigPhase}.

On each family of orbits we use the \emph{angle-energy} coordinates $\Phi(x,v)=(\Theta(x,v),H)$ of \cite[Section 3.4 and Appendix A.4]{BGHP}: on $\{v>0\}$,
\begin{equation}\label{DefAngle}
\Theta(x,H):=\omega(H)\int_0^x\frac{dy}{\sqrt{2(H+\psi_\eps(y))}}\in\T,
\end{equation}
which is the time elapsed since the passage at $x=0$, multiplied by $\omega(H)$. On a trapped orbit the angle is continued by $\Theta(x,-v)=\pi-\Theta(x,v)$, and on the lower free family by $\Theta(x,v)=-\Theta(x,-v)$. We write 
$$
\Phi^{-1}(\varphi,H)=(X(\varphi,H),V(\varphi,H))
$$ 
for the inverse map on each chart, so that $X_-(\varphi,H)=-X_+(\varphi,H)$ on the free orbits. In these coordinates the Hamiltonian flow $\Phi_\eps^t$ of $\HH_\eps$ is the translation $(\varphi,H)\mapsto(\varphi+t\omega(H),H)$ on each chart, and the Liouville measure is
\begin{equation}\label{Liouville}
dx\,dv=d\varphi\,\frac{dH}{\omega(H)} .
\end{equation}
We denote by $\mathfrak M$ the \emph{orbit space}, the disjoint union of the three families of orbits parametrized by their energy, and we write
\begin{equation}\label{DefOrbitSpace}
\int_{\mathfrak M}g\,\frac{dH}{\omega}:=\int_{-2\eps}^0g_\tau(H)\frac{dH}{\omega_\tau(H)}+\int_0^\infty g_+(H)\frac{dH}{\omega_f(H)}+\int_0^\infty g_-(H)\frac{dH}{\omega_f(H)},
\end{equation}
so that $$
\iint_{\T\times\R}g\,dxdv=\int_{\mathfrak M}\int_\T g\circ\Phi^{-1}(\varphi,H)\,d\varphi\,\frac{dH}\omega.
$$
For a function $g$ on phase space, we define its \emph{orbit average} and its Fourier coefficients along the orbits,
\begin{equation}\label{DefOrbitAverage}
\langle g\rangle(H):=\frac1{2\pi}\int_\T g\circ\Phi^{-1}(\varphi,H)\,d\varphi,\qquad g_n(H):=\frac1{2\pi}\int_\T g\circ\Phi^{-1}(\varphi,H)\,e^{-in\varphi}\,d\varphi,
\end{equation}
on each chart; $\langle g\rangle=g_0$ is a function on $\mathfrak M$, which we also regard as a function on phase space. 

We say that $w\in L^1(\T\times\R)$ is \emph{well prepared} if its average vanishes on every orbit, $\langle w\rangle_\sharp(H)=0$ for every chart and every $H$.

When $g$ is even in $v$, the two free families, namely particles with positive and negative velocities, carry the same average and conjugate Fourier coefficients, since $X$ is odd and $V$ is even in $\varphi$.

When $g$ is not even in $v$ we write $\langle g\rangle_\pm$ for the two free averages, and
\begin{equation}\label{DefEvOddAverages}
\langle g\rangle_{ev}:=\tfrac12(\langle g\rangle_++\langle g\rangle_-),\qquad\langle g\rangle_{odd}:=\tfrac12(\langle g\rangle_+-\langle g\rangle_-),\qquad H>0 .
\end{equation}
The orbit Fourier coefficients of $\cos x$ and $\sin x$ are denoted $c_n(H)$ and $s_n(H)$, as in \eqref{DefOrbitFourierIntro}. Since $X$ is odd in $\varphi$ on the free orbits and satisfies $X(\pi-\varphi)=X(\varphi)$ on the trapped ones (the orbit is symmetric under $v\mapsto-v$), $\cos X$ is even and $\sin X$ is odd in $\varphi$ on the free orbits, and
\begin{equation}\label{SymmetriesCS}
c_{-n}=c_n\in\R,\qquad s_{-n}=-s_n=\bar s_n\in i\R,\qquad s_0=0,\qquad\text{and}\quad c_{2n+1}=s_{2n}=0\ \text{ on trapped orbits}.
\end{equation}
Finally, we introduce the \emph{position angle}, which is even in $v$ and vanishes on trapped orbits,
\begin{equation}\label{PositionAngle}
\widetilde\Theta(x,v):=\sgn(v)\Theta(x,v)\mathbf 1_{\HH_\eps>0},
\end{equation}
so that $x-\widetilde\Theta$ is the periodic part of the position along every orbit. Note that $X_\pm(\varphi,H)\mp\varphi$ is $2\pi$-periodic in $\varphi$ on the free orbits, and that $X(\varphi,H)$ is periodic in $\varphi$ on the trapped ones.

\subsubsection{Scaling and the normalized pendulum}\label{SecScaling}
The substitution $v=\sqrt\eps\,w$, $H=\eps h$ transforms $\HH_\eps$ into
\begin{equation}\label{NormalizedPendulum}
h(x,w)=\frac{w^2}2-(1+\cos x),\qquad h\in[-2,\infty),
\end{equation}
and the orbits of $\HH_\eps$ of energy $H=\eps h$ into those of $h$, with the time rescaled by $\sqrt\eps$. Hence all the orbit quantities of $\HH_\eps$ are obtained from those of the normalized pendulum:
\begin{equation}\label{ScalingRelations}
\omega(\eps h)=\sqrt\eps\,\Omega(h),\qquad X(\varphi,\eps h)=\mathcal X(\varphi,h),\qquad c_n(\eps h)=\mathfrak c_n(h),\qquad s_n(\eps h)=\mathfrak s_n(h),
\end{equation}
where $\Omega$, $\mathcal X$, $\mathfrak c_n$, $\mathfrak s_n$ are the frequency, the position and the orbit Fourier coefficients of \eqref{NormalizedPendulum}. In the rest of the paper we drop the fraktur letters and write $c_n(h)$, $s_n(h)$, $\Omega(h)$, the argument indicating whether the energy is $H$ or $h=H/\eps$. The measure \eqref{Liouville} becomes 
$$
\frac{dH}{\omega}=\frac{\sqrt\eps\,dh}{\Omega}.
$$
These quantities are explicit in terms of elliptic functions. With the parameter
\begin{equation}\label{DefParamA}
a:=\sqrt{1+h/2}\qquad(a>1\text{ on free orbits},\ 0<a<1\text{ on trapped orbits}),
\end{equation}
the complete elliptic integrals 
$$
K(k)=\int_0^{\pi/2}(1-k^2\sin^2u)^{-1/2}du,
\qquad
E(k)=\int_0^{\pi/2}(1-k^2\sin^2u)^{1/2}du,
$$
and the nome 
$$
q(k)=\exp(-\pi K(\sqrt{1-k^2})/K(k)),
$$
one has (\cite[Section 7]{FHR21}):
\begin{itemize}
\item on free orbits, with $k=1/a$,
\begin{equation}\label{FreeFormulas}
\begin{gathered}
\Omega(h)=\frac{\pi a}{K(1/a)},\qquad c_0(h)=1+2a^2\Big(\frac{E(1/a)}{K(1/a)}-1\Big),\\
c_n(h)=\frac{2\pi^2a^2}{K(1/a)^2}\,\frac{n\,q^n}{1-q^{2n}},\qquad
\vert s_n(h)\vert=\frac{2\pi^2a^2}{K(1/a)^2}\,\frac{n\,q^n}{1+q^{2n}},\qquad n\ge1;
\end{gathered}
\end{equation}
\item on trapped orbits, with $k=a$,
\begin{equation}\label{TrappedFormulas}
\begin{gathered}
\Omega(h)=\frac{\pi}{2K(a)},\qquad c_0(h)=2\frac{E(a)}{K(a)}-1,\\
c_{2n}(h)=\frac{2\pi^2}{K(a)^2}\,\frac{n\,q^n}{1-q^{2n}},\qquad
\vert s_{2n-1}(h)\vert=\frac{\pi^2}{K(a)^2}\,\frac{(2n-1)\,q^{n-1/2}}{1+q^{2n-1}},\qquad n\ge1 .
\end{gathered}
\end{equation}
\end{itemize}
In particular, on free orbits, $c_n(h)>0$ and $s_n(h)\ne0$ for all $n\ge1$, while $c_0(h)<0$, since $1-E(k)/K(k)>k^2/2$ for $0<k<1$. Moreover, $c_{2n},s_{2n-1}\ne0$ on trapped orbits. 

The frequency $\Omega$ increases from $0$ to $\infty$ on the free orbits, with $\Omega(h)=\sqrt{2h}\,(1+1/(2h))+O(h^{-3/2})$ as $h\to\infty$, and decreases from $\Omega_*:=1$ (the frequency of the harmonic oscillator at the bottom of the well) to $0$ on the trapped orbits. As $h\to0$, $\Omega(h)\simeq2\pi/\vert\log h\vert$ on free orbits and $\Omega(h)\simeq\pi/\vert\log\vert h\vert\vert$ on trapped orbits (a trapped orbit near the separatrix makes two passages per period), see Lemma~\ref{LemPendulumEstimates}. 

We shall use the frequency $\Omega$ as a coordinate on each chart, and the \emph{frequency density}
\begin{equation}\label{DefD}
D(\Omega):=\frac1\Omega\frac{dh}{d\Omega},\qquad D_f>0\ \text{on }(0,\infty),\qquad D_\tau<0\ \text{on }(0,1),
\end{equation}
so that $dh/\Omega=\vert D(\Omega)\vert d\Omega$ on each chart. We have $D_f(\Omega)\to1$ as $\Omega\to\infty$ and $D_\tau(\Omega)\to-8$ as $\Omega\to1$, see Lemma~\ref{LemPendulumEstimates}. Figure~\ref{FigSoft} and the numerical values of this paper are computed from \eqref{FreeFormulas}--\eqref{TrappedFormulas}.

\subsubsection{The universal weights}\label{SecWeights}
For $j\in\{c,s\}$, $b^c_n:=c_n$, $b^s_n:=s_n$, and for each chart $\sharp\in\{\tau,f\}$ and $n\ge1$ we set
\begin{equation}\label{DefSmallWeights}
w_{j,\sharp,n}(\Omega):=\vert b^j_n(h_\sharp(\Omega))\vert^2\,\vert D_\sharp(\Omega)\vert\ \ (\Omega\ \text{in the frequency range of }\sharp),\qquad w_{j,\sharp,n}:=0\ \text{otherwise},
\end{equation}
where $h_\sharp(\Omega)$ is the energy of the orbit of frequency $\Omega$ on the chart $\sharp$, and
\begin{equation}\label{DefWeights}
W_j(r):=\sum_{n\ge1}\frac1n\Big[2\,w_{j,f,n}\Big(\frac rn\Big)+w_{j,\tau,n}\Big(\frac rn\Big)\Big],\qquad r>0,
\end{equation}
the factor $2$ accounting for the two free families. These are the weights of \eqref{DefUniversalIntro}, and they are the main actors of the paper. By \eqref{Liouville} and the change of variables $r=n\Omega$, we have
\begin{equation}\label{WeightsIdentity}
\sum_{n\ge1}\int_{\mathfrak M}g(n\omega(H))\,\vert b_n^j(H)\vert^2\,\frac{dH}{\omega(H)}=\sqrt\eps\int_0^\infty g(\sqrt\eps\,r)\,W_j(r)\,dr
\end{equation}
for every $g$ for which the left-hand side converges absolutely. The properties of $W_j$ which we need are collected in the following lemma, proved in Appendix~\ref{AppPendulum}.

\begin{lemma}[Study of the universal weights]\label{LemWeights}
For $j\in\{c,s\}$:
\begin{enumerate}
\item[(i)] $W_j$ is a nonnegative, bounded, Lipschitz function on $[0,\infty)$, with 
$$
W_j(r)+\vert W_j'(r)\vert=O(e^{-c/r})
$$ 
as $r\to0$. In particular $W_j(r)\lesssim r^2$. For every compact $I\subset(0,\infty)$ there is $c_I>0$ with $W_j\ge c_I$ on $I$,
\item[(ii)] $W_j(r)-1/2=O(r^{-4})$ and $W_j'(r)=O(r^{-5})$ as $r\to\infty$,
\item[(iii)] the following sum rules hold:
\begin{equation}\label{WeightsSumRules}
\int_0^\infty\Big(W_s(r)-\frac12\Big)dr=0,\quad\int_0^\infty\Big(W_c(r)-\frac12\Big)dr=-\frac\kappa4,\quad\kappa=2\int_{\mathfrak M}\vert c_0(h)\vert^2\frac{dh}{\Omega(h)}>0,
\end{equation}
\item[(iv)] the free $n=1$ term satisfies 
$$
2w_{j,f,1}(\Omega)-\frac12=O(\Omega^{-4}),
\qquad
\partial_\Omega w_{j,f,1}=O(\Omega^{-5})
$$
as $\Omega\to\infty$, and 
$$
h_f(\Omega)=\frac{\Omega^2}2-1+O(\Omega^{-2}),
$$
while the remaining terms decay rapidly in $n$: the numbers
\begin{equation}\label{WeightsTailBounds}
\begin{split}
a_n&:=\sup_{\Omega>0}\langle\Omega\rangle^{4}\bigl(w_{j,f,n}+\vert\partial_\Omega w_{j,f,n}\vert\bigr)(\Omega),\qquad n\ge2,\\
b_n&:=\sup_{0<\Omega<1}\bigl(w_{j,\tau,n}+\vert\partial_\Omega w_{j,\tau,n}\vert\bigr)(\Omega),\qquad n\ge1,
\end{split}
\end{equation}
satisfy $a_n+b_n\le Ce^{-c\sqrt n}$, and $a_1:=\sup_{\Omega>0}\bigl(w_{j,f,1}+\vert\partial_\Omega w_{j,f,1}\vert\bigr)(\Omega)<\infty$.
\end{enumerate}
\end{lemma}

\begin{figure}[ht]
\centering
\includegraphics[width=0.5\textwidth,trim=0 0 654 0,clip]{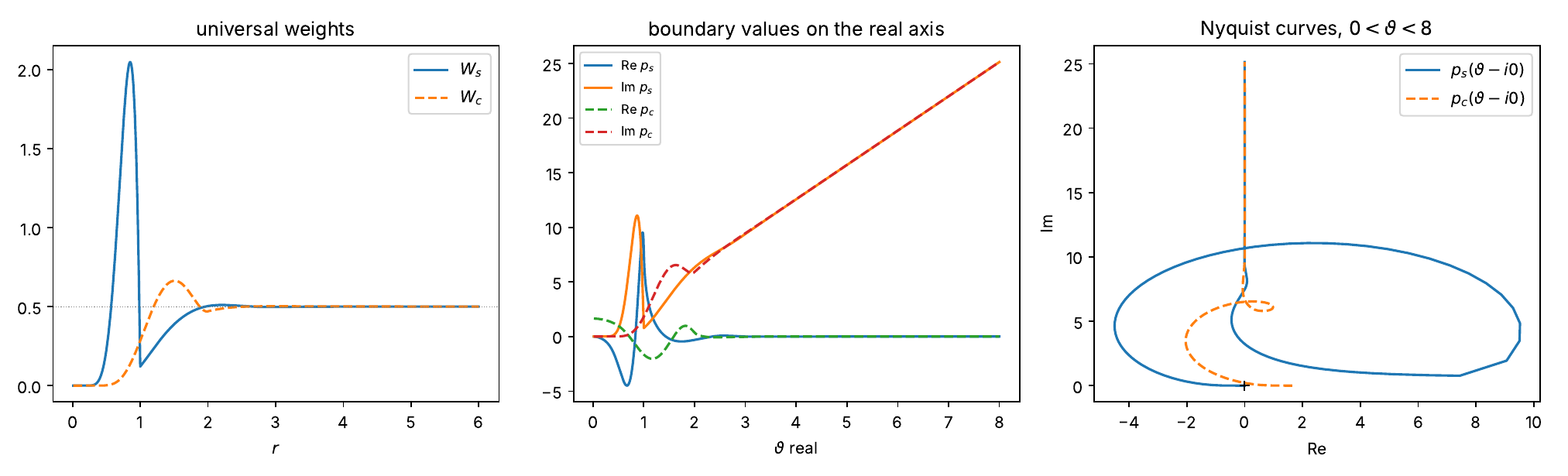}
\caption{The universal weights $W_s$ (solid) and $W_c$ (dashed) of \eqref{DefWeights}. The corner of $W_s$ at $r=1$ is the resonance of the trapped particles at the bottom of the well, and both weights tend to $1/2$, the contribution of the fast free particles.}
\label{FigWeights}
\end{figure}

The weights have a mild singularity at $r=1$, the frequency of the harmonic oscillator at the bottom of the well. There 
$w_{s,\tau,1}(\Omega)\simeq32(1-\Omega)_+$,
which gives $W_s$ a corner (see Figure~\ref{FigWeights}). This is the resonance of the trapped particles, and it is the reason why the weights are only Lipschitz. 

Note also that $W_j(r)\to 1/2$ as $r\to\infty$, which corresponds to the contribution of the fast free particles, and that \eqref{WeightsSumRules} make precise the difference.

\section{The dispersion relation}\label{SecDispersion}

In this section $\mu_S=F(\HH_\eps)$ is a steady state of \eqref{VHMF} with $\eps>0$, $\Vert F\Vert_{\ED([-2\eps,\infty))}\le M$ and no smallness is assumed. We derive the dispersion relation \eqref{AlgebraicIntro}, express the dispersion functions as Cauchy transforms, and collect their general properties.

\subsection{The Volterra equations}\label{SecVolterra}
In this section, we prove that the magnetizations $\CC(t)$ and $\SS(t)$ satisfy an integral Volterra equation. Let $f_0\in L^1\cap L^2(\T\times\R)$ and let $f$ be the solution of \eqref{LVHMF}. Since the Hamiltonian flow $\Phi_\eps^t$ of $\HH_\eps$ is symplectic and 
$$
\partial_t(f\circ\Phi^t_\eps)=(\{\mu_S,\psi\})\circ\Phi_\eps^t,
$$
Duhamel's formula gives
\begin{equation}\label{Duhamel}
f(t)=f_0\circ\Phi_\eps^{-t}+\int_0^t\big(\{\mu_S,\psi(s)\}\big)\circ\Phi_\eps^{s-t}\,ds
\end{equation}
with 
\begin{equation}
\{\mu_S,\psi\}=-\partial_v\mu_S\,\partial_x\psi=-vF'(\HH_\eps)\,\partial_x\psi .
\end{equation}
We denote by $(\CC^o,\SS^o)(t)$ the magnetization of the free  evolution $f_0\circ\Phi_\eps^{-t}$ of the initial data under the flow $\Phi^t_\eps(x,v)=(X(x,v,t),V(x,v,t))$, given by
\begin{equation}\label{DefFreeMagn}
\CC^o(t):=\frac1\pi\iint\cos\big(X(x,v,t)\big)f_0(x,v)\,dx\,dv,\qquad\SS^o(t):=\frac1\pi\iint\sin\big(X(x,v,t)\big)f_0(x,v)\,dx\,dv.
\end{equation}
We also introduce the {auto-correlation functions} of the steady state,
\begin{equation}\label{DefN}
N_c(t):=\frac1\pi\iint\cos\big(X(x,v,-t)\big)\,F'(\HH_\eps)\,\cos x\,dx\,dv,
\end{equation}
\begin{equation}
N_s(t):=\frac1\pi\iint\sin\big(X(x,v,-t)\big)\,F'(\HH_\eps)\,\sin x\,dx\,dv .
\end{equation}
Both are bounded, real and even in $t$ by the time-reversal symmetry $(x,v,t)\mapsto(x,-v,-t)$ of the flow.

\begin{proposition}[The dispersion relation]\label{PropDispersionRelation}
Let $f_0\in L^1\cap L^2(\T\times\R)$ and let $f$ be the solution of \eqref{LVHMF}. Its magnetization satisfies the decoupled Volterra equations
\begin{equation}\label{Volterra}
\CC(t)=\CC^o(t)-\sigma\int_0^tN_c'(t-s)\,\CC(s)\,ds,\qquad\SS(t)=\SS^o(t)-\sigma\int_0^tN_s'(t-s)\,\SS(s)\,ds,
\end{equation}
and $\vert\CC(t)\vert+\vert\SS(t)\vert\lesssim e^{bt}$ for some real number $b$ depending on $F$. Consequently, for $\Im\theta<-b$,
\begin{equation}\label{AlgebraicRelation}
\dc(\theta)\,\widehat\CC(\theta)=\widehat{\CC^o}(\theta),\qquad\ds(\theta)\,\widehat\SS(\theta)=\widehat{\SS^o}(\theta),\qquad
\mathfrak d_j(\theta):=1-\sigma\Big[N_j(0)-i\theta\,\widehat{N_j}(\theta)\Big],\quad j\in\{c,s\}.
\end{equation}
\end{proposition}

\begin{proof}
Taking the magnetization of \eqref{Duhamel} and using $\partial_x\psi(s)=\sigma(\CC(s)\sin x-\SS(s)\cos x)$, we obtain
\begin{equation*}
\begin{split}
\CC(t)&=\CC^o(t)-\frac\sigma\pi\int_0^t\Big[\CC(s)\iint\cos\big(X(x,v,t-s)\big)\,vF'(\HH_\eps)\sin x\,dxdv\\
&\qquad\qquad\qquad\qquad\quad -\SS(s)\iint\cos\big(X(x,v,t-s)\big)\,vF'(\HH_\eps)\cos x\,dxdv\Big]ds,
\end{split}
\end{equation*}
where we made the change of variables $(x,v)\mapsto\Phi_\eps^{t-s}(x,v)$ in the integrals. 
Let $B\in C^2(\T)$, let $b=B'$, and let $g\in C(\T)$. The same change of variables and the identity 
$$
\partial_\tau[B(X(x,v,-\tau))]=-b(X(x,v,-\tau))V(x,v,-\tau)
$$ 
give
\begin{equation}\label{KeyIdentity}
\begin{split}
\iint b(x)\,vF'(\HH_\eps)\,g\big(X(x,v,\tau)\big)\,dxdv&=\iint b\big(X(x,v,-\tau)\big)V(x,v,-\tau)\,F'(\HH_\eps)\,g(x)\,dxdv\\&=-\frac{d}{d\tau}\iint B\big(X(x,v,-\tau)\big)F'(\HH_\eps)\,g(x)\,dxdv .
\end{split}
\end{equation}
With $b=\sin x$, $B=-\cos x$, $g=\cos x$, the first integral above is $\pi N_c'(t-s)$. With $b=\cos x$, $B=\sin x$, $g=\cos x$, the second one is $-\frac{d}{d\tau}\iint\sin(X(\cdot,-\tau))F'(\HH_\eps)\cos x$, which vanishes identically since the reflection $(x,v)\mapsto(-x,-v)$ preserves $\HH_\eps$, commutes with the flow, and changes the sign of the integrand. This proves the first equation of \eqref{Volterra}, and the second is obtained in the same way with $b=\cos x$, $B=\sin x$, $g=\sin x$ since the cross term vanishes again. The exponential bound follows from Gr\"onwall's inequality.
\end{proof}

\begin{lemma}[The translation mode]\label{LemGoldstone}
For every steady state $\mu_S=F(\HH_\eps)$ of \eqref{VHMF},
\begin{equation}\label{GoldstoneIdentity}
\frac\sigma\pi\iint_{\T\times\R}F'(\HH_\eps)\sin^2x\,dx\,dv=1,
\quad
\text{equivalently}
\quad
\sigma N_s(0)=1,
\quad
\SS[\tau_S]=\sigma\eps,
\quad
\ds(0)=0 .
\end{equation}
\end{lemma}
\begin{proof}
The translates $\mu_S(\cdot-x_0)$ are steady states, with magnetization $(\CC,\SS)=-\sigma\eps(\cos x_0,\sin x_0)$.
Differentiating $\SS[\mu_S(\cdot-x_0)]=-\sigma\eps\sin x_0$ at $x_0=0$ gives $\SS[\eps F'(\HH_\eps)\sin x]=\sigma\eps$ by \eqref{GalileanModes}. The last identity follows from
\eqref{Volterra} applied to $f_0=\tau_S$. In this case, $\SS(t)\equiv\SS[\tau_S]=\sigma\eps$, $\SS^o(t)=\eps N_s(t)$ and \eqref{Volterra} becomes $\sigma\eps=\eps N_s(t)-\sigma\cdot\sigma\eps[N_s(t)-N_s(0)]$, i.e.\ $\sigma N_s(0)=1$.
\end{proof}

\subsection{The dispersion functions as Cauchy transforms}\label{SecCauchyRep}
We now compute $N_j$ in angle-energy coordinates. By \eqref{Liouville} and since the flow $\Phi_\eps^{-t}$ is the translation $\varphi\mapsto\varphi-t\omega$ on each chart, with 
$$
\cos (X(\varphi,H))=\sum_nc_n(H)e^{in\varphi}
$$ 
and using $c_{-n}=\bar c_n$,
\begin{equation}\label{NAngleEnergy}
\begin{split}
N_c(t)&=\frac1\pi\int_{\mathfrak M}F'(H)\int_\T\cos X(\varphi-t\omega,H)\cos X(\varphi,H)\,d\varphi\,\frac{dH}\omega\\
&=2\sum_{n\in\Z}\int_{\mathfrak M}F'(H)\,\vert c_n(H)\vert^2e^{-int\omega(H)}\,\frac{dH}{\omega},
\end{split}
\end{equation}
and similarly for $N_s$ with $s_n$.  Hence, for $\Im\theta<0$, using \eqref{SymmetriesCS} to pair $n$ and $-n$,
\begin{equation}\label{NHat}
\begin{split}
N_j(0)-i\theta\widehat{N_j}(\theta)&=2\sum_{n\in\Z}\int_{\mathfrak M}F'\vert b^j_n\vert^2\Big[1-\frac{\theta}{\theta+n\omega}\Big]\frac{dH}\omega\\
&=-4\sum_{n\ge1}\int_{\mathfrak M}F'(H)\vert b_n^j(H)\vert^2\frac{n^2\omega^2}{\theta^2-n^2\omega^2}\frac{dH}\omega,
\end{split}
\end{equation}
which is \eqref{DefDispIntro}. The convergence is absolute since $\sum_n\vert b_n^j\vert^2\le1$ by Parseval, $\vert F'(H)\vert\lesssim M\langle H\rangle^{-2}$ and $\int_{\mathfrak M}\langle H\rangle^{-2}dH/\omega<\infty$. 

We now change variables from the energy to the frequency on each chart, $dH/\omega=\vert\widetilde D(\omega)\vert d\omega$ with 
$$
\widetilde D(\omega):=\frac1\omega\frac{dH}{d\omega}=D(\omega/\sqrt\eps),
$$
and then to $r=n\omega$. This gives
\begin{equation}\label{DispCauchyForm}
\mathfrak d_j(\theta)=1+4\sigma\int_0^\infty\Wc^F_j(r)\,\frac{r^2}{\theta^2-r^2}\,dr=1+2\sigma\,\cC[\mathcal V_j](\theta),\qquad\mathcal V_j(u):=u\,\Wc_j^F(\vert u\vert),
\end{equation}
where the \emph{weighted densities of frequencies} are
\begin{equation}\label{DefWeightedDensity}
\Wc_j^F(r):=\sum_{n\ge1}\frac1n\Big[2F'\big(H_f(\tfrac rn)\big)\,w_{j,f,n}\Big(\frac{r}{n\sqrt\eps}\Big)+F'\big(H_\tau(\tfrac rn)\big)\,w_{j,\tau,n}\Big(\frac{r}{n\sqrt\eps}\Big)\Big],\qquad r>0,
\end{equation}
$H_\sharp(\omega)$ being the energy of the orbit of frequency $\omega$ on the chart $\sharp$ and $w_{j,\sharp,n}$ the universal weights \eqref{DefSmallWeights}. In terms of the normalized pendulum, $H_\sharp(\omega)=\eps\,h_\sharp(\omega/\sqrt\eps)$. The second identity in \eqref{DispCauchyForm} follows from 
$$
\frac{r^2}{\theta^2-r^2}=\frac r2\big[\frac1{\theta-r}-\frac1{\theta+r}\big]
$$ 
and the substitution $u=-r$ in the second term. The dispersion function is thus, up to the constant $1$, the Cauchy transform of the odd function $\mathcal V_j$.

\begin{lemma}[Properties of the weighted densities]\label{LemWeightedDensity}
Let $\Vert F\Vert_{\ED([-2\eps,\infty))}\le M$. The functions $\Wc_j^F$, $j\in\{c,s\}$, are Lipschitz on $[0,\infty)$, and there are $C,c>0$ depending only on $M$ and $\eps$ such that
\begin{equation}\label{WeightedDensityOrigin}
\vert\Wc_j^F(r)\vert+\vert(\Wc_j^F)'(r)\vert\le C\,e^{-c/r}\qquad\text{for }0<r\le\sqrt\eps,
\end{equation}
and
\begin{equation}\label{WeightedDensityDecay}
\vert\Wc_j^F(r)\vert+\vert(\Wc_j^F)'(r)\vert\le C\langle r\rangle^{-4}\qquad\text{for }r>0 .
\end{equation}
In particular $\langle u\rangle\mathcal V_j\in L^1\cap W^{1,\infty}(\R)$, and $\mathcal V_j(u)/u$, $\mathcal V_j(u)/u^2$ are Lipschitz and integrable.
\end{lemma}
\begin{proof}
Let $s=r/\sqrt\eps$. By \eqref{DefWeightedDensity} and $H_\sharp(\sqrt\eps\,\Omega)=\eps h_\sharp(\Omega)$,
$$
\Wc_j^F(\sqrt\eps\,s)=\sum_{n\ge1}\frac1n\Big[2\varphi_f\Big(\frac sn\Big)w_{j,f,n}\Big(\frac sn\Big)+\varphi_\tau\Big(\frac sn\Big)w_{j,\tau,n}\Big(\frac sn\Big)\Big],\qquad\varphi_\sharp(\Omega):=F'\big(\eps h_\sharp(\Omega)\big),
$$
which is the series \eqref{DefWeights} of the universal weight $W_j$, each term being multiplied by a factor $\varphi_\sharp(s/n)$. Since $\vert F'(e)\vert\le M\langle e\rangle^{-2}$ and $\vert F''(e)\vert\le M\langle e\rangle^{-3}$, and since $h_f(\Omega)\ge\Omega^2/4$ for $\Omega$ large and $\vert h_\sharp'(\Omega)\vert=\Omega\vert D_\sharp(\Omega)\vert\lesssim\langle\Omega\rangle$ (Lemma~\ref{LemPendulumEstimates}), these factors satisfy
$$
\vert\varphi_f(\Omega)\vert+\vert\varphi_f'(\Omega)\vert\lesssim\langle\Omega\rangle^{-4},\qquad\vert\varphi_\tau(\Omega)\vert+\vert\varphi_\tau'(\Omega)\vert\lesssim1,
$$
with constants depending on $M$ and $\eps$. In particular they are bounded and Lipschitz, and the Lipschitz bound and \eqref{WeightedDensityOrigin} are the corresponding properties of $W_j$ (Lemma~\ref{LemWeights}(i)) in the variable $s$: the latter are proved term by term in Appendix~\ref{AppPendulum}, with the summable bounds \eqref{WeightsTailBounds}, and they are not affected by bounded Lipschitz factors.

For \eqref{WeightedDensityDecay} we use the numbers $a_n$, $b_n$ of \eqref{WeightsTailBounds}. The free term of index $n\ge1$ and its derivative in $s$ are bounded by $Cn^{-1}a_n\langle s/n\rangle^{-4}\le Cn^3a_n\langle s\rangle^{-4}$. The trapped term of index $n$ vanishes unless $n>s$, and it is bounded, with its derivative, by $Cb_n/n$. Hence
$$
\big\vert\Wc_j^F(\sqrt\eps\,s)\big\vert+\Big\vert\frac{d}{ds}\left(\Wc_j^F(\sqrt\eps\,s)\right)\Big\vert\le C\langle s\rangle^{-4}\sum_{n\ge1}n^3a_n+C\sum_{n>s}b_n\lesssim\langle s\rangle^{-4},
$$
since $a_n+b_n\le Ce^{-c\sqrt n}$. The last assertions follow, since $\mathcal V_j(u)=u\,\Wc_j^F(\vert u\vert)$.
\end{proof}

\begin{proposition}[General properties of the dispersion functions]\label{PropDispProperties}
Let $\Vert F\Vert_{\ED([-2\eps,\infty))}\le M$ and $j\in\{c,s\}$. Then:
\begin{enumerate}
\item[(i)] $\mathfrak d_j$ is holomorphic in $\Cm$, continuous on $\overline{\Cm}$, with boundary values
\begin{equation}\label{DispBoundaryValues}
\mathfrak d_j(x-i0)=1+2\sigma\,\pv\!\!\int_\R\frac{\mathcal V_j(u)}{x-u}\,du+2\pi i\sigma\,x\,\Wc_j^F(\vert x\vert),\qquad x\in\R .
\end{equation}
Moreover, $\mathfrak d_j(-\bar\theta)=\overline{\mathfrak d_j(\theta)}$, $\mathfrak d_j$ is real on the imaginary axis, and 
$$
\sup_{\Im\theta\le0,\vert\theta\vert\ge R}\vert\mathfrak d_j(\theta)-1\vert\to0
$$ 
as $R\to\infty$;
\item[(ii)] (static values) the values at $0$ are given by 
\begin{equation}\label{StaticValues}
\begin{gathered}
\mathfrak d_j(0)=1-4\sigma\int_0^\infty\Wc_j^F(r)\,dr=1-4\sigma\sum_{n\ge1}\int_{\mathfrak M}F'\vert b_n^j\vert^2\frac{dH}\omega,\\
\ds(0)=1-\frac\sigma\pi\iint F'(\HH_\eps)\sin^2x\,dxdv=0,\qquad
\dc(0)=\Lambda_F+2\sigma\int_{\mathfrak M}F'(H)\vert c_0(H)\vert^2\frac{dH}\omega 
\end{gathered}
\end{equation}
where
$$
\Lambda_F:=1-\frac\sigma\pi\iint_{\T\times\R}F'(\HH_\eps)\cos^2x\,dx\,dv;
$$
\item[(iii)] (behaviour at the origin) there are functions $e_j$, holomorphic in $\Cm$ and continuous on $\overline{\Cm}$, with
\begin{equation}\label{DispAtOrigin}
\begin{gathered}
\mathfrak d_j(\theta)=\mathfrak d_j(0)+\theta^2e_j(\theta),\qquad e_j(\theta)=2\sigma\,\cC\Big[\frac{\mathcal V_j(u)}{u^2}\Big](\theta),\\ e_j(0)=-4\sigma\int_0^\infty\frac{\Wc_j^F(r)}{r^2}\,dr=-4\sigma\sum_{n\ge1}\int_{\mathfrak M}\frac{F'\vert b_n^j\vert^2}{n^2\omega^2}\frac{dH}\omega .
\end{gathered}
\end{equation}
\end{enumerate}
\end{proposition}

\begin{proof}
(i) By Lemma~\ref{LemWeightedDensity}, $\mathcal V_j\in L^1\cap C^{0,1}(\R)$, so Lemma~\ref{LemCauchyBound} applies to \eqref{DispCauchyForm} and gives the holomorphy, the continuity and the Plemelj formula \eqref{DispBoundaryValues}, since $\mathcal V_j(x)=x\Wc_j^F(\vert x\vert)$. 

The symmetry and the reality on $i\R_-$ are \eqref{OddSymmetry}, since $\mathcal V_j$ is real and odd. For the decay at infinity, \eqref{CauchyShift} and the oddness of $\mathcal V_j$ give
$$
\theta\,\big[\mathfrak d_j(\theta)-1\big]=2\sigma\,\theta\,\cC[\mathcal V_j](\theta)=2\sigma\,\cC[u\mathcal V_j](\theta),
$$
and $u\mathcal V_j\in L^1\cap C^{0,1}(\R)$ by Lemma~\ref{LemWeightedDensity}, so that $\vert\mathfrak d_j(\theta)-1\vert\lesssim\vert\theta\vert^{-1}$ on $\overline{\Cm}$ by Lemma~\ref{LemCauchyBound}.

(ii) The first identity is \eqref{DispBoundaryValues} at $x=0$ since the function $\mathcal V_j(u)/(-u)=-\Wc_j^F(\vert u\vert)$ is even and integrable, so no principal value is needed and the integral is $-2\int_0^\infty\Wc_j^F$, while $\mathcal V_j(0)=0$. The second identity follows from \eqref{DefWeightedDensity} by the change of variables $r=n\omega$. By Parseval's identity on each orbit, 
$$
\sum_{n\in\Z}\vert b_n^j\vert^2=\frac1{2\pi}\int_\T b^j(X(\varphi,H))^2d\varphi,
$$
so that, with \eqref{SymmetriesCS},
\[
4\sum_{n\ge1}\int_{\mathfrak M}F'\vert s_n\vert^2\frac{dH}\omega=\frac1\pi\iint F'(\HH_\eps)\sin^2x\,dxdv,
\]
\[
4\sum_{n\ge1}\int_{\mathfrak M}F'\vert c_n\vert^2\frac{dH}\omega=\frac1\pi\iint F'(\HH_\eps)\cos^2x\,dxdv-2\int_{\mathfrak M}F'\vert c_0\vert^2\frac{dH}\omega,
\]
which gives the formulas for $\ds(0)$ and $\dc(0)$. Moreover, $\ds(0)=0$ from Lemma~\ref{LemGoldstone}.

(iii) We apply \eqref{CauchyDivision} twice, to $\mathcal V_j$ and to $\mathcal V_j(u)/u=\Wc_j^F(\vert u\vert)$, which are Lipschitz and integrable and vanish at $u=0$. Since the second function is even, $\cC[\mathcal V_j/u](0)=0$, and we get
$$
\mathfrak d_j(\theta)-\mathfrak d_j(0)=2\sigma\theta\,\cC[\mathcal V_j/u](\theta)=2\sigma\theta^2\cC[\mathcal V_j/u^2](\theta).
$$
Here $\mathcal V_j(u)/u^2=\Wc_j^F(\vert u\vert)/u$ is odd, integrable and Lipschitz by Lemma~\ref{LemWeightedDensity}, so $e_j$ is continuous on $\overline{\Cm}$ and 
$$
e_j(0)=2\sigma\,\pv\!\int\Wc_j^F(\vert u\vert)u^{-1}(-u)^{-1}du=-4\sigma\int_0^\infty\Wc_j^F(r)r^{-2}dr.
$$
The last expression follows from \eqref{DefWeightedDensity} by the change of variables $r=n\omega$ again.
\end{proof}

The identity $\ds(\theta)=\theta^2e_s(\theta)$ is the precise form of the double zero of the sine channel at the origin. In the time domain it corresponds to the Jordan block $\partial_tb_S=\tau_S$ of the Galilean modes \eqref{GalileanModes}: the data $\tau_S$ and $b_S(0)$ give the solutions $\SS(t)=\sigma\eps$ and $\SS(t)=\sigma\eps t$ of \eqref{Volterra}, whose Laplace transforms $\sigma\eps/(i\theta)$ and $\sigma\eps/(i\theta)^2$ have poles at the origin which the double zero of $\ds$ exactly compensates in \eqref{AlgebraicRelation}.

\begin{remark}[relation with \cite{FHR21} and \cite{BGHP}]\label{RemDictionary}
In the attractive case, $N_c$ and $N_s$ are, up to normalization, the functions $Q_{\mathcal C}+Q_0$ and $-Q_{\mathcal S}$ of \cite[Section 5]{FHR21}, and \eqref{Volterra} are the Volterra equations of \cite[Proposition 2.3]{FHR21} with $K_{\mathcal C}=-\sigma N_c'$, $K_{\mathcal S}=-\sigma N_s'$.

In the notation of \cite{BGHP}, $\mathfrak d_c(\theta)=\langle\mathbf M(\theta)\sin x,\sin x\rangle/\Vert\sin x\Vert^2$ and $\mathfrak d_s(\theta)=\langle\mathbf M(\theta)\cos x,\cos x\rangle/\Vert\cos x\Vert^2$ for the $2\times2$ truncation of the dispersion operator $\mathbf M(\theta)=-\partial_x^{-1}\mathcal L\partial_x^{-1}+i\theta\mathbf N(\theta)$ of \cite[Section 5.1, (5.4)--(5.5)]{BGHP} to the first harmonic, and \eqref{NHat} is \cite[(5.26)]{BGHP}.
\end{remark}

\subsection{The free magnetization}\label{SecFreeMagn}
We now study $\CC^o(t)$ and $\SS^o(t)$. The right-hand sides of \eqref{Volterra} are the magnetizations of the free evolution of $f_0$. By \eqref{Liouville} and \eqref{DefOrbitAverage}, with $f_{0,n}(H)$ the orbit Fourier coefficients of $f_0$ on each chart,
\begin{equation}\label{FreeMagnAngleEnergy}
\begin{split}
\CC^o(t)&=2\sum_{n\in\Z}\int_{\mathfrak M}c_n(H)\,f_{0,-n}(H)\,e^{int\omega(H)}\,\frac{dH}\omega,\\
\SS^o(t)&=2\sum_{n\in\Z}\int_{\mathfrak M}s_n(H)\,f_{0,-n}(H)\,e^{int\omega(H)}\,\frac{dH}\omega .
\end{split}
\end{equation}

\begin{lemma}[Static and dynamic parts of the free magnetization]\label{LemFreeMagn}
Let $f_0\in L^1\cap L^2(\T\times\R)$. Then $\CC^o=\CC^{st}+\CC^{d}$ and $\SS^o=\SS^{d}$, where the static part $\CC^{st}$ is given by
\begin{equation}\label{StaticFreeMagn}
\CC^{st}:=2\int_{\mathfrak M}c_0(H)\langle f_0\rangle(H)\frac{dH}\omega=\frac1\pi\iint_{\T\times\R}\langle\cos x\rangle_{\HH_\eps}(x,v)\,f_0(x,v)\,dxdv,
\end{equation}
$\langle\cos x\rangle_{\HH_\eps}(x,v)=c_0(\HH_\eps(x,v))$ being the orbit average of $\cos x$ regarded as a function on phase space, and where the dynamic parts, given by the terms $n\ne0$ of \eqref{FreeMagnAngleEnergy}, satisfy
\begin{equation}\label{DynamicFreeMagn}
\Vert\CC^d\Vert_{L^2(\R)}+\Vert\SS^d\Vert_{L^2(\R)}\lesssim\Vert f_0\Vert_{L^2(\T\times\R)},
\end{equation}
with a constant depending only on $\sup_rW_c(r)+\sup_rW_s(r)$. 

In particular, if $f_0$ is \emph{well prepared},  then $\CC^o=\CC^d$ and $\SS^o=\SS^d$ are square integrable in time, with the bound \eqref{DynamicFreeMagn}.
\end{lemma}
\begin{proof}
The formula for $\CC^{st}$ is the term $n=0$ of \eqref{FreeMagnAngleEnergy}, and $s_0=0$. For the dynamic part we compute the Fourier transform in $t\in\R$ of $\CC^d$: since, in the sense of tempered distributions in $\tau$,
$$
\int_\R e^{int\omega(H)}e^{-it\tau}dt=2\pi\delta(\tau-n\omega(H))
$$ 
and $dH/\omega=\vert\widetilde D(\omega)\vert d\omega$ on each chart,
\[
\int_\R\CC^d(t)e^{-it\tau}dt=4\pi\sum_{n\ne0}\frac1{\vert n\vert}\sum_\sharp\Big[c_n\,f_{0,-n}\,\vert\widetilde D\vert\Big]_\sharp\Big(\omega=\frac\tau n\Big),
\]
the bracket being $0$ when $\tau/n$ is not in the frequency range of the chart (for $\tau>0$ only $n>0$ contributes, and the two free families give the factor $2$ of \eqref{DefWeights}). By the Cauchy--Schwarz inequality in $(n,\sharp)$ and the definition \eqref{DefWeights} of $W_c$ (note that $\vert\widetilde D(\omega)\vert=\vert D(\omega/\sqrt\eps)\vert$),
\[
\Big\vert\int_\R\CC^d e^{-it\tau}dt\Big\vert^2\le16\pi^2\Big[\sum_{n\ne0,\sharp}\frac{\vert c_n\vert^2\vert\widetilde D\vert}{\vert n\vert}\Big]\Big[\sum_{n\ne0,\sharp}\frac{\vert f_{0,-n}\vert^2\vert\widetilde D\vert}{\vert n\vert}\Big]\le16\pi^2\,W_c\Big(\frac{\vert\tau\vert}{\sqrt\eps}\Big)\sum_{n\ne0,\sharp}\frac{\vert f_{0,-n}\vert^2\vert\widetilde D\vert}{\vert n\vert}\Big(\frac\tau n\Big),
\]
and integrating in $\tau$, 
$$
\int_\R\frac{1}{\vert n\vert}[\vert f_{0,-n}\vert^2\vert\widetilde D\vert](\tau/n)\,d\tau=\int\vert f_{0,-n}\vert^2\vert\widetilde D\vert d\omega=\int\vert f_{0,-n}(H)\vert^2\frac{dH}\omega,
$$
so that by Plancherel in $t$ and Parseval in $\varphi$,
\[
\Vert\CC^d\Vert_{L^2_t}^2\le8\pi\sup W_c\sum_{n\in\Z}\int_{\mathfrak M}\vert f_{0,n}\vert^2\frac{dH}\omega=4\sup W_c\iint\vert f_0\vert^2dxdv .\qedhere
\]
\end{proof}

\subsection{Growing modes}\label{SecGrowingModes}
\begin{proposition}[spectral instability]\label{PropGrowingMode}
Let $\theta_*\in\Cm$ and $\lambda:=i\theta_*$, so that $\Re\lambda>0$. If $\dc(\theta_*)=0$, then $e^{\lambda t}(f_*,\psi_*)$ with
\begin{equation}\label{GrowingMode}
\psi_*(x)=\cos x,\qquad f_*(x,v):=F'(\HH_\eps)\Big[-\psi_*(x)+\int_0^\infty\lambda e^{-\lambda t}\psi_*\big(X(x,v,-t)\big)dt\Big]
\end{equation}
is a solution of \eqref{LVHMF}, and so are its real and imaginary parts. The same holds with $\psi_*=\sin x$ if $\ds(\theta_*)=0$.

Conversely, if \eqref{LVHMF} has a solution of the form $e^{\lambda t}(f,\psi)$ with $\Re\lambda>0$, $\langle v\rangle^2f\in L^\infty$ and $\psi\not\equiv0$, then $\dc(-i\lambda)\ds(-i\lambda)=0$.
\end{proposition}
\begin{proof}
Let
$$
u:=\int_0^\infty\lambda e^{-\lambda t}\psi_*\circ\Phi_\eps^{-t}dt
$$
where the integral converges absolutely since $\Re\lambda>0$. Since 
$$
\frac{d}{ds}(g\circ\Phi_\eps^s)=\{g,\HH_\eps\}\circ\Phi_\eps^s
$$ 
for any $g$ and since
$$
\{F'(\HH_\eps)g,\HH_\eps\}=F'(\HH_\eps)\{g,\HH_\eps\},
$$
an integration by parts in $t$ gives $\{u,\HH_\eps\}=\lambda\psi_*-\lambda u$, while $\{\psi_*,\HH_\eps\}=v\partial_x\psi_*$. Hence
\[
\lambda f_*+\{f_*,\HH_\eps\}=F'(\HH_\eps)\big[-\lambda\psi_*+\lambda u-v\partial_x\psi_*+\lambda\psi_*-\lambda u\big]=-vF'(\HH_\eps)\partial_x\psi_*=\{\mu_S,\psi_*\},
\]
which is \eqref{LVHMF} for $e^{\lambda t}(f_*,\psi_*)$ provided $\phi[f_*]=\psi_*$. By parity $\SS[f_*]=0$, and by \eqref{DefN}, 
$$
\CC[f_*]=-N_c(0)+\int_0^\infty\lambda e^{-\lambda t}N_c(t)dt=-N_c(0)+i\theta_*\widehat{N_c}(\theta_*),
$$
so that 
$$
\phi[f_*]=-\sigma\CC[f_*]\cos x=[1-\dc(\theta_*)]\cos x=\cos x.
$$
For the converse, apply Proposition~\ref{PropDispersionRelation} to $f_0=f$. We have $\CC(t)=e^{\lambda t}\CC[f]$, $\SS(t)=e^{\lambda t}\SS[f]$, so that for $\Im\theta<-\Re\lambda$, $\widehat\CC(\theta)=\CC[f]\,(i\theta-\lambda)^{-1}$, which has a pole at $\theta=-i\lambda\in\Cm$, while $\widehat{\CC^o}$ is holomorphic in $\Cm$ since $\vert\CC^o(t)\vert\lesssim\Vert f\Vert_{L^1}$.
By \eqref{AlgebraicRelation} and analytic continuation, $\dc(\theta)\widehat\CC(\theta)$ is holomorphic near $-i\lambda$, so that $\dc(-i\lambda)=0$ if $\CC[f]\ne0$, and likewise $\ds(-i\lambda)=0$ if $\SS[f]\ne0$.
\end{proof}

\section{Homogeneous equilibria and small steady states}\label{SecSteady}

\subsection{The dielectric function of a homogeneous profile}\label{SecHomog}

Let 
$$
\mu_h\in\Hs:=\{\mu_h\in W^{1,\infty}(\R):\ \Vert\mu_h\Vert_{\ED_0}<\infty\},
$$
where $\Vert\mu_h\Vert_{\ED_0}=\Vert\langle v\rangle^2\mu_h'\Vert_{W^{1,\infty}}$ is the norm \eqref{DefED0norm}. Its dielectric function \eqref{DefHM} is 
$$
\HM_\sigma[\mu_h]=1+\sigma\cC[\check\mu_h']
$$
with $\check\mu_h(v)=\mu_h(-v)$, and that of the reflected mode is $\HM_\sigma[\check\mu_h]=1+\sigma\cC[\mu_h']$.

We say that $\mu_h$ is \emph{spectrally unstable} if $\HM_\sigma[\mu_h]$ or $\HM_\sigma[\check\mu_h]$ vanishes somewhere in $\Cm$, and we recall that $\Hst$ denotes the stable set \eqref{DefStableSet}. The following proposition is the restriction to the first harmonic of \cite[Proposition 2.1]{BGHP}, whose proof applies verbatim (with $\xi=\pm1$ only, and the sign $\sigma$ inserted). We thus only sketch it.

\begin{proposition}[The stable set, its boundary, and the dichotomy]\label{PropStable}
Let $\mu_h\in\Hs$. The functions $\HM_\sigma[\mu_h]$ and $\HM_\sigma[\check\mu_h]$ are holomorphic in $\Cm$, continuous on $\overline{\Cm}$, and
\begin{enumerate}
\item[(i)] (Lipschitz dependence and behaviour at infinity) for $\mu,\tilde\mu\in\Hs$,
\begin{equation}\label{HMLipschitz}
\sup_{\Im\theta\le0}\big\vert\HM_\sigma[\mu](\theta)-\HM_\sigma[\tilde\mu](\theta)\big\vert\lesssim\Vert\mu-\tilde\mu\Vert_{\ED_0},
\quad
\sup_{\Im\theta\le0}\frac{\langle\theta\rangle}{\log(2+\vert\theta\vert)}\big\vert\HM_\sigma[\mu](\theta)-1\big\vert\lesssim\Vert\mu\Vert_{\ED_0};
\end{equation}
\item[(ii)] (the marginal zero is simple) if $\HM_\sigma[\mu_h](0)=0$ and $\mu_h''$ is Lipschitz and integrable, then
\begin{equation}\label{SimpleRoot}
\HM_\sigma[\mu_h](\theta)=w\,\theta+o(\vert\theta\vert)\quad\text{uniformly on }\overline{\Cm},\qquad w:=\sigma\Big[\pv\!\!\int_\R\frac{\mu_h''(v)}{v}\,dv+i\pi\mu_h''(0)\Big].
\end{equation}
In particular, $w\ne0$ as soon as $\mu_h''(0)\ne0$. 
For even profiles $w=i\pi\sigma\mu_h''(0)=i\pi\sigma F'(0)$;

\item[(iii)] (Penrose $\Rightarrow$ damping) if $\mu_h\in\Hst$, then 
$$
c:=\inf_{\Im\theta\le0}\min\Bigl\{\vert\HM_\sigma[\mu_h]\vert,\vert\HM_\sigma[\check\mu_h]\vert\Bigr\}>0,
$$
the linearization of \eqref{VHMF} at $\mu_h$ has no growing mode, and for every solution with $\langle v\rangle^2f_0\in L^\infty$ its magnetization satisfies $$\int_0^\infty\vert\CC[f]\vert^2+\vert\SS[f]\vert^2\,dt\lesssim c^{-2}\Vert\langle v\rangle^2f_0\Vert_{L^\infty}^2;
$$
\item[(iv)] (openness and boundary) $\Hst$ is open in $\Hs$. If $\mu_h\in\partial\Hst$, then neither $\HM_\sigma[\mu_h]$ nor $\HM_\sigma[\check\mu_h]$ vanishes in $\Cm$, and one of them vanishes at some real $\theta_0$. The boosted profile $\mu_h(\cdot-\theta_0)$ (resp.\ $\check\mu_h(\cdot-\theta_0)$), for which $\HM_\sigma[\mu_h(\cdot-\theta_0)](\theta)=\HM_\sigma[\mu_h](\theta+\theta_0)$, then satisfies \ref{G1}. 

Conversely, if $\mu_h''$ is Lipschitz, if neither $\HM_\sigma[\mu_h]$ nor $\HM_\sigma[\check\mu_h]$ has a zero in $\Cm$, if their only real zero is $\theta=0$, and if $\mu_h''(0)\ne0$, then $\mu_h\in\partial\Hst$;
\item[(v)] (the dichotomy) for an even germ $\mu_0\in\germ$ exactly one of the following holds: \eqref{SCcond} fails and $\mu_0\in\partial\Hst$, or \eqref{SCcond} holds and $\mu_0$ is an interior point of $\Hs\setminus\overline{\Hst}$. In the first case there is $c_*=c_*(\mu_0)>0$ such that
\begin{equation}\label{LowerBoundGerm}
\vert\HM_\sigma[\mu_0](\theta)\vert\ge c_*\min\{1,\vert\theta\vert\}\qquad\text{for all }\Im\theta\le0 .
\end{equation}
\end{enumerate}
\end{proposition}

\begin{proof}
The holomorphy, the continuity up to the real axis and \eqref{HMLipschitz} follow from Lemma~\ref{LemCauchyBound} applied to $f=\check\mu_h'$ and $f=\mu_h'$, which are Lipschitz and integrable with the weight $\langle v\rangle^2$ by definition of $\Vert\cdot\Vert_{\ED_0}$. The bound at infinity (in fact $O(\langle\theta\rangle^{-1})$, the logarithm being there only to accommodate the weaker norm $\ED_0$ in later uses) follows from splitting $\cC f(\theta)$ at $\vert u-\theta\vert\le\vert\theta\vert/2$.

(ii) is the Plemelj formula applied to $\partial_\theta\HM_\sigma[\mu_h]=\sigma\cC[\check\mu_h'']$, which is continuous on $\overline{\Cm}$ by Lemma~\ref{LemCauchyBound}, with value 
$$
\sigma \Bigl[\pv\!\int\check\mu_h''(u)(-u)^{-1}du+i\pi\check\mu_h''(0) \Bigr]=w
$$ 
at $\theta=0$. For even profiles $\mu_h''/v$ is odd and the principal value vanishes. 

(iii) is the standard Landau--Penrose argument: the magnetization of a solution satisfies the Volterra equations 
$$
\CC(t)=\CC^o(t)-\sigma\int_0^t k_c(t-s)\CC(s)ds,
\qquad
\SS(t)=\SS^o(t)-\sigma\int_0^tk_s(t-s)\SS(s)ds
$$
with $k_{c},k_s$ explicit and bounded (this is Proposition~\ref{PropDispersionRelation} at $\eps=0$, where the orbits are straight lines, the angle is $x-vt$ and the Fourier coefficients of $\cos x$, $\sin x$ are $c_{\pm1}=1/2$, $s_{\pm1}=\mp i/2$), whose Laplace transforms are $\widehat\CC=\widehat{\CC^o}/\HM$, $\widehat\SS=\widehat{\SS^o}/\HM$ on the even sector, and the product of the two dielectric functions appears in the general case; one concludes by the Paley--Wiener theorem exactly as in \cite[Section 4.1]{BGHP}. 

(iv) and (v) are proved as in \cite[Section 4.1]{BGHP}: the openness follows from \eqref{HMLipschitz} and Rouch\'e's theorem, the description of the boundary from \eqref{SimpleRoot} and the perturbation $\mu_h+t\nu$ of the proof of \cite[Proposition 2.1(iii)]{BGHP}, and \eqref{LowerBoundGerm} from \eqref{SimpleRoot}, \ref{G3}, \eqref{HMLipschitz} and compactness.
\end{proof}

For even profiles, the expansion \eqref{SimpleRoot} has an explicit remainder, which we shall use several times.

\begin{lemma}[Even profiles at the origin]\label{LemHMQuadratic}
Let $\mu=F(v^2/2)$ be even with $\Vert F\Vert_{\ED([0,\infty))}\le2M$. Then, for all $\Im\theta\le0$,
\begin{equation}\label{HMQuadratic}
\begin{gathered}
\HM_\sigma[\mu](\theta)=\HM_\sigma[\mu](0)+i\pi\sigma F'(0)\,\theta+\sigma\theta^2\,\cC[\mathfrak g](\theta),\\ \mathfrak g(u):=\frac{F'(u^2/2)-F'(0)}u,\qquad\sup_{\Im\theta\le0}\vert\cC[\mathfrak g](\theta)\vert\le C(M).
\end{gathered}
\end{equation}
\end{lemma}
\begin{proof}
By \eqref{DefCauchy}, $\HM_\sigma[\mu]=1+\sigma\cC[h]$ with $h(u)=-\mu'(-u)=u\,\mathfrak f(u)$, $\mathfrak f(u):=F'(u^2/2)$. Both $h$ and $\mathfrak f$ are Lipschitz and integrable, $h(0)=0$, and $\mathfrak f$ is even, so that $\cC[\mathfrak f](0)=i\pi F'(0)$. Applying \eqref{CauchyDivision} to $h$ and then to $\mathfrak f$,
$$
\cC[h](\theta)-\cC[h](0)=\theta\,\cC[\mathfrak f](\theta)=i\pi F'(0)\,\theta+\theta^2\,\cC[\mathfrak g](\theta),
$$
which is the identity. The function $\mathfrak g$ is odd, with $\vert\mathfrak g(u)\vert\le\Vert F''\Vert_{L^\infty}\vert u\vert/2$ for $\vert u\vert\le1$ and $\vert\mathfrak g(u)\vert\le2\Vert F'\Vert_{L^\infty}/\vert u\vert$ for $\vert u\vert\ge1$, so $\mathfrak g\in L^\infty\cap(L^1+L^2)$, and $\mathfrak g'(u)=F''(u^2/2)-\mathfrak g(u)/u$ is bounded by $\frac32\Vert F''\Vert_{L^\infty}\le3M$. Lemma~\ref{LemCauchyBound} (in its $L^1+L^2$ form) bounds $\cC[\mathfrak g]$ uniformly on $\overline{\Cm}$ by $C(M)$, and shows that it is continuous there.
\end{proof}

\subsection{Proof of  Corollary~\ref{CorSign}. \label{RemEvenZeros}}

For an even profile, $\HM_\sigma[\mu_h](-\bar\theta)=\overline{\HM_\sigma[\mu_h](\theta)}$, so that the zeros in $\Cm$ are symmetric with respect to the imaginary axis, and on the imaginary axis $\theta=-i\beta$, $\beta>0$, we have
\begin{equation}\label{HMImaginaryAxis}
\HM_\sigma[\mu_h](-i\beta)=1-\sigma\int_\R\frac{v\,\mu_h'(v)}{v^2+\beta^2}\,dv=1-\sigma\int_\R F'(v^2/2)\,dv+\sigma\int_\R F'\Big(\frac{v^2}2\Big)\frac{\beta^2}{v^2+\beta^2}\,dv\in\R .
\end{equation}
For a marginal profile the first two terms cancel. Thus $\HM_\sigma[\mu_h](-i\beta)=\sigma\pi\beta F'(0)+o(\beta)$ as $\beta\to0^+$ and $\HM_\sigma[\mu_h](-i\beta)\to1$ as $\beta\to\infty$. Hence the number of zeros on the negative imaginary axis, counted with multiplicity, is odd exactly when $\sigma F'(0)<0$, and since the other zeros come in pairs, the number $N$ of zeros in $\Cm$ is odd if and only if $\sigma F'(0)<0$. This proves the first two assertions of Corollary~\ref{CorSign}.

\medskip

For (iii), we count the zeros with the Nyquist curve $x\mapsto\HM_\sigma[\mu_h](x-i0)$, $x\in\R$, as in \cite{Pe}. By the argument principle applied to $\Cm$ with the origin excised by a small half-disc, $N$ is \emph{minus} the winding number around the origin of the curve traversed with $x$ increasing, the real axis being replaced near $x=0$ by the half-circle $\theta=\delta e^{i\varphi}$, $\pi\le\varphi\le2\pi$ (the curve tends to $1$ at both ends). By the Plemelj formula, $\Im\HM_\sigma[\mu_h](x-i0)=\sigma\pi xF'(x^2/2)$ vanishes only at $x=0$ and at $x=\pm v_k$, $v_k:=\sqrt{2e_k}$, where $e_1<\dots<e_m$ are the points where $F'$ changes sign, and $\Re\HM_\sigma[\mu_h](\pm v_k-i0)=1-\sigma P(v_k)$, where 
$$
P(x):=\int_\R\frac{\mu_h(v)-\mu_h(x)}{(v-x)^2}dv
$$
is the Penrose integral. Since $\HM_\sigma[\mu_h](\theta)=i\sigma\pi F'(0)\theta+o(\theta)$ on $\overline{\Cm}$, the half-circle is mapped onto a half-circle around the origin which crosses the negative real axis, counterclockwise, exactly when $\sigma F'(0)<0$; the points $\pm v_k$ are crossings of the negative real axis exactly when $\sigma P(v_k)>1$, the two crossings $\pm v_k$ have the same orientation, counterclockwise if $\sigma F'$ changes from $+$ to $-$ at $e_k$ and clockwise otherwise. Hence
\begin{equation}\label{NyquistCount}
N=-\mathbf 1_{\sigma F'(0)<0}-2\sum_{k=1}^ms_k\,\mathbf 1_{\sigma P(v_k)>1},\qquad s_k=\pm1\ \text{if $\sigma F'$ changes from $\pm$ to $\mp$ at $e_k$}.
\end{equation}
When $\sigma=+1$, $F\ge0$ tends to $0$ at infinity, so that $F'\le0$ near infinity, and marginality, $\sigma\int_\R F'(v^2/2)dv=1$, forces at least one sign change. 

Let $\sigma=+1$ and let $F'$ have at most two sign changes: its sign pattern is $(+,-)$ or $(-,+,-)$. In the first case $v_1$ is the global maximum of $\mu_h$, so that $P(v_1)\le0$ and $N=0$; in the second case $N=-1+2\cdot\mathbf 1_{P(v_1)>1}-2\cdot\mathbf 1_{P(v_2)>1}\ge0$ forces $N=1$ (and $P(v_1)>1\ge P(v_2)$). 

Let $\sigma=-1$ and let $F'$ have at most one sign change. Marginality, $\int_\R F'(v^2/2)dv=-1$, forces $F'<0$ somewhere, so that the pattern is $(-)$, $(+,-)$ or $(-,+)$. For the pattern $(-)$, $N=0$ since there is no crossing at all (this is also seen directly: at a zero $\theta=a-ib$, $b>0$, of $\HM_{-1}[\mu_h]$, the vanishing of the imaginary part and marginality give 
$$
\Re\HM_{-1}[\mu_h](\theta)=-(a^2+b^2)\int_\R F'(v^2/2)\big((v+a)^2+b^2\big)^{-1}dv>0,
$$
a contradiction). For $(+,-)$, $N=-1+2\cdot\mathbf 1_{-P(v_1)>1}\ge0$ forces $N=1$. For $(-,+)$, $\sigma F'(0)>0$ and $\sigma F'$ changes from $+$ to $-$ at $e_1$, so that $N=-2\cdot\mathbf 1_{-P(v_1)>1}\ge0$ forces $N=0$. This proves Corollary~\ref{CorSign}(iii). When $\sigma=-1$ and $F'$ has the pattern $(-,+,-)$, on the other hand, \eqref{NyquistCount} gives $N=2\cdot\mathbf 1_{-P(v_2)>1}-2\cdot\mathbf 1_{-P(v_1)>1}\in\{0,2\}$, and both values occur (Appendix~\ref{SecUnstableGerms}): the dimple criterion of \cite[Corollary 2.2(iii)]{BGHP} does not carry over to the attractive model beyond one sign change.

\subsection{Steady states near a homogeneous equilibrium}\label{SecSmallSteady}
We now study the inhomogeneous steady states $\mu_S=F(\HH_\eps)$ with $\eps$ small. We first record the elementary consequences of \eqref{SC}. We recall that 
$$
G[F](y)=\int_\R F(v^2/2-y)\,dv,
$$
and that $\HM_\sigma[\mu_F](0)=1+\sigma G[F]'(0)$.

\begin{lemma}[Smoothness of $G$]\label{LemSagdeev}
If $\Vert F\Vert_{\ED([-\delta,\infty))}\le M$, then $G[F]\in C^{4,1/2}([-\delta,\delta])$ with norm $\lesssim M$, uniformly in $\delta\le1$.
\end{lemma}
\begin{proof}
For $\vert y\vert\le\delta$ we may differentiate under the integral sign, 
\begin{equation} \label{DerivativesG}
G[F]^{(a)}(y)=(-1)^aG[\partial_e^aF](y),
\end{equation}
where $a\le4$, and writing 
$$
G[g](y)=\sqrt2\int_\R g(e)(e+y)_+^{-1/2}de,
$$
we obtain
\[
\big\vert G[\partial_e^4F](y)-G[\partial_e^4F](y')\big\vert\le\sqrt2\,M\int_{-\delta}^\infty\frac{\vert(e+y)_+^{-1/2}-(e+y')_+^{-1/2}\vert}{\langle e\rangle^5}\,de\lesssim M\vert y-y'\vert^{1/2}.\qedhere
\]
\end{proof}

\begin{lemma}[Limits of steady states are marginal]\label{LemGermsHMF}
Let $\mu_n=F_n(\HH_{\eps_n})$ be steady states of \eqref{VHMF} with $\eps_n\to0$, $\Vert F_n\Vert_{\ED([-2\eps_n,\infty))}\le M$ and $\Vert\mu_{F_n}-\mu_0\Vert_{\ED_0}\to0$. Then $\HM_\sigma[\mu_0](0)=0$.
\end{lemma}
\begin{proof}
Write $G_n=G[F_n]$. By Lemma~\ref{LemSagdeev}, $G_n(y)=G_n(0)+G_n'(0)y+O(My^2)$ for $0\le y\le2\eps_n$, and inserting this in \eqref{SC}, 
we obtain
$\eps_n=-\sigma G_n'(0)\,\eps_n+O(M\eps_n^2)$, i.e. $\HM_\sigma[\mu_{F_n}](0)=1+\sigma G_n'(0)=O(M\eps_n)\to0$.
Moreover, $\HM_\sigma[\mu_{F_n}](0)\to\HM_\sigma[\mu_0](0)$ by \eqref{HMLipschitz}.
\end{proof}

The following lemma records the quantitative information on the box which we shall use.

\begin{lemma}[The box]\label{LemBox}
Let $\mu_0=F_0(v^2/2)\in\germ$ and $M=\Vert\mu_0\Vert_{\ED}$. There are $\eps_*\in(0,1]$, $r_0\in(0,1/2]$, $K_0\ge1$, $c'>0$ depending only on $\mu_0$ such that for every $\eps_0\le\eps_*$ and every $\mu_S=F(\HH_\eps)\in\BBox_{\eps_0}(\mu_0)$:
\begin{enumerate}
\item[(i)] (the free part) $\sup_{\Im\theta\le0}\vert\HM_\sigma[\mu_F](\theta)-\HM_\sigma[\mu_0](\theta)\vert\lesssim\eps_0$, and $\vert F'(0)-F_0'(0)\vert\le\eps_0$, so that $\vert F'(0)\vert\ge\frac12\vert F_0'(0)\vert>0$;
\item[(ii)] (the self-consistency relation) with $G=G[F]$ and $g_k:=G^{(k)}(0)$,
\begin{equation}\label{BoxExpansions}
\HM_\sigma[\mu_F](0)=1+\sigma g_1=-\sigma g_2\,\eps+O(\eps^2),\quad
\Lambda_F:=1-\frac\sigma\pi\iint_{\T\times\R}F'(\HH_\eps)\cos^2x\,dx\,dv=O(\eps^2);
\end{equation}
\item[(iii)] (lower bounds on the free part) $\vert\HM_\sigma[\mu_F](\theta)\vert\ge c'\vert\theta\vert$ for $K_0\eps\le\vert\theta\vert\le r_0$, $\Im\theta\le0$, and $\vert\HM_\sigma[\mu_F](\theta)\vert\ge\frac12$ for $\vert\theta\vert\ge R_0(\mu_0)$. 

If moreover $\mathcal K\subset\{\Im\theta\le0,\ \vert\theta\vert\ge r_0\}$ is compact and $\HM_\sigma[\mu_0]$ has no zero on $\mathcal K$, there are $c_{\mathcal K}>0$ and $\eps_{\mathcal K}\in(0,\eps_*]$ with $\vert\HM_\sigma[\mu_F]\vert\ge c_{\mathcal K}$ on $\mathcal K$ when $\eps_0\le\eps_{\mathcal K}$. In particular, if \eqref{SCcond} fails, there is $c_1=c_1(\mu_0)>0$ such that, for $\eps_0\le\eps_*$,
\begin{equation}\label{LowerBoundFree}
\vert\HM_\sigma[\mu_F](\theta)\vert\ge c_1\min\{1,\vert\theta\vert\}\qquad\text{for }\Im\theta\le0,\ \vert\theta\vert\ge K_0\eps .
\end{equation}
\end{enumerate}
\end{lemma}

\begin{proof}
(i) is \eqref{HMLipschitz} and \ref{B1}, since $\vert F'(0)-F_0'(0)\vert=\vert\mu_F''(0)-\mu_0''(0)\vert\le\Vert\mu_F-\mu_0\Vert_{\ED_0}$.

(ii) By \ref{B3} and \eqref{DerivativesG}, $G$ is $C^4$ on $[0,2\eps]$ with $\Vert G\Vert_{C^4}\lesssim M$, so that 
$$
G(\psi)=g_0+g_1\psi+\frac{g_2}2\psi^2+O(M\psi^3)
$$ 
for $\psi=\eps(1+\cos x)\in[0,2\eps]$. 
The self-consistency relation \eqref{SC} gives
\[
\eps=-\sigma\big[g_1\eps+g_2\eps^2\big]+O(M\eps^3),
\]
which is the first identity. For the second, 
$$
\frac1\pi\iint F'(\HH_\eps)\cos^2x\,dxdv=-\frac1\pi\int_\T G'(\psi_\eps(x))\cos^2x\,dx
$$ 
by \eqref{DerivativesG}, and $G'(\psi)=g_1+g_2\psi+O(M\psi^2)$, $\int_\T(1+\cos x)\cos^2x\,dx=\pi$ give
\[
\Lambda_F=1+\sigma g_1+\sigma g_2\eps+O(M\eps^2)=O(M\eps^2)
\]
by the first identity.

(iii) By \ref{B3}, Lemma~\ref{LemHMQuadratic} applies to $\mu_F$: for $\Im\theta\le0$,
\[
\HM_\sigma[\mu_F](\theta)=\HM_\sigma[\mu_F](0)+i\pi\sigma F'(0)\,\theta+\sigma\theta^2\,\cC[\mathfrak g](\theta),\qquad\vert\cC[\mathfrak g](\theta)\vert\le C_1=C_1(M).
\]
Since $\vert F'(0)\vert\ge\frac12\vert F_0'(0)\vert$ by (i) and $\vert\HM_\sigma[\mu_F](0)\vert\le C(M)\eps$ by \eqref{BoxExpansions}, we get, for $\vert\theta\vert\le r_0:=\min\{\frac12,\pi\vert F_0'(0)\vert/(4C_1)\}$,
\[
\vert\HM_\sigma[\mu_F](\theta)\vert\ge\vert\theta\vert\Big(\frac\pi2\vert F_0'(0)\vert-C_1\vert\theta\vert\Big)-C(M)\eps\ge\frac\pi4\vert F_0'(0)\vert\,\vert\theta\vert-C(M)\eps,
\]
which gives the first bound with $c'=\frac\pi8\vert F_0'(0)\vert$ and $K_0=\max\{1,8C(M)/(\pi\vert F_0'(0)\vert)\}$. The bound at infinity is \eqref{HMLipschitz} for $\mu_F$, whose $\ED_0$ norm is $\lesssim M+1$. The bound on $\mathcal K$ follows from the continuity of $\HM_\sigma[\mu_0]$, compactness and (i), after reducing $\eps_0$ to some $\eps_{\mathcal K}\le\eps_*$. Finally, if \eqref{SCcond} fails, by \eqref{LowerBoundGerm} the only zero of $\HM_\sigma[\mu_0]$ in $\overline{\Cm}$ is $\theta=0$, and \eqref{LowerBoundFree} follows from the three bounds with $\mathcal K=\{\Im\theta\le0,\ r_0\le\vert\theta\vert\le R_0\}$.
\end{proof}

\begin{remark}\label{RemElongated}
Condition~\ref{B1} only requires the free part of a wave to be within
$\eps_0$ of the germ, while condition~\ref{B2} only requires its
magnetization to satisfy $\eps\le\eps_0$. The two scales are genuinely
different: a wave with $\eps\ll\eps_0$ may be at distance $\sim\eps_0$
from $\mu_0$, much farther than its own magnetization. This is why we
keep $\eps$ and $\eps_0$ separate, and why $\mu_0$ should be thought of
as a label for the box rather than as an approximation of each wave in it.
\end{remark}

\subsection{Bifurcation curves}\label{SecCurves}
Every small box is nonempty. The construction is much simpler than in \cite[Section 4.2]{BGHP}, since the self-consistency relation is a single scalar equation and we can choose the energy profile to be nonnegative.

\begin{proposition}[Curves of steady states]\label{PropCurves}
Let $\mu_0=F_0(v^2/2)\in\germ$, let $\delta_0>0$, let $F_0$ be extended to $[-\delta_0,\infty)$ with $\Vert F_0\Vert_{\ED([-\delta_0,\infty))}\le\frac32\Vert\mu_0\Vert_{\ED}$\footnote{for instance by its Taylor polynomial of degree $4$ at $0^+$, for $\delta_0$ small.}, and let $W\in\ED([-\delta_0,\infty))$ with $\int_\R W'(v^2/2)\,dv\ne0$. Then there are $\eps_1>0$ and a $C^2$ function $s:[0,\eps_1)\to\R$ with $s(0)=0$ such that
\[
\mu_\eps:=F_\eps(\HH_\eps),\qquad F_\eps:=F_0+s(\eps)W,\qquad 0<\eps<\eps_1,
\]
is a steady state of \eqref{VHMF}. One has 
$$
s(\eps)=\lambda\eps+O(\eps^{2}),
\qquad 
\lambda=\int_\R F_0''(v^2/2)dv\big/\int_\R W'(v^2/2)dv,
$$
and, given $\eps_0$, \ref{B1}-\ref{B3} hold for $\eps$ small enough. The curve can be chosen in the smaller class $F_0+sW$ with $W$ supported in any given open subset of $(0,\infty)$, and any extension of $F_0$ to $[-\delta_0,0)$ in $\ED$ gives a curve: the trapped part is arbitrary. Moreover, if $F_0\ge0$ on $[0,\infty)$ and $F_0(0)>0$, one can choose $W\in C_c^\infty((0,\infty))$ so that $\mu_\eps\ge0$ for all sufficiently small $\eps>0$.  Whenever $F_\eps\ge0$ on $[-2\eps,\infty)$, these bounds give $\mu_\eps\in\BBox_{\eps_0}(\mu_0)$ for $\eps$ small enough.
\end{proposition}

\begin{proof}
For $F\in\ED([-\delta_0,\infty))$ and $0\le\eps\le\delta_0/2$ set
\[
\widetilde{\mathcal G}(F,\eps):=1+\frac\sigma{\pi\eps}\int_\T\big[G[F](\eps(1+\cos x))-G[F](0)\big]\cos x\,dx\quad(\eps>0),\qquad\widetilde{\mathcal G}(F,0):=1+\sigma G[F]'(0),
\]
so that \eqref{SC} for $(F,\eps)$ with $\eps>0$ is equivalent to $\widetilde{\mathcal G}(F,\eps)=0$ . By Lemma~\ref{LemSagdeev}, $\widetilde{\mathcal G}$ is $C^2$ on $\ED([-\delta_0,\infty))\times[0,\delta_0/2]$.
Namely, it is linear in $F$ and $C^{3,1/2}$ in $\eps$, since $G[F]\in C^{4,1/2}$ and 
$$
\widetilde{\mathcal G}(F,\eps)=1+\frac\sigma\pi\int_\T\int_0^1G[F]'(t\eps(1+\cos x))(1+\cos x)\cos x\,dt\,dx.
$$
Moreover,
\[
\widetilde{\mathcal G}(F_0,0)=\HM_\sigma[\mu_0](0)=0,\qquad\partial_\eps\widetilde{\mathcal G}(F,0)=\sigma G[F]''(0),\qquad D_F\widetilde{\mathcal G}(F,\eps)[W]=\widetilde{\mathcal G}(W,\eps)-1,
\]
and $D_F\widetilde{\mathcal G}(F_0,0)[W]=\sigma G[W]'(0)=-\sigma\int_\R W'(v^2/2)dv\ne0$. The implicit function theorem applied to $(s,\eps)\mapsto\widetilde{\mathcal G}(F_0+sW,\eps)$ at $(0,0)$ gives the $C^2$ function $s(\eps)$ with $s'(0)=-\partial_\eps\widetilde{\mathcal G}/\sigma G[W]'(0)=\lambda$, hence $s(\eps)=\lambda\eps+O(\eps^2)$. For \ref{B1} and \ref{B3}, we have $\Vert\mu_{F_\eps}-\mu_0\Vert_{\ED_0}\lesssim\vert s(\eps)\vert$ and $\Vert F_\eps\Vert_{\ED([-2\eps,\infty))}\le\frac32\Vert\mu_0\Vert_{\ED}+C\vert s(\eps)\vert$.

Choose $0\ne W\in C_c^\infty(I)$, $W\ge0$, in a bounded interval $I\Subset(0,\infty)$ where $F_0>0$. Integration by parts gives $\int_\R W'(v^2/2)\,dv=2^{-1/2}\int_0^\infty W(e)e^{-3/2}\,de>0$. For small $\eps$ the correction preserves positivity on $\operatorname{supp}W$. If $F_0(0)>0$, the extension is also positive on $[-2\eps,0]$.

\end{proof}

\begin{remark}
Suppose $F_0(0)=0$ and $F_0\ge0$ on $[0,\infty)$. By \ref{G2}, $F_0'(0)>0$, so any $C^1$ extension of $F_0$ is negative just to the left of $0$. Since $\HH_\eps$ takes values down to $-2\eps$,
we put
\[
 B_\eps(e):=F_0(e+2\eps\chi(e)),
\]
where $0\le\chi\le1$ is smooth, compactly supported and equal to $1$ near $0$. For small $\eps>0$, the argument of $F_0$ is nonnegative for every $e\ge-2\eps$, so $B_\eps(e)\ge0$ there.

Choose a nonzero $W\ge0$ smooth and compactly supported in an interval where $F_0>0$. As in the proof of Proposition~\ref{PropCurves}, the scalar equation for $B_\eps+sW$ gives $s(\eps)=O(\eps)$. On $\operatorname{supp}W$, $B_\eps\to F_0$ uniformly and $\min_{\mathrm{supp}W}F_0>0$. Hence $B_\eps+s(\eps)W\ge0$
on $[-2\eps,\infty)$, and $\mu_\eps\ge0$. For $F_\eps=B_\eps+s(\eps)W$, the compact support of $\chi,W$ and the chain rule give $\|\mu_{F_\eps}-\mu_0\|_{\ED_0}\lesssim\eps$ and $\|F_\eps\|_{\ED([-2\eps,\infty))}\le(1+C\eps)\|\mu_0\|_{\ED}+C\eps$. Thus $\mu_\eps\in\BBox_{\eps_0}(\mu_0)$ for $\eps$ small enough.
\end{remark}

\section{Monotone steady states: proof of Theorem~\ref{ThmMonotone}}\label{SecMonotone}

In this section $\mu_S=F(\HH_\eps)$ is a steady state of arbitrary magnetization $\eps>0$ with $\Vert F\Vert_{\ED([-2\eps,\infty))}<\infty$ and $\sigma F'>0$ on $[-2\eps,\infty)$. By \eqref{DefWeightedDensity}, the weighted densities of frequencies then have a sign,
\begin{equation}\label{PositiveDensity}
\sigma\,\Wc_j^F(r)=\sum_{n\ge1}\frac1n\Big[2\sigma F'\big(H_f(\tfrac rn)\big)w_{j,f,n}+\sigma F'\big(H_\tau(\tfrac rn)\big)w_{j,\tau,n}\Big]\Big(\frac r{n\sqrt\eps}\Big)>0\qquad\text{for all }r>0,\ j\in\{c,s\},
\end{equation}
since every term is nonnegative and the term $n=1$ of the free orbits is positive: $c_1(h)\ne0$, $s_1(h)\ne0$ by \eqref{FreeFormulas}, and $D_f>0$. This is the only property of $F$ that we use, so that the argument is the same as in \cite[Section 5]{FHR21} for the cosine channel. The point is to carry it out for both channels, including the degenerate origin of the sine channel.

\begin{proof}[Proof of Theorem~\ref{ThmMonotone}]
We write 
$$
\mathfrak d_j(\theta)=1+4\sigma\int_0^\infty\Wc_j^F(r)\frac{r^2}{\theta^2-r^2}dr
$$ 
as in \eqref{DispCauchyForm}, with the boundary values \eqref{DispBoundaryValues}.

\medskip\noindent{\em Step 1: the imaginary axis.} For $\theta=-i\beta$, $\beta>0$,
\[
\mathfrak d_j(-i\beta)=1-4\int_0^\infty\sigma\Wc_j^F(r)\frac{r^2}{\beta^2+r^2}\,dr
\]
is real, continuous, strictly increasing in $\beta\in[0,\infty)$ by \eqref{PositiveDensity}, with limit $1$ as $\beta\to\infty$ (Proposition~\ref{PropDispProperties}(i)) and value $\mathfrak d_j(0)$ at $\beta=0$. Hence $\ds(-i\beta)>\ds(0)=0$ for $\beta>0$. Moreover, $\dc$ has no zero on $i\R_-$ if $\dc(0)>0$, and exactly one zero $-i\beta_*$, $\beta_*>0$, if $\dc(0)<0$.

\medskip\noindent{\em Step 2: off the axes.} Let $\theta=a-i\beta$ with $a\ne0$ and $\beta>0$. Since $\Im\theta^2=-2a\beta$,
\[
\Im\mathfrak d_j(\theta)=4\sigma\int_0^\infty\Wc_j^F(r)\,r^2\,\Im\frac1{\theta^2-r^2}\,dr=8a\beta\int_0^\infty\frac{\sigma\Wc_j^F(r)\,r^2}{\vert\theta^2-r^2\vert^2}\,dr,
\]
which has the sign of $a$ and does not vanish, by \eqref{PositiveDensity}.

\medskip\noindent{\em Step 3: the real axis.} For $x\in\R\setminus\{0\}$, \eqref{DispBoundaryValues} gives $\Im\mathfrak d_j(x-i0)=2\pi x\,\sigma\Wc_j^F(\vert x\vert)\ne0$.

\medskip\noindent{\em Step 4: uniform lower bounds.} By Steps 1--3, $\ds$ does not vanish on $\overline{\Cm}\setminus\{0\}$ and $\dc$ does not vanish on $\overline{\Cm}\setminus i\R_-$. If $\dc(0)>0$, $\dc$ does not vanish on $\overline{\Cm}$. Since $\dc$ is continuous on $\overline{\Cm}$ and tends to $1$ at infinity, in the latter case $m_c:=\inf_{\overline{\Cm}}\vert\dc\vert>0$. For the sine channel, Proposition~\ref{PropDispProperties}(iii) gives $\ds(\theta)=\theta^2e_s(\theta)$ with $e_s$ continuous on $\overline{\Cm}$ and 
$$ e_s(0)=-4\int_0^\infty\sigma\Wc_s^F(r)r^{-2}dr<0,
$$
hence there are $\theta_0>0$ and $m_1>0$ with $\vert e_s\vert\ge m_1$ on $\{\vert\theta\vert\le\theta_0\}$, and, by compactness and the limit at infinity, $m_2:=\inf\{\vert\ds(\theta)\vert:\Im\theta\le0,\ \vert\theta\vert\ge\theta_0\}>0$. Thus \eqref{AbstractLowerBounds} holds.

\medskip\noindent{\em Conclusion.} If $\dc(0)>0$, then $\dc(0)\ne0$, $\Jc\ne0$ by Lemma~\ref{LemCenteringIntegral}(i), and Proposition~\ref{PropDampingAbstract} shows that $\mu_S$ is linearly stable up to modulation: this is (i). If $\dc(0)<0$, Step~1 provides a zero $-i\beta_*\in\Cm$ of $\dc$, and Proposition~\ref{PropGrowingMode} provides the growing mode $e^{\beta_*t}(f_*,\cos x)$ of (ii).
\end{proof}

\begin{remark}\label{RemMonotoneComments}
By \eqref{StaticValues}, the condition $\dc(0)>0$ is equivalent to 
$$
1-\frac\sigma\pi\iint F'(\HH_\eps)\cos x[\cos x-\langle\cos x\rangle_{\HH_\eps}] \, dx dv >0,
$$
i.e.\ the criterion of \cite[Definition 2.7]{FHR21}. It holds for all the magnetized Maxwell--Boltzmann states \cite[Proposition 6.5]{FHR21}.

The case $\dc(0)=0$ is degenerate and excluded: by Lemma~\ref{LemStationary}, there is then a time-independent solution $f=F'(\HH_\eps)[\langle\cos x\rangle_{\HH_\eps}-\cos x]$ of \eqref{LVHMF} with zero orbit averages and nonzero potential, a neutral mode of the amplitude channel at the threshold of the criterion.

\end{remark}
\section{Small steady states: proofs of Theorems~\ref{ThmTwoScale} and~\ref{ThmMain}}\label{SecSmall}

In this section $\mu_0=F_0(v^2/2)\in\germ$ is a generic bifurcation germ, $M:=\Vert\mu_0\Vert_{\ED}$, and $\mu_S=F(\HH_\eps)\in\BBox_{\eps_0}(\mu_0)$ with $\eps_0\le\eps_*$, where $\eps_*$ is the constant of Lemma~\ref{LemBox}.
Recall that \ref{B3} gives $\vert\partial_e^aF(e)\vert\le2M\langle e\rangle^{-1-a}$ for $e\ge-2\eps$ and $0\le a\le4$, and that $\vt=\theta/\sqrt\eps$ is the Laplace variable at the trapping scale.

We first study the universal functions \eqref{DefUniversalIntro}, then prove the two-scale expansion of Theorem~\ref{ThmTwoScale}, and finally deduce Theorem~\ref{ThmMain} and Corollary~\ref{CorSign}.

\subsection{The universal functions}\label{SecUniversal}
By Lemma~\ref{LemWeights}, $W_j$ is bounded and $W_j-1/2=O(s^{-4})$, so that the integrals in \eqref{DefUniversalIntro} converge absolutely for $\Im\vt<0$. Writing $W_j=(W_j-1/2)+1/2$ and using \eqref{ElementaryIntegral} and the sum rules \eqref{WeightsSumRules} with $\kappa_s:=0$, $\kappa_c:=\kappa$, so that 
$$
4\int_0^\infty(W_j-\frac12)=-\kappa_j,
$$
we obtain the representations
\begin{equation}\label{UniversalCauchy}
\begin{gathered}
\mathfrak p_j(\vt)=i\pi\vt+4\int_0^\infty\Big(W_j(s)-\frac12\Big)\frac{s^2}{\vt^2-s^2}\,ds=i\pi\vt+2\,\cK\Big[s\Big(W_j-\frac12\Big)\Big](\vt),\\
\mathfrak p_j(\vt)-\kappa_j=4\int_0^\infty W_j(s)\frac{\vt^2}{\vt^2-s^2}\,ds,
\end{gathered}
\end{equation}
in the notation \eqref{DefEK}. Indeed
$$
\frac{s^2}{\vt^2-s^2}=\frac{\vt^2}{\vt^2-s^2}-1, \quad
4\int_0^\infty\frac{\vt^2}{\vt^2-s^2}\frac{ds}2=i\pi\vt,
$$
and
$$
\vt\,\cE g=2\int_0^\infty g+\cK[sg]
$$
by \eqref{CauchyShift}. The functions $g_j(s):=s(W_j(s)-\frac12)$ are Lipschitz on $(0,\infty)$ with $N_1(g_j)<\infty$. Namely, by Lemma~\ref{LemWeights}(i)--(ii), $g_j$ is integrable and bounded, 
$sg_j=O(s^{-2})$, 
$$
(1+s^2)g_j'=(1+s^2)[(W_j-\frac12)+sW_j']=O(s^{-2}),
$$
and $s^{-1}g_j=W_j-\frac12$ is bounded near $0$. Similarly, $W_s(s)/s$ is Lipschitz, bounded, $O(s^{-1})$ at infinity, in $L^1(0,1)+L^2(1,\infty)$, and
\begin{equation}\label{DefQs}
\qs(\vt):=4\int_0^\infty\frac{W_s(s)}{\vt^2-s^2}\,ds=2\,\cK\Big[\frac{W_s}{s}\Big](\vt),\qquad\ps(\vt)=\vt^2\qs(\vt),
\end{equation}
the second identity being the definition \eqref{DefUniversalIntro} of $\ps$ divided by $\vt^2$.

\begin{proposition}[the universal functions]\label{PropCoercivity}
\begin{enumerate}
\item[(i)] (regularity and symmetries) $\pc$, $\ps$ and $\qs$ are holomorphic in $\Cm$ and continuous on $\overline{\Cm}$, with $\mathfrak p_j(-\bar\vt)=\overline{\mathfrak p_j(\vt)}$, $\qs(-\bar\vt)=\overline{\qs(\vt)}$; they are real on $i\R_-$, and their boundary values on the real axis satisfy
\begin{equation}\label{UniversalBoundary}
\Im\mathfrak p_j(x-i0)=2\pi x\,W_j(\vert x\vert),\qquad\Im\qs(x-i0)=\frac{2\pi W_s(\vert x\vert)}x,\qquad x\in\R\setminus\{0\}.
\end{equation}
Moreover $\pc(0)=\kappa$, $\ps(0)=0$, $\qs(0)=-4\int_0^\infty W_s(s)s^{-2}ds<0$, and
\begin{equation}\label{UniversalInfinity}
\vert\mathfrak p_j(\vt)-i\pi\vt\vert\lesssim\langle\vt\rangle^{-1},\qquad\Big\vert\qs(\vt)-\frac{i\pi}{\vt}\Big\vert\lesssim\vert\vt\vert^{-2}\ \ (\vert\vt\vert\ge1),\qquad\Im\vt\le0 .
\end{equation}
\item[(ii)] (signs) For $\vt=a-ib$ with $a\ne0$ and $b>0$, $\Im\mathfrak p_j(\vt)$ and $\Im\qs(\vt)$ are nonzero and have the sign of $a$.

For $x\in\R\setminus\{0\}$, $\Im\mathfrak p_j(x-i0)$ and $\Im\qs(x-i0)$ are nonzero and have the sign of $x$. 

On the imaginary axis, for $\beta\ge0$,
\begin{equation}\label{UniversalImaginaryAxis}
\qs(-i\beta)=-4\int_0^\infty\frac{W_s(s)}{\beta^2+s^2}\,ds<0,\qquad\pc(-i\beta)=\kappa+4\int_0^\infty W_c(s)\frac{\beta^2}{\beta^2+s^2}\,ds>0,
\end{equation}
both increasing in $\beta$, with $\qs(-i\beta)\to0^-$ and $\pc(-i\beta)\simeq\pi\beta$ as $\beta\to\infty$.
\item[(iii)] (coercivity) $\qs$ and $\pc$ do not vanish on $\overline{\Cm}$, and there is a universal constant $c_0>0$ such that
\begin{equation}\label{Coercivity}
\vert\qs(\vt)\vert\ge c_0\langle\vt\rangle^{-1},\qquad\vert\ps(\vt)\vert\ge c_0\frac{\vert\vt\vert^2}{\langle\vt\rangle},\qquad\vert\pc(\vt)\vert\ge c_0\langle\vt\rangle\qquad\text{for all }\Im\vt\le0 .
\end{equation}
In particular \eqref{CoercivityIntro} holds, with $c_K=c_0/\langle K\rangle$.
\end{enumerate}
\end{proposition}

\begin{figure}[ht]
\centering
\includegraphics[width=0.92\textwidth,trim=322 0 0 0,clip]{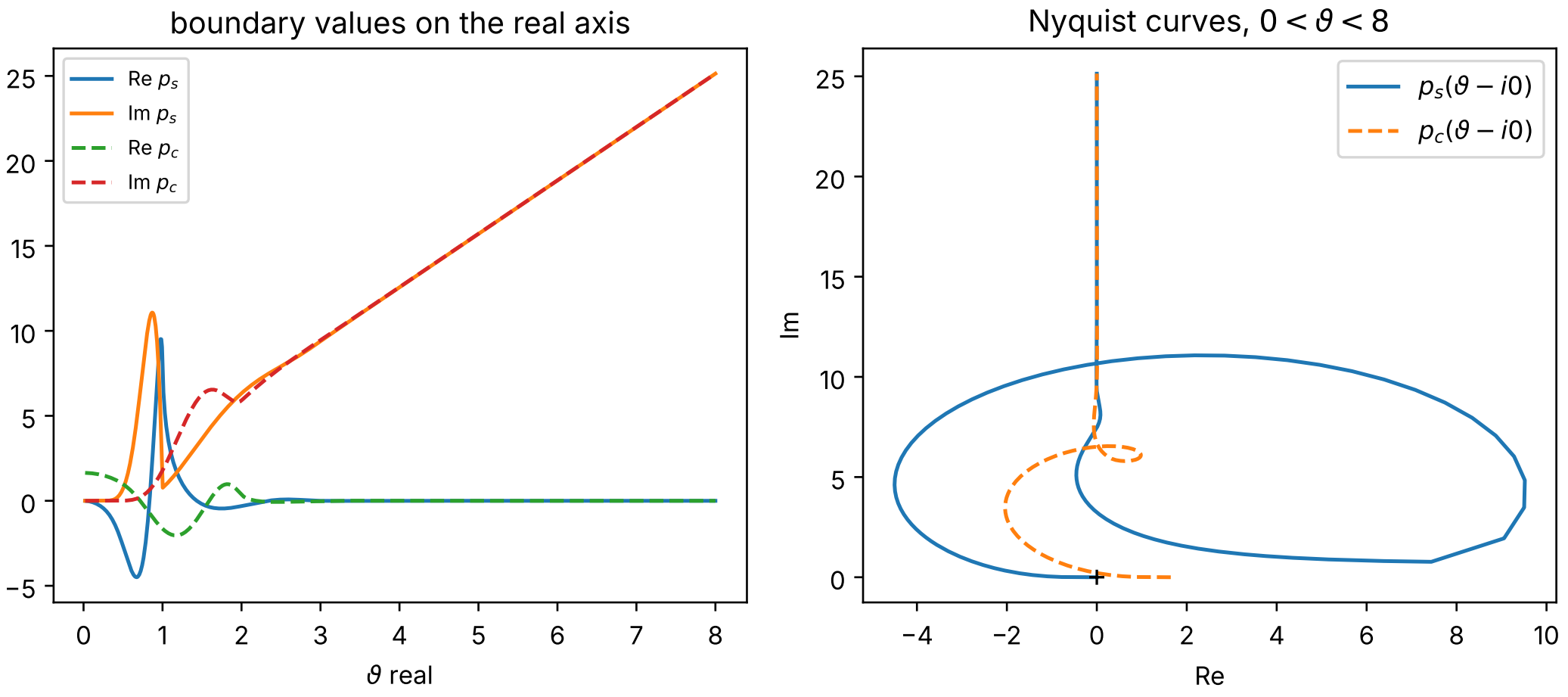}
\caption{The boundary values of $\ps$ and $\pc$ on the real axis (left) and the Nyquist curves $x\mapsto\mathfrak p_j(x-i0)$, $0<x<8$ (right). The imaginary parts are positive for $x>0$, as Proposition~\ref{PropCoercivity}(ii) asserts, and the curves do not wind around the origin.}
\label{FigSoft}
\end{figure}

\begin{proof}
(i) By \eqref{UniversalCauchy}--\eqref{DefQs}, $\mathfrak p_j-i\pi\vt$ and $\qs$ are twice the Cauchy transforms of the odd functions $\sgn(u)g_j(\vert u\vert)$ and $W_s(\vert u\vert)/u$, which are Lipschitz and integrable, resp.\ in $L^1+L^2$. Lemma~\ref{LemCauchyBound} gives the holomorphy, the continuity on $\overline{\Cm}$ and the Plemelj boundary values: $\Im\cK[g](x-i0)=\pi\sgn(x)g(\vert x\vert)$, so that 
$$
\Im\mathfrak p_j(x-i0)=\pi x+2\pi x(W_j(\vert x\vert)-\frac12)=2\pi xW_j(\vert x\vert)
$$
and $\Im\qs(x-i0)=2\pi\sgn(x)W_s(\vert x\vert)/\vert x\vert$. The symmetries and the reality on $i\R_-$ are \eqref{OddSymmetry} (note that $i\pi\vt$ is real there).

The values at the origin follow from the boundary value formula at $x=0$: 
$$
\cK[g](0)=-2\int_0^\infty g(u)u^{-1}du
$$ 
when $g(u)/u$ is integrable, so that $\mathfrak p_j(0)=-4\int_0^\infty(W_j-\frac12)=\kappa_j$ by the sum rules and $\qs(0)=-4\int_0^\infty W_ss^{-2}ds$, which is finite and negative by Lemma~\ref{LemWeights}(i). 

The bound on $\mathfrak p_j-i\pi\vt=2\cK[g_j]$ is \eqref{CauchyHalfPlaneBounds}, since $N_1(g_j)<\infty$. For $\qs$, 
$$
\vt^2\qs(\vt)=\ps(\vt)=i\pi\vt+2\cK[g_s](\vt),
$$
so that $\qs(\vt)-i\pi/\vt=2\vt^{-2}\cK[g_s](\vt)=O(\vert\vt\vert^{-2})$ for $\vert\vt\vert\ge1$.

(ii) For $\vt=a-ib$, $\Im\vt^2=-2ab$, hence 
$$
\Im\frac1{\vt^2-s^2}=\frac{2ab}{\vert\vt^2-s^2\vert^2},
\qquad 
\Im\frac{\vt^2}{\vt^2-s^2}=\Im\big[1+\frac{s^2}{\vt^2-s^2}\big]=\frac{2abs^2}{\vert\vt^2-s^2\vert^2}.
$$
By \eqref{UniversalCauchy}--\eqref{DefQs},
\[
\Im\mathfrak p_j(\vt)=8ab\int_0^\infty\frac{W_j(s)\,s^2}{\vert\vt^2-s^2\vert^2}\,ds,\qquad\Im\qs(\vt)=8ab\int_0^\infty\frac{W_s(s)}{\vert\vt^2-s^2\vert^2}\,ds,
\]
and both integrals are positive since $W_j\ge0$ is not identically zero by Lemma~\ref{LemWeights}(i). On the real axis the claim is \eqref{UniversalBoundary} and $W_j>0$ on $(0,\infty)$: the term $n=1$ of the free orbits in \eqref{DefWeights} is $2\vert b_1^j(h_f(r))\vert^2D_f(r)>0$ by \eqref{FreeFormulas} and \eqref{DefD}. The formulas \eqref{UniversalImaginaryAxis} are \eqref{DefQs} and \eqref{UniversalCauchy} at $\vt=-i\beta$, and the monotonicity and the limits are clear from them ($\pc(-i\beta)-\pi\beta\to0$ by \eqref{UniversalInfinity}).

(iii) By (ii), $\qs$ and $\pc$ have no zero in $\overline{\Cm}$: off the axes and on $\R\setminus\{0\}$ their imaginary parts do not vanish, and on $i\R_-$ (including the origin) they are real and nonzero by \eqref{UniversalImaginaryAxis}. By \eqref{UniversalInfinity} there is $R\ge1$ with $\vert\pc(\vt)\vert\ge\frac\pi2\vert\vt\vert$ and $\vert\qs(\vt)\vert\ge\frac\pi{2\vert\vt\vert}$ for $\vert\vt\vert\ge R$, $\Im\vt\le0$, and on the compact set $\{\Im\vt\le0,\vert\vt\vert\le R\}$ the continuous nonvanishing functions $\qs,\pc$ are bounded below. This gives the first and third bounds of \eqref{Coercivity}, and the second is $\ps=\vt^2\qs$.
\end{proof}

\begin{remark}[the trapping-scale functions of \cite{BGHP}]\label{RemUniversalBGHP}
The functions $\pc$ and $\ps$ are the pendulum counterparts of the two scalar functions which decide the stability of a small BGK wave at the trapping scale. In \cite[Proposition~6.3]{BGHP}, these are the functions $m_e$ and $m_o$ of \cite[(6.11)]{BGHP}, which are given by \cite[(6.14)]{BGHP}:
\begin{gather*}
m_e=\vt^2q_e,\qquad m_o=\kappa+\vt^2q_o,\qquad q_j(\vt)=\int_0^\infty\frac{2W_j(r)}{\vt^2-r^2}\,dr,\\
W_j(r)=\sum_{\sharp}d_\sharp\sum_{n\ge1}\frac1n\vert C_n(u_j;r/n)\vert^2\vert D_\sharp(r/n)\vert,
\end{gather*}
where $d_f=2$, $d_\tau=1$, $C_n(u;\Omega)$ is the $n$-th Fourier coefficient of $\partial_x^{-1}u$ along the orbit of the wave of frequency $\Omega$, with the normalization of \eqref{DefOrbitFourierIntro}, $D_\sharp$ is the density of the frequencies, $u_e$, $u_o$ are the two soft modes of the wave and $\kappa=\langle u_o,\mathbf M^{stat}u_o\rangle$. These objects depend on the wave. To leading order the wave is the pendulum $\HH_\eps$ and $u_e=-\sqrt2\cos x$, $u_o=-\sqrt2\sin x$, up to $O(\sqrt\eps)$ in $L^2$ \cite[(6.3)]{BGHP}. If one evaluates the same formulas on the pendulum, with these two functions in the place of $u_e$, $u_o$, then $\partial_x^{-1}u_e=-\sqrt2\sin x$ and $\partial_x^{-1}u_o=\sqrt2\cos x$, so that $\vert C_n(u_e)\vert^2=2\vert s_n\vert^2$ and $\vert C_n(u_o)\vert^2=2\vert c_n\vert^2$, and, comparing with \eqref{DefUniversalIntro} and \eqref{DefWeights} (the factor $d_\sharp$ accounting for the two free families), one obtains $W_e=2W_s$, $W_o=2W_c$, $\kappa=2\int_{\mathfrak M}\vert c_0\vert^2dh/\Omega$, that is
\[
m_o=\pc,\qquad m_e=\ps,\qquad q_e=\qs,
\]
with $\kappa$ the constant of \eqref{NumericalConstants}. It is indicated in \cite[Section~2.4.4]{BGHP} that the leading operator of the expansion of the dielectric operator can indeed be replaced by a universal one, determined by the pendulum alone; we do not use this. Two points of contact do not depend on it. First, the constant $\mathfrak J$ of \cite[(7.29)]{BGHP} is the constant $\mathfrak J$ of \eqref{CenteringSmall}, and $2^{3/2}\mathfrak J=\pi\vert\qs(0)\vert$, so that it is the value at the origin of the universal function of the sine channel. Second, the signs of the kernels \cite[(6.17)--(6.18)]{BGHP}, on which the coercivity \cite[(6.12)]{BGHP} rests, are those used in (ii) above. The difference between the two models is the following. In \cite{BGHP} the weights are those of the wave, and \cite[(6.12)]{BGHP} is proved for $\vert\vt\vert\le K$, with constants depending on $K$, from a lower bound on the first Fourier coefficient of the free orbits obtained by comparison with the pendulum \cite[(6.16)]{BGHP}. Here the trajectories are exactly those of the pendulum, the weights are explicit, and the bounds \eqref{Coercivity} hold on the whole closed half-plane.
\end{remark}

\subsection{The two-scale expansion}\label{SecTwoScale}
We now compare the weighted densities \eqref{DefWeightedDensity} of a wave of the box with the universal weights at the trapping scale, and with the homogeneous density $\frac12F'(r^2/2)$ at the homogeneous scale. The homogeneous dielectric function of the free part is, in the same form as \eqref{DispCauchyForm},
\begin{equation}\label{HMCauchyForm}
\HM_\sigma[\mu_F](\theta)=1+2\sigma\int_0^\infty F'\Big(\frac{r^2}2\Big)\frac{r^2}{\theta^2-r^2}\,dr=1+4\sigma\int_0^\infty\frac12F'\Big(\frac{r^2}2\Big)\frac{r^2}{\theta^2-r^2}\,dr ,
\end{equation}
since $\mu_F'(v)=vF'(v^2/2)$ and 
$$
\frac{v}{v+\theta}+\frac{v}{v-\theta}=\frac{2v^2}{v^2-\theta^2}
$$ 
in \eqref{DefHM}. The whole difference between \eqref{DispCauchyForm} and \eqref{HMCauchyForm} is the difference between the weighted density $\Wc_j^F$ and $\frac12F'(r^2/2)$. At the trapping scale $r=\sqrt\eps s$, we write
\begin{equation}\label{DefRemainder}
\begin{gathered}
\Wc_j^F(\sqrt\eps\,s)-\frac12F'\Big(\frac{\eps s^2}2\Big)=F'(0)\Big(W_j(s)-\frac12\Big)+\mathcal R_j(s),\\
\mathcal R_j(s):=\Wc_j^F(\sqrt\eps\,s)-F'(0)W_j(s)-\frac12\Big[F'\Big(\frac{\eps s^2}2\Big)-F'(0)\Big].
\end{gathered}
\end{equation}
By \eqref{DefWeightedDensity}, \eqref{DefWeights} and $H_\sharp(\sqrt\eps\Omega)=\eps h_\sharp(\Omega)$, the remainder is explicitly
\begin{equation}\label{RemainderExplicit}
\mathcal R_j(s)=\sum_{n\ge1}\frac1n\Big[2\big(F'(\eps h_f(\tfrac sn))-F'(0)\big)w_{j,f,n}\Big(\frac sn\Big)+\big(F'(\eps h_\tau(\tfrac sn))-F'(0)\big)w_{j,\tau,n}\Big(\frac sn\Big)\Big]-\frac12\Big[F'\Big(\frac{\eps s^2}2\Big)-F'(0)\Big].
\end{equation}

\begin{lemma}[the weighted densities at the trapping scale]\label{LemTrappingScale}
For $j\in\{c,s\}$, $\mathcal R_j$ is Lipschitz on $(0,\infty)$, $s\mathcal R_j\in L^2(1,\infty)$, and, in the notation \eqref{DefNormN},
\begin{equation}\label{RemainderBound}
N_2(\mathcal R_j)\le C\sqrt\eps,\qquad\Vert s^{-2}\mathcal R_j\Vert_{L^\infty(0,1)}+\Vert\mathcal R_j\Vert_{L^\infty(0,\infty)}\le C\eps,
\end{equation}
with $C=C(M)$. The factor $\sqrt\eps$ in the first bound comes only from the free $n=1$ term of \eqref{RemainderExplicit}, which is of size $\eps$ on the range $s\lesssim\eps^{-1/2}$.
\end{lemma}

\begin{figure}[ht]
\centering
\includegraphics[width=\textwidth]{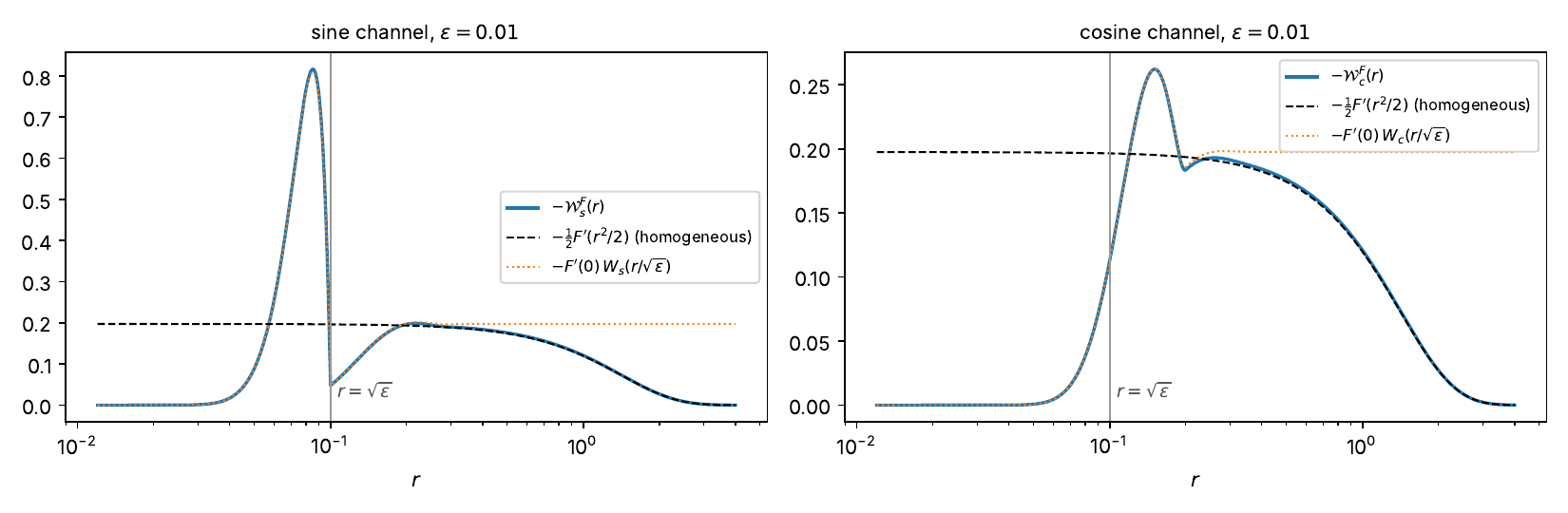}
\caption{The weighted densities $\Wc_j^F$ of the magnetized Maxwell-Boltzmann state \eqref{MBstates} with $\beta=1$ and $\eps=0.01$ (solid), on a logarithmic scale in $r$. For $r\gg\sqrt\eps$ they coincide with the homogeneous density $\frac12F'(r^2/2)$ (dashed), and for $r\ll1$ with the universal weights $F'(0)W_j(r/\sqrt\eps)$ (dotted). The two descriptions overlap for $\sqrt\eps\ll r\ll1$; this is the content of Lemma~\ref{LemTrappingScale}.}
\label{FigDensity}
\end{figure}

\begin{proof}
We use the bounds $\vert F'(e)-F'(0)\vert\le2M\min\{\vert e\vert,2\}$, $\vert F''(e)\vert\le2M\langle e\rangle^{-3}$ and $\vert F'''(e)\vert\le2M\langle e\rangle^{-4}$ for $e\ge-2\eps$, and the properties of the pendulum collected in Lemmas~\ref{LemWeights} and~\ref{LemPendulumEstimates}. 
Let $a_n$ ($n\ge2$) and $b_n$ ($n\ge1$) be the numbers of \eqref{WeightsTailBounds}, so that $\sum_nn(a_n+b_n)<\infty$.

Moreover,
$0<h_f(\Omega)\le C\langle\Omega\rangle^2$ and $0<-h_\tau(\Omega)\le C\Omega^2$, both increasing in $\Omega$, with $h_f(\Omega)\le C\Omega^2$ for $\Omega\le1$. 
We also have $\vert h_f'(\Omega)\vert=\Omega D_f(\Omega)\le C\langle\Omega\rangle$ and $\vert h_\tau'(\Omega)\vert\le C$. We have $h_f(\Omega)=\frac{\Omega^2}2+\eta(\Omega)$ with $\vert\eta\vert\le C$, $\vert\eta'(\Omega)\vert\le C\langle\Omega\rangle^{-3}$. 

We split $\mathcal R_j=\mathcal R^{(1)}+\mathcal R^{(2)}+\mathcal R^{(3)}$ into the free term $n=1$, the free terms $n\ge2$, and the trapped terms.

\emph{The free term $n=1$.} Writing $2w_{j,f,1}(s)=\frac12+\rho(s)$ with $\rho=O(\langle s\rangle^{-4})$, $\rho'=O(\langle s\rangle^{-5})$ according to Lemma~\ref{LemWeights}(iv),
\[
\mathcal R^{(1)}(s)=\frac12\Big[F'(\eps h_f(s))-F'\Big(\frac{\eps s^2}2\Big)\Big]+\big[F'(\eps h_f(s))-F'(0)\big]\rho(s)=:\mathcal R^{(1,1)}+\mathcal R^{(1,2)} .
\]
Since $\eps h_f(s)-\eps s^2/2=\eps\eta(s)$ and both arguments are $\ge\eps s^2/4$ when $\eps s^2\ge4C$, the mean value theorem gives $\vert\mathcal R^{(1,1)}(s)\vert\lesssim M\eps\langle\eps s^2\rangle^{-3}$, and
\[
\frac{d}{ds}\mathcal R^{(1,1)}=\frac\eps2\Big[\big(F''(\eps h_f(s))-F''(\eps s^2/2)\big)s+F''(\eps h_f(s))\eta'(s)\Big]=O\big(M\eps^2s\langle\eps s^2\rangle^{-4}\big)+O\big(M\eps\langle\eps s^2\rangle^{-3}\langle s\rangle^{-3}\big).
\]
Hence
\[
\Vert\mathcal R^{(1,1)}\Vert_{L^1}\lesssim M\eps\int_0^\infty\langle\eps s^2\rangle^{-3}ds=M\sqrt\eps\int_0^\infty\langle u^2\rangle^{-3}du,\qquad\Vert\mathcal R^{(1,1)}\Vert_{L^\infty}\lesssim M\eps,
\]
\[
\sup_ss\vert\mathcal R^{(1,1)}\vert\lesssim M\sqrt\eps\sup_uu\langle u^2\rangle^{-3},\qquad\Vert s\mathcal R^{(1,1)}\Vert_{L^2}^2\lesssim M^2\eps^{1/2},
\]
\[
(1+s^2)\vert\partial_s\mathcal R^{(1,1)}\vert\lesssim M\eps^2s^3\langle\eps s^2\rangle^{-4}+M\eps\lesssim M\sqrt\eps\,(\eps s^2)^{3/2}\langle\eps s^2\rangle^{-4}+M\eps\lesssim M\sqrt\eps .
\]
For $s\le1$, both arguments are $\lesssim\eps s^2$ (as $h_f(s)\lesssim s^2$), so that $\vert\mathcal R^{(1,1)}(s)\vert\lesssim M\eps s^2$. 

The second term satisfies $\vert F'(\eps h_f(s))-F'(0)\vert\lesssim M\min\{\eps\langle s\rangle^2,1\}$, so $\vert\mathcal R^{(1,2)}\vert\lesssim M\eps\langle s\rangle^{-2}$, 
$$
\vert\partial_s\mathcal R^{(1,2)}\vert\lesssim\eps\vert F''\vert\vert h_f'\vert\vert\rho\vert+\vert F'-F'(0)\vert\vert\rho'\vert\lesssim M\eps\langle s\rangle^{-3},
$$
and $\vert\mathcal R^{(1,2)}(s)\vert\lesssim M\eps h_f(s)\lesssim M\eps s^2$ for $s\le1$. Thus 
$N_2(\mathcal R^{(1)})\lesssim M\sqrt\eps$ and 
$$
\Vert\mathcal R^{(1)}\Vert_{L^\infty}+\Vert s^{-2}\mathcal R^{(1)}\Vert_{L^\infty(0,1)}\lesssim M\eps.
$$

\emph{The free terms $n\ge2$.} Here 
$$
\vert\mathcal R^{(2)}(s)\vert\le\sum_{n\ge2}\frac2n\,2M\min\{\eps\langle s/n\rangle^2,2\}\,a_n\langle s/n\rangle^{-4}\lesssim M\eps\sum_{n\ge2}\frac{a_n}n\langle s/n\rangle^{-2}.
$$
Since 
$$
\int_0^\infty\frac1n\langle s/n\rangle^{-2}ds=\int_0^\infty\langle\Omega\rangle^{-2}d\Omega
$$ 
and $\frac sn\langle s/n\rangle^{-2}\le\frac12$, we get $$
\Vert\mathcal R^{(2)}\Vert_{L^1}+\Vert\mathcal R^{(2)}\Vert_{L^\infty}+\Vert s\mathcal R^{(2)}\Vert_{L^\infty}\lesssim M\eps\sum a_n,
$$
and 
$$
\Vert s\mathcal R^{(2)}\Vert_{L^2(1,\infty)}\lesssim M\eps\sum_na_n\Vert\tfrac sn\langle\tfrac sn\rangle^{-2}\Vert_{L^2_s}\lesssim M\eps\sum_n\sqrt n\,a_n.
$$
The derivative is 
$$
\partial_s\mathcal R^{(2)}=\sum_{n\ge2}\frac2{n^2}\big[\eps F''(\eps h_f)h_f'(\Omega)w_{j,f,n}(\Omega)+(F'(\eps h_f)-F'(0))\partial_\Omega w_{j,f,n}(\Omega)\big]_{\Omega=s/n},
$$
bounded by $M\eps\sum_n\frac{a_n}{n^2}\langle s/n\rangle^{-2}$ since $\vert h_f'(\Omega)\vert\lesssim\langle\Omega\rangle$ and $\vert F'(\eps h_f)-F'(0)\vert\lesssim\eps\langle\Omega\rangle^2$, and $(1+s^2)/n^2\le2\langle s/n\rangle^2$ gives $(1+s^2)\vert\partial_s\mathcal R^{(2)}\vert\lesssim M\eps\sum a_n$. Finally, for $s\le1$, 
$$
\vert F'(\eps h_f(s/n))-F'(0)\vert\le2M\eps h_f(s/n)\le2M\eps h_f(s)\lesssim M\eps s^2,
$$
so that $\vert\mathcal R^{(2)}(s)\vert\lesssim M\eps s^2W_j(s)\lesssim M\eps s^2$.

\emph{The trapped terms.} The term of index $n$ vanishes unless $s/n<1$, and $\vert F'(\eps h_\tau)-F'(0)\vert\le4M\eps$ since $-2\le h_\tau\le0$. Hence 
$$
\vert\mathcal R^{(3)}(s)\vert\lesssim M\eps\sum_{n>s}\frac{b_n}n\lesssim M\eps\min\{1,s^{-1}\}\sum_nb_n,
$$
$$
\Vert\mathcal R^{(3)}\Vert_{L^1}\lesssim M\eps\sum_n\int_0^n\frac{b_n}n\,ds=M\eps\sum b_n,
$$
$$
\Vert s\mathcal R^{(3)}\Vert_{L^2(1,\infty)}^2\lesssim M^2\eps^2\sum_{n,m}b_nb_m\min\{n,m\}\le M^2\eps^2\big(\sum_n\sqrt n\,b_n\big)^2,
$$
and, as above, $(1+s^2)\vert\partial_s\mathcal R^{(3)}\vert\lesssim M\eps(1+s^2)\sum_{n>s}\frac{b_n}{n^2}\lesssim M\eps\sum b_n$. For $s\le1$, 
$$
\vert F'(\eps h_\tau(s/n))-F'(0)\vert\le2M\eps\vert h_\tau(s/n)\vert\le2M\eps\vert h_\tau(s)\vert\lesssim M\eps s^2
$$ 
and $\vert\mathcal R^{(3)}(s)\vert\lesssim M\eps s^2W_j(s)$.

Summing up, $N_2(\mathcal R_j)\lesssim M\sqrt\eps$ and the remaining bounds of \eqref{RemainderBound} hold.
\end{proof}

The second ingredient is the quadratic expansion \eqref{HMQuadratic} of the homogeneous dielectric function of the free part at the origin (Lemma~\ref{LemHMQuadratic}).

\begin{proposition}[two-scale expansion]\label{PropTwoScale}
There is $C=C(\mu_0)$ such that for every $\eps_0\le\eps_*$, every $\mu_S\in\BBox_{\eps_0}(\mu_0)$ and $j\in\{c,s\}$:
\begin{enumerate}
\item[(i)] for all $\Im\theta\le0$, with $\vt=\theta/\sqrt\eps$,
\begin{equation}\label{TwoScaleUniformBis}
\mathfrak d_j(\theta)=\HM_\sigma[\mu_F](\theta)+\sigma\sqrt\eps\,F'(0)\big[\mathfrak p_j(\vt)-i\pi\vt\big]+\mathcal E_j(\theta),\qquad\sup_{\Im\theta\le0}\vert\mathcal E_j(\theta)\vert\le C\eps,
\end{equation}
and 
$$
\sup_{\Im\theta\le0}\vert\mathfrak d_j(\theta)-\HM_\sigma[\mu_F](\theta)\vert\le C\sqrt\eps;
$$
\item[(ii)] $\mathcal E_j(\theta)-\mathcal E_j(0)=O(\eps\min\{\vert\vt\vert^2,1\})$ uniformly in $\Im\theta\le0$, and consequently
\begin{equation}\label{TwoScaleSoftBis}
\mathfrak d_j(\sqrt\eps\,\vt)=\mathfrak d_j(0)+\sigma\sqrt\eps\,F'(0)\big[\mathfrak p_j(\vt)-\mathfrak p_j(0)\big]+O\big(\eps\min\{\vert\vt\vert^2,1\}\big)+\sigma\theta^2\cC[\mathfrak g](\theta),\qquad\Im\vt\le0,
\end{equation}
with $\cC[\mathfrak g]$ the bounded function of \eqref{HMQuadratic}, so that the last term is $O(\eps\vert\vt\vert^2)$;
\item[(iii)] $\ds(0)=0$, $\dc(0)=\kappa\,\sigma\sqrt\eps\,F'(0)+O(\eps)$, and therefore, uniformly for $\Im\vt\le0$,
\begin{equation}\label{SoftForm}
\dc(\sqrt\eps\,\vt)=\sigma\sqrt\eps\,F'(0)\,\pc(\vt)+O(\eps\langle\vt\rangle^2),\qquad
\ds(\sqrt\eps\,\vt)=\sigma\sqrt\eps\,F'(0)\,\ps(\vt)+O(\eps\vert\vt\vert^2).
\end{equation}
\end{enumerate}
\end{proposition}

\begin{proof}
(i) Subtracting \eqref{HMCauchyForm} from \eqref{DispCauchyForm} and substituting $r=\sqrt\eps s$, $\theta=\sqrt\eps\vt$,
\begin{equation*}
\begin{split}
\mathfrak d_j(\theta)-\HM_\sigma[\mu_F](\theta)&=4\sigma\int_0^\infty\Big[\Wc_j^F(r)-\frac12F'\Big(\frac{r^2}2\Big)\Big]\frac{r^2}{\theta^2-r^2}dr\\&
=4\sigma\sqrt\eps\int_0^\infty\Big[F'(0)\Big(W_j(s)-\frac12\Big)+\mathcal R_j(s)\Big]\frac{s^2}{\vt^2-s^2}ds
\end{split}
\end{equation*}
by \eqref{DefRemainder}, all the integrals being absolutely convergent for $\Im\theta<0$ (Lemmas~\ref{LemWeightedDensity}, \ref{LemWeights} and~\ref{LemTrappingScale}). The first term is $\sigma\sqrt\eps F'(0)[\mathfrak p_j(\vt)-i\pi\vt]$ by \eqref{UniversalCauchy}, and the second is
\[
\mathcal E_j(\theta)=4\sigma\sqrt\eps\int_0^\infty\mathcal R_j(s)\frac{s^2}{\vt^2-s^2}ds=4\sigma\sqrt\eps\Big[\frac\vt2\,\cE\mathcal R_j(\vt)-\int_0^\infty\mathcal R_j\,ds\Big],
\]
so that 
$$
\vert\mathcal E_j(\theta)\vert\le4\sqrt\eps \Bigl[\frac12N(\mathcal R_j)+\Vert\mathcal R_j\Vert_{L^1} \Bigr]\lesssim\sqrt\eps\,N(\mathcal R_j)\lesssim\eps
$$ 
by \eqref{CauchyHalfPlaneBounds} and \eqref{RemainderBound}. The identity extends to $\Im\theta=0$ by continuity, since all the terms are continuous on $\overline{\Cm}$ (Proposition~\ref{PropDispProperties}(i), Proposition~\ref{PropStable}, Proposition~\ref{PropCoercivity} and Lemma~\ref{LemCauchyHalfPlane}). The last assertion follows from \eqref{UniversalInfinity} and $\vert F'(0)\vert\le2M$.

(ii) We have
\[
\mathcal E_j(\theta)-\mathcal E_j(0)=4\sigma\sqrt\eps\int_0^\infty\mathcal R_j(s)\Big[\frac{s^2}{\vt^2-s^2}+1\Big]ds=2\sigma\sqrt\eps\,\vt\,\cE\mathcal R_j(\vt),
\]
\[
\vert\vt\,\cE\mathcal R_j(\vt)\vert\lesssim N_2(\mathcal R_j)\vert\vt\vert\min\{\vert\vt\vert,\vert\vt\vert^{-1}\}\lesssim\sqrt\eps\min\{\vert\vt\vert^2,1\}
\]
by \eqref{CauchyHalfPlaneBounds} and \eqref{RemainderBound}. Then \eqref{TwoScaleSoftBis} follows from \eqref{TwoScaleUniformBis} at $\theta$ and at $0$, since 
$$
\HM_\sigma[\mu_F](\theta)-\HM_\sigma[\mu_F](0)-i\pi\sigma F'(0)\theta=\sigma\theta^2\cC[\mathfrak g](\theta)
$$
by Lemma~\ref{LemHMQuadratic} (which applies by \ref{B3}), and $i\pi\sigma F'(0)\theta=\sigma\sqrt\eps F'(0)\cdot i\pi\vt$ cancels the term $-i\pi\vt$.

(iii) $\ds(0)=0$ is Lemma~\ref{LemGoldstone}. By \eqref{TwoScaleUniformBis} at $\theta=0$, 
$$
\dc(0)=\HM_\sigma[\mu_F](0)+\sigma\sqrt\eps F'(0)\pc(0)+O(\eps),
$$
with $\HM_\sigma[\mu_F](0)=O(\eps)$ by \eqref{BoxExpansions} and $\pc(0)=\kappa$. Inserting these values and $\ps(0)=0$ in \eqref{TwoScaleSoftBis} gives \eqref{SoftForm}: for $j=s$ the two error terms are $O(\eps\vert\vt\vert^2)$, for $j=c$ they are $O(\eps\langle\vt\rangle^2)$.
\end{proof}

\begin{proof}[Proof of Theorem~\ref{ThmTwoScale}]
(i) and (ii) are Proposition~\ref{PropTwoScale}(i)--(iii), with $O_K(\eps\min\{\vert\vt\vert^2,1\})$ for $\vert\vt\vert\le K$ since $\eps\vert\vt\vert^2\le\langle K\rangle^2\eps\min\{\vert\vt\vert^2,1\}$ there. (iii) is Proposition~\ref{PropCoercivity}(iii), and the properties of the universal functions stated before the theorem are Proposition~\ref{PropCoercivity}(i).
\end{proof}

\begin{remark}\label{RemTwoScaleComments}
\begin{enumerate}

\item[(a)] (The matching term) The bracket $\mathfrak p_j(\vt)-i\pi\vt$ in \eqref{TwoScaleUniformBis} subtracts the linear part of $\HM_\sigma[\mu_F]$ at the trapping scale. Indeed $\mathfrak p_j(\vt)\sim i\pi\vt$ as $|\vt|\to\infty$ because $W_j\to1/2$, so that $\sigma\sqrt\eps\,F'(0)\,i\pi\vt=i\pi\sigma F'(0)\,\theta$ is exactly the Landau damping slope of the free part. Subtracting it avoids counting this
term twice.

\item[(b)] (Away from the trapping scale) For $|\theta|\simeq1$, \eqref{UniversalInfinity} and \eqref{TwoScaleUniformBis} give $\mathfrak d_j(\theta)=\HM_\sigma[\mu_F](\theta)+O(\eps)$.

\item[(c)] (Role of \ref{B3}) Lemma~\ref{LemTrappingScale} is where the regularity of $F$ across the separatrix (condition \ref{B3}) enters: $F'$ is evaluated on both sides of $H=0$ and compared with $F'(0)$, and this is what makes the remainder $\mathcal R_j$ of order $\sqrt\eps$ in $N_2$.
\end{enumerate}
\end{remark}

\subsection{Proof of Theorem~\ref{ThmMain}}\label{SecProofMain}
We first collect the lower bounds in the stable case.

\begin{lemma}[lower bounds in the stable case]\label{LemLowerBounds}
Assume that \eqref{SCcond} fails. There are $\eps_2\in(0,\eps_*]$ and $c_2>0$, depending only on $\mu_0$, such that for every $\eps_0\le\eps_2$ and every $\mu_S\in\BBox_{\eps_0}(\mu_0)$,
\begin{equation}\label{LowerBoundsSmall}
\vert\dc(\theta)\vert\ge c_2\sqrt\eps,\qquad\vert\ds(\theta)\vert\ge c_2\min\Big\{\frac{\vert\theta\vert^2}{\sqrt\eps},\sqrt\eps\Big\}\qquad\text{for all }\Im\theta\le0 .
\end{equation}
\end{lemma}

\begin{figure}[ht]
\centering
\includegraphics[width=\textwidth]{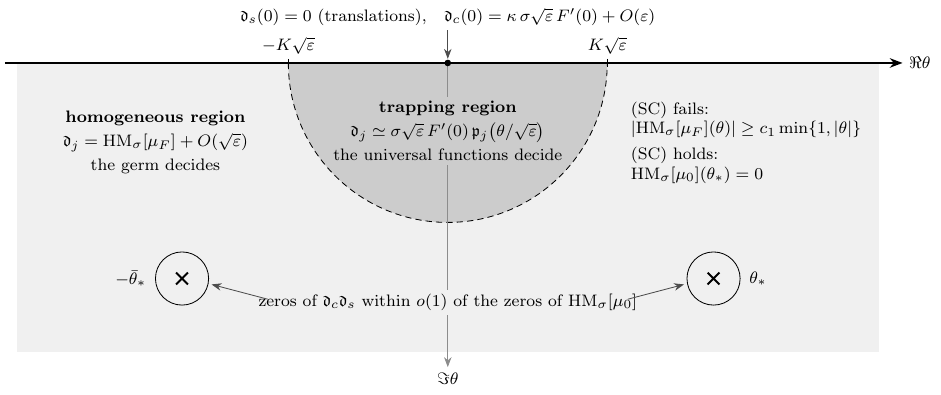}
\caption{The two regions of the spectral half-plane $\{\Im\theta\le0\}$ (not to scale). In the trapping region $\vert\theta\vert\le K\sqrt\eps$ the dispersion functions are given by the universal functions \eqref{SoftForm}, which do not vanish (Proposition~\ref{PropCoercivity}), apart from the double zero of $\ds$ at the origin. In the homogeneous region they are $O(\sqrt\eps)$ perturbations of the dielectric function of the free part (Proposition~\ref{PropTwoScale}(i)), whose zeros are close to the zeros $\theta_*$, $-\bar\theta_*$ of $\HM_\sigma[\mu_0]$, if any.}
\label{FigRegions}
\end{figure}

\begin{proof}
Let $c_1,K_0$ be the constants of \eqref{LowerBoundFree} and $C$ that of Proposition~\ref{PropTwoScale}, and fix $K:=(1+C)/c_1$. We distinguish two regions (Figure~\ref{FigRegions}).

\emph{The homogeneous region $\vert\theta\vert\ge K\sqrt\eps$.} If $\eps\le\min\{K^{-2},(K/K_0)^2\}$, then $K\sqrt\eps\ge K_0\eps$ and \eqref{LowerBoundFree} applies: for $K\sqrt\eps\le\vert\theta\vert\le1$, $\vert\HM_\sigma[\mu_F](\theta)\vert\ge c_1\vert\theta\vert\ge c_1K\sqrt\eps$, and for $\vert\theta\vert\ge1$, $\vert\HM_\sigma[\mu_F](\theta)\vert\ge c_1$. By Proposition~\ref{PropTwoScale}(i), 
$$
\vert\mathfrak d_j(\theta)\vert\ge\vert\HM_\sigma[\mu_F](\theta)\vert-C\sqrt\eps\ge\min\{(c_1K-C)\sqrt\eps,c_1-C\sqrt\eps\}\ge\sqrt\eps
$$
for $\eps$ small, $j\in\{c,s\}$. Note that $\sqrt\eps\ge\min\{\vert\theta\vert^2/\sqrt\eps,\sqrt\eps\}$.

\emph{The trapping region $\vert\theta\vert\le K\sqrt\eps$.} Here $\vert\vt\vert\le K$ and \eqref{SoftForm} gives, with Lemma~\ref{LemBox}(i) ($\vert F'(0)\vert\ge\frac12\vert F_0'(0)\vert$) and \eqref{Coercivity},
\[
\vert\dc(\sqrt\eps\vt)\vert\ge\sqrt\eps\,\vert F'(0)\vert\,c_0-C_K\eps\ge\frac{c_0}4\vert F_0'(0)\vert\sqrt\eps,
\]
\[
\vert\ds(\sqrt\eps\vt)\vert\ge\sqrt\eps\,\vert F'(0)\vert\,c_0\frac{\vert\vt\vert^2}{\langle K\rangle}-C_K\eps\vert\vt\vert^2\ge\frac{c_0}{4\langle K\rangle}\vert F_0'(0)\vert\sqrt\eps\,\vert\vt\vert^2
\]
for $\eps\le\eps_K$. Since $\sqrt\eps\vert\vt\vert^2=\vert\theta\vert^2/\sqrt\eps\ge\min\{\vert\theta\vert^2/\sqrt\eps,\sqrt\eps\}$, the two regions together give \eqref{LowerBoundsSmall} with $c_2:=\min\{1,c_0\vert F_0'(0)\vert/(4\langle K\rangle)\}$.
\end{proof}

\begin{proof}[Proof of Theorem~\ref{ThmMain}]
Let $\eps_1\le\min\{\eps_*,\eps_2\}$ be small enough for the requirements below, $\eps_0\le\eps_1$ and $\mu_S\in\BBox_{\eps_0}(\mu_0)$.

\medskip\noindent{\em The stable case \ref{S}.} Assume that \eqref{SCcond} fails. By Lemma~\ref{LemLowerBounds}, the hypothesis \eqref{AbstractLowerBounds} of Proposition~\ref{PropDampingAbstract} holds with
\[
m_c=c_2\sqrt\eps,\qquad\theta_0=\sqrt\eps,\qquad m_1=c_2\eps^{-1/2},\qquad m_2=c_2\sqrt\eps .
\]
Moreover $\dc(0)=\kappa\sigma\sqrt\eps F'(0)+O(\eps)\ne0$ by Proposition~\ref{PropTwoScale}(iii) and Lemma~\ref{LemBox}(i), and $\Jc=-2^{3/2}\mathfrak JF'(0)\eps^{3/2}+O(\eps^2)\ne0$ by \eqref{CenteringSmall}, for $\eps\le\eps_1$ small. Hence Theorem~\ref{ThmModulation} provides the decomposition \eqref{ModulationDecomposition} of every datum with $\langle v\rangle^3f_0\in L^\infty$, and Proposition~\ref{PropDampingAbstract} gives
\[
\int_0^\infty\vert\CC[f^{dyn}]\vert^2+\vert\SS[f^{dyn}]\vert^2\,dt\lesssim\big(m_c^{-2}+m_1^{-2}\eps^{-2}+m_2^{-2}\big)\Vert w\Vert_{L^2}^2=3c_2^{-2}\eps^{-1}\Vert w\Vert_{L^2}^2,
\]
which is \eqref{DampingQuant}. In particular $\mu_S$ is linearly stable up to modulation.

\medskip\noindent{\em The unstable case \ref{I}.} Assume that \eqref{SCcond} holds. The zero set $Z$ of $\HM_\sigma[\mu_0]$ in $\Cm$ is finite and nonempty: it is contained in a compact subset of $\Cm$, since $\HM_\sigma[\mu_0]\to1$ at infinity (Proposition~\ref{PropStable}(i)), $\HM_\sigma[\mu_0]$ has no real zero besides $\theta=0$ by \ref{G3}, and $\vert\HM_\sigma[\mu_0](\theta)\vert\ge c\vert\theta\vert$ near the origin by \eqref{SimpleRoot} and \ref{G2}. 

Let $\lambda_0:=\max\{\vert\Im\theta_*\vert:\theta_*\in Z\}>0$, and let $\rho>0$ be smaller than $\lambda_0/2$ and than half the mutual distances of the points of $Z$ and their distances to the real axis. On the circles $\partial D(\theta_*,\rho)$, $\theta_*\in Z$, and on the set $\mathcal K_\rho:=\{\Im\theta\le-\rho\}\setminus\bigcup_{\theta_*\in Z}D(\theta_*,\rho)$ (which is compact after adding the point at infinity, where $\HM_\sigma[\mu_0]=1$), the continuous function $\HM_\sigma[\mu_0]$ does not vanish, so that $\vert\HM_\sigma[\mu_0]\vert\ge c_\rho>0$ there. By Lemma~\ref{LemBox}(i) and Proposition~\ref{PropTwoScale}(i),
\[
\sup_{\Im\theta\le0}\vert\mathfrak d_j(\theta)-\HM_\sigma[\mu_0](\theta)\vert\le C\sqrt\eps+C\eps_0\le2C\sqrt{\eps_0}<c_\rho\qquad\text{for }\eps_0\le\eps_1(\rho),\ j\in\{c,s\}.
\]
By Rouch\'e's theorem, $\dc$ and $\ds$ have, in each disc $D(\theta_*,\rho)$, exactly as many zeros as $\HM_\sigma[\mu_0]$, counted with multiplicity, and no zero in $\mathcal K_\rho$. 

Pick $\theta_*\in Z$ with $\vert\Im\theta_*\vert=\lambda_0$ and a zero $\theta_c\in D(\theta_*,\rho)$ of $\dc$; then $\theta_c\in\Cm$, and Proposition~\ref{PropGrowingMode} provides the solution $e^{\lambda t}(f_*,\cos x)$ of \eqref{LVHMF} with $\lambda=i\theta_c$, $\Re\lambda=\vert\Im\theta_c\vert\in[\lambda_0-\rho,\lambda_0+\rho]$. Since $\rho$ may be taken arbitrarily small as $\eps_0\to0$, this proves \eqref{GrowthRate}. In addition, by the converse part of Proposition~\ref{PropGrowingMode}, every solution $e^{\lambda t}(f,\psi)$ of \eqref{LVHMF} with $\Re\lambda\ge\rho$, $\psi\not\equiv0$ and $\langle v\rangle^2f\in L^\infty$ has $-i\lambda$ a zero of $\dc\ds$ in $\{\Im\theta\le-\rho\}$, hence in one of the discs: $\Re\lambda\le\lambda_0+\rho$. Thus the growth rate $\lambda_0+o(1)$ of \eqref{GrowthRate} is also the maximal one, and the number of growing modes with $\Re\lambda\ge\rho$ (counted with their polarization $\cos x$ or $\sin x$ and with multiplicity) is twice the number of zeros of $\HM_\sigma[\mu_0]$ in $\Cm$. 

Note that growing modes with $0<\Re\lambda<\rho$ are excluded as well, by lower bounds on $\dc,\ds$ in the strip $-\rho\le\Im\theta\le0$: for $\vert\theta\vert\ge r_0$ they follow from \ref{G3}, the compactness part of Lemma~\ref{LemBox}(iii) and Proposition~\ref{PropTwoScale}(i), and for $\vert\theta\vert\le r_0$ from the proof of Lemma~\ref{LemLowerBounds}, in which \eqref{LowerBoundFree} may be replaced by the first bound of Lemma~\ref{LemBox}(iii), which does not use \eqref{SCcond}; we shall not need this.
\end{proof}

\begin{proof}[End of the proof of Corollary~\ref{CorSign}]
The parity statement and the bound $N\le1$ of (iii) are proved in Section~\ref{RemEvenZeros}. If $\sigma F_0'(0)<0$, $N$ is odd, hence $N\ge1$, \eqref{SCcond} holds and Theorem~\ref{ThmMain}\ref{I} applies: this is (i). If $\sigma F_0'(0)>0$, $N$ is even; \eqref{SCcond} holds if and only if $N\ne0$, and Theorem~\ref{ThmMain} gives (ii). In the two situations of (iii), $N\le1$ and the parity of $N$ determine $N$, which gives (iii). The assertions on the attractive model are the case $F_0'<0$ on $[0,\infty)$ (no sign change and $\sigma F_0'(0)>0$ for $\sigma=-1$, so that $N=0$), the case $F_0'(0)>0$ with $\sigma=-1$ (then $N$ is odd), and the example of Appendix~\ref{SecUnstableGerms}.
\end{proof}

\begin{remark}\label{RemProofComments}
\begin{enumerate}
\item The proof of the stable case is organized in two regions. In the \emph{homogeneous region}
$\vert\theta\vert\gtrsim\sqrt\eps$, the germ decides; in the
\emph{trapping region} $\vert\theta\vert\lesssim\sqrt\eps$, the universal
functions decide.

In \cite[Section 6.3]{BGHP} there are three regions (Figure~3 there, compare with Figure~\ref{FigRegions}): a Schur
complement of the dispersion operator onto the soft modes is used for
$\vert\theta\vert\le K\sqrt\eps$, and in the two regions
$K\sqrt\eps\le\vert\theta\vert\le r_0$ and $\vert\theta\vert\ge r_0$ the
dispersion operator is compared with homogeneous ones. Here the intermediate
region needs no separate argument, since in the HMF model the Schur complement
\emph{is} the dispersion relation itself. Concretely, for $\vert\theta\vert\ge K\sqrt\eps$ the universal correction $\mathfrak p_j(\vt)-i\pi\vt$ is uniformly small by \eqref{UniversalInfinity} and, when \eqref{SCcond} fails, the free part is bounded below by \eqref{LowerBoundFree}. Hence the free part dominates the universal correction there, and the two regions meet at $K\sqrt\eps$.

\item The germs with $F_0'(0)=0$, excluded by \ref{G2}, are those for which
the marginal zero of $\HM_\sigma[\mu_0]$ is not simple (for even profiles
the principal value in the slope $w$ of Proposition~\ref{PropStable}(ii)
vanishes, so that $w=i\pi\sigma F_0'(0)$). Then $\dc(0)=O(\eps)$, the
trapping-scale expansion starts at order $\eps$ with $F''(0)$ and the next
terms of the expansion of the weighted densities, and the question is
different; we do not address it.
\end{enumerate}
\end{remark}
\section{Modulation theory and the proof of the stable cases}\label{SecModulation}

In this section $\mu_S=F(\HH_\eps)$ is a steady state with $\eps>0$ and $\Vert F\Vert_{\ED([-2\eps,\infty))}\le M$. We first describe the time-independent solutions of \eqref{LVHMF}, then decompose an arbitrary initial datum into its stationary, odd, Galilean and well-prepared parts, and finally prove that a lower bound on the dispersion functions implies the damping \eqref{Damping} of the well-prepared part.

\subsection{Stationary solutions}\label{SecStationary}
A pair $(f,\psi)$ with $\langle v\rangle^2f\in L^\infty(\T\times\R)$ and $\psi=\phi[f]$ is a (weak) time-independent solution of \eqref{LVHMF} if $\{f,\HH_\eps\}=\{\mu_S,\psi\}$ in the sense of distributions. Since $\{\mu_S,\psi\}=F'(\HH_\eps)\{\HH_\eps,\psi\}=-\{F'(\HH_\eps)\psi,\HH_\eps\}$, this means that $f+F'(\HH_\eps)\psi$ is constant along the orbits of $\HH_\eps$, that is, it is a function on the orbit space $\mathfrak M$.

\begin{lemma}[Stationary solutions]\label{LemStationary}
The time-independent solutions of \eqref{LVHMF} with $\langle v\rangle^2f\in L^\infty$ are exactly the functions
\begin{equation}\label{StationaryForm}
f=g(\HH_\eps)+\sgn(v)\tilde g(\HH_\eps)\mathbf 1_{\HH_\eps>0}-F'(\HH_\eps)\big(a\cos x+b\sin x\big),\qquad\psi=a\cos x+b\sin x,
\end{equation}
with $g,\tilde g$ bounded functions of the energy, $b\in\R$ arbitrary, and $a\in\R$ subject to the single constraint
\begin{equation}\label{TangentConstraint}
a\,\Lambda_F=-\sigma\,\CC[g(\HH_\eps)],\qquad\Lambda_F=1-\frac\sigma\pi\iint F'(\HH_\eps)\cos^2x\,dxdv .
\end{equation}
\end{lemma}
\begin{proof}
By the above, $f=G-F'(\HH_\eps)\psi$ with $G$ a function on $\mathfrak M$, which we write as $g(\HH_\eps)+\sgn(v)\tilde g(\HH_\eps)\mathbf 1_{\HH_\eps>0}$ since on free orbits the two branches may carry different values. The condition $\psi=\phi[f]=-\sigma(\CC[f]\cos x+\SS[f]\sin x)$ gives $a=-\sigma\CC[f]$, $b=-\sigma\SS[f]$. 
Now $\CC[\sgn(v)\tilde g\mathbf 1]=\SS[\sgn(v)\tilde g\mathbf 1]=0$ since the integrals are odd in $v$, and $\CC[F'(\HH_\eps)\sin x]=\SS[F'(\HH_\eps)\cos x]=\SS[g(\HH_\eps)]=0$ since these integrals are odd in $x$. Moreover 
$$
\CC[F'(\HH_\eps)\cos x]=\frac1\pi\iint F'\cos^2x, \qquad
\SS[F'(\HH_\eps)\sin x]=\frac1\pi\iint F'\sin^2x=\sigma
$$
by Lemma~\ref{LemGoldstone}. Hence $b=-\sigma(-b\sigma)=b$ is free, and 
$$
a=-\sigma\CC[g(\HH_\eps)]+a\frac\sigma\pi\iint F'\cos^2x,
$$
which is \eqref{TangentConstraint}.
\end{proof}
\begin{remark}
The term $-bF'(\HH_\eps)\sin x=- b\eps^{-1}\tau_S$ is the translation mode, the term $\sgn(v)\tilde g(\HH_\eps)\mathbf 1_{\HH_\eps>0}$ has zero density, and $g(\HH_\eps)-aF'(\HH_\eps)\cos x$ is the first variation of the steady state along the curve $(F+s\,\delta F,\eps+s\,\delta\eps)$ with $\delta F=g+aF'$, $\delta\eps=a$.
\end{remark}

\subsection{The centering integral}\label{SecCentering}
Two numbers normalize the Galilean part of the decomposition: the static dielectric constant $\dc(0)$ of \eqref{StaticValues}, and the \emph{centering integral}
\begin{equation}\label{DefCenteringIntegral}
\Jc:=\iint_{\T\times\R}\big[1-\partial_x\widetilde\Theta(x,v)\big]\,F(\HH_\eps)\,dx\,dv=-\iint_{\T\times\R}\big[x-\widetilde\Theta(x,v)\big]\,\tau_S(x,v)\,dx\,dv ,
\end{equation}
with $\widetilde\Theta$ the position angle \eqref{PositionAngle} and $\partial_x$ the derivative of the phase-space function $(x,v)\mapsto\widetilde\Theta(x,v)$ at fixed $v$ (not at fixed energy). The second expression follows by integrating by parts in $x$, since $x-\widetilde\Theta$ is periodic in $x$. The following lemma is the computation of the quantity $\mathcal I$ of \cite[(7.19)]{BGHP} in the proof of \cite[Lemma~7.9]{BGHP}, see \cite[(7.29)]{BGHP}; the argument applies to any one-well potential and we recall it.

\begin{lemma}\label{LemCenteringIntegral}
Let $$
\fn:=\iint_{\T\times\R}\mu_S\,dxdv+4\pi\int_0^\infty\omega(e)F'(e)\,de.
$$
Then
\begin{equation}\label{CenteringFormula}
\begin{gathered}
\Jc=\fn=\iint_{\{\HH_\eps<0\}}\big[F(\HH_\eps)-F(0)\big]\,dxdv-2\int_0^\infty F'(e)\,k_\eps(e)\,de,\\
k_\eps(e):=\int_\T\sqrt{2(e+\psi_\eps(x))}\,dx-2\pi\omega(e)\ge0 .
\end{gathered}
\end{equation}
In particular:
\begin{enumerate}
\item[(i)] if $F'$ has a constant sign on $[-2\eps,\infty)$, then $\Jc\ne0$ and $\Jc$ has the sign of $-F'$; in particular $\sigma\Jc<0$ under the hypothesis \eqref{Monotone} of Theorem~\ref{ThmMonotone};
\item[(ii)] if $\Vert F\Vert_{\ED([-2\eps,\infty))}\le M$, then
\begin{equation}\label{CenteringSmall}
\Jc=-2^{3/2}\,\mathfrak J\,F'(0)\,\eps^{3/2}+O(M\eps^2),\qquad\mathfrak J:=2^{-3/2}\Big[\frac{128}9+2\int_0^\infty k(h)\,dh\Big]=6.8548\ldots,
\end{equation}
where 
$$
k(h):=\int_\T\sqrt{2(h+1+\cos x)}\,dx-2\pi\Omega(h)\ge0
$$ 
is the normalized version of $k_\eps$, with $k(h)=O(h^{-3/2})$ as $h\to\infty$.
\end{enumerate}
\end{lemma}
\begin{proof}
Write 
$$
\Jc=\iint[x-\widetilde\Theta]F'(\HH_\eps)\partial_x\psi_\eps\,dxdv=I_\tau+I_f,
$$
the integrals over the trapped and free regions. On trapped orbits $\widetilde\Theta=0$ and $F'(\HH_\eps)\partial_x\psi_\eps=-\partial_x[F(\HH_\eps)-F(0)]$, which vanishes on the separatrix. An integration by parts in $x$ at fixed $v$ gives $I_\tau=\iint_{\{\HH_\eps<0\}}[F(\HH_\eps)-F(0)]$, and an integration by parts in $v$ at fixed $x$ gives $\iint_{\{\HH_\eps<0\}}v^2F'(\HH_\eps)=-I_\tau$. On the free region we integrate in $v$ at fixed $x$ on each branch, $dv=de/\vert v\vert$, $\vert v\vert=\sqrt{2(e+\psi_\eps(x))}$; since $\partial_x\widetilde\Theta=\omega(e)/\vert v\vert$ at fixed $e$ by \eqref{DefAngle}, $\partial_x\vert v\vert=\partial_x\psi_\eps/\vert v\vert$, and $(x-\widetilde\Theta)\vert v\vert$ is periodic,
\[
\int_\T(x-\widetilde\Theta)\partial_x\psi_\eps\frac{dx}{\vert v\vert}=-\int_\T\vert v\vert(1-\partial_x\widetilde\Theta)\,dx=-k_\eps(e),
\]
so that $I_f=-2\int_0^\infty F'(e)k_\eps(e)\,de$, and in the same way $\iint_{\{\HH_\eps>0\}}\vert v\vert(\vert v\vert-\omega)F'=2\int_0^\infty F'k_\eps$. Since 
$$
\iint v^2F'(\HH_\eps)=\iint v\partial_v\mu_S=-\iint\mu_S
$$ 
and $\iint_{\{\HH_\eps>0\}}\vert v\vert\omega F'=4\pi\int_0^\infty\omega F'$, summing the two identities gives $\Jc=\fn$. The inequality $k_\eps\ge0$ is the Cauchy--Schwarz inequality $(2\pi)^2\le\int\vert v\vert dx\int\vert v\vert^{-1}dx$, and (i) follows: if $F'<0$ (resp.\ $>0$) both terms of \eqref{CenteringFormula} are positive (resp.\ negative). 

For (ii), $F(H)-F(0)=F'(0)H+O(MH^2)$ on $[-2\eps,0]$ and 
$$
\iint_{\{\HH_\eps<0\}}\HH_\eps\,dxdv=\eps^{3/2}\iint_{\{h<0\}}h\,dxdw=-\frac{128}{9}\eps^{3/2}
$$ 
which is a direct computation since 
$$
\iint_{\{h<0\}}h\,dxdw=-\frac{16}3\int_\T\vert\cos\frac x2\vert^3dx=-\frac{128}9
$$ 
while $k_\eps(e)=\sqrt\eps\,k(e/\eps)$, 
$$
\int_0^\infty F'(e)k_\eps(e)de=\eps^{3/2}\int_0^\infty F'(\eps h)k(h)dh,
$$
and $\vert F'(\eps h)-F'(0)\vert\le C\min\{\eps h,1\}$ with $k(h)=O(h^{-3/2})$ give $\int_0^\infty[F'(\eps h)-F'(0)]k(h)dh=O(\sqrt\eps)$. The decay of $k$ follows from 
$$
\Omega(h)=\sqrt{2h}(1+\frac{1}{2h}+O(h^{-2}))
$$ 
and 
$$
\int_\T\sqrt{2(h+1+\cos x)}dx=2\pi\sqrt{2h}(1+\frac1{2h}+O(h^{-2})).
$$
The terms of order $h^{1/2}$ and $h^{-1/2}$ cancel. The numerical value of $\mathfrak J$ is computed in Appendix~\ref{AppPendulum}.
\end{proof}

\subsection{The modulation decomposition}\label{SecModulationDecomposition}

\begin{theorem}[linear modulation decomposition]\label{ThmModulation}
Let $\mu_S=F(\HH_\eps)$ with $\Vert F\Vert_{\ED([-2\eps,\infty))}<\infty$, $\dc(0)\ne0$ and $\Jc\ne0$. Every $f_0$ with $\langle v\rangle^3f_0\in L^\infty(\T\times\R)$ decomposes uniquely as
\begin{equation}\label{ModulationDecomposition}
f_0=f^{st}+f^{odd}+\alpha\,\tau_S+\beta\,b_S(0)+w,
\end{equation}
where $f^{st}=g(\HH_\eps)-aF'(\HH_\eps)\cos x$ is a stationary solution \eqref{StationaryForm} (with $b=0$), $f^{odd}=\sgn(v)\tilde g(\HH_\eps)\mathbf 1_{\HH_\eps>0}$, $\alpha,\beta\in\R$, and $w$ is well prepared with
\begin{equation}\label{CenteringConditions}
\iint_{\T\times\R}v\,w\,dxdv=0,\qquad\iint_{\T\times\R}\big[x-\widetilde\Theta(x,v)\big]\,w\,dxdv=0 .
\end{equation}
Explicitly, with $\CC^{st}[f_0]=\frac1\pi\iint c_0(\HH_\eps)f_0$ the static free magnetization \eqref{StaticFreeMagn},
\begin{equation}\label{ModulationFormulas}
\begin{gathered}
a=-\frac{\sigma\,\CC^{st}[f_0]}{\dc(0)},\qquad g(H)=\langle f_0\rangle_{ev}(H)+a\,F'(H)\,c_0(H),\qquad
\alpha=-\frac1\Jc\iint\big[x-\widetilde\Theta\big]f_0\,dxdv,\\
\beta=\frac1\Jc\Big[4\pi\int_0^\infty\langle f_0\rangle_{odd}(e)\,de-\iint v\,f_0\,dxdv\Big],\qquad
\tilde g(H)=\langle f_0\rangle_{odd}(H)-\beta\,\omega(H)F'(H)\quad(H>0),
\end{gathered}
\end{equation}
where $\langle f_0\rangle_{ev}$ is the orbit average of $f_0$ on trapped orbits and the half-sum \eqref{DefEvOddAverages} of the two free averages. All the terms are in $L^2(\T\times\R)$, with norms bounded by $C(F,\eps)\Vert\langle v\rangle^3f_0\Vert_{L^\infty}$, and $\beta=0$, $f^{odd}=0$ when $f_0$ is even in $v$.
\end{theorem}

\begin{proof}
The orbit averages of the various terms are: $\langle\tau_S\rangle=\eps F'(H)\langle\sin x\rangle=0$ on every orbit, since $s_0=0$; $\langle b_S(0)\rangle_\tau=0$ on trapped orbits and $\langle b_S(0)\rangle_\pm=\pm\omega(H)F'(H)$ on free orbits, since $\langle v\rangle_\pm=\pm\frac1{2\pi}\int_\T V_\pm d\varphi=\pm\frac1T\int_0^Tv\,dt=\pm\omega$; $\langle f^{st}\rangle=g(H)-aF'(H)c_0(H)$; $\langle f^{odd}\rangle_\pm=\pm\tilde g(H)$ and $\langle f^{odd}\rangle_\tau=0$. Hence $w$ is well prepared if and only if $g-aF'c_0=\langle f_0\rangle$ on trapped orbits and $g-aF'c_0\pm(\tilde g+\beta\omega F')=\langle f_0\rangle_\pm$ on free orbits, that is, if and only if $g$ and $\tilde g$ are given by \eqref{ModulationFormulas}, whatever $a,\alpha,\beta$ are. The constraint \eqref{TangentConstraint} on $(g,a)$ then becomes
\[
a\Lambda_F=-\sigma\CC[\langle f_0\rangle_{ev}(\HH_\eps)]-a\sigma\CC[F'(\HH_\eps)c_0(\HH_\eps)]=-\sigma\CC^{st}[f_0]-2a\sigma\int_{\mathfrak M}F'\vert c_0\vert^2\frac{dH}\omega,
\]
where we used that the orbit average is self-adjoint, $\iint\langle f_0\rangle\cos x=\iint f_0\langle\cos x\rangle$ (the odd part of the average does not contribute, as $c_0$ is the same on both free branches), and 
$$
\frac1\pi\iint F'c_0\cos x=\frac1\pi\int_{\mathfrak M}F'c_0\int_\T\cos X\,d\varphi\frac{dH}\omega=2\int_{\mathfrak M}F'\vert c_0\vert^2\frac{dH}\omega.
$$
By \eqref{StaticValues} the coefficient of $a$ is $\dc(0)$, which gives $a$. Next, the momentum of each term: $\iint v f^{st}=\iint v\tau_S=0$ (even in $v$), $\iint v\,b_S(0)=\iint v\partial_v\mu_S=-\iint\mu_S$, and 
$$
\iint vf^{odd}=\iint\vert v\vert\tilde g(\HH_\eps)\mathbf 1_{\HH_\eps>0}=4\pi\int_0^\infty\tilde g(e)de
$$
by integration in $v$ at fixed $x$ with $\vert v\vert dv=de$. Inserting $\tilde g$ from \eqref{ModulationFormulas}, the first condition in \eqref{CenteringConditions} becomes $$
\iint vf_0=4\pi\int_0^\infty\langle f_0\rangle_{odd}-\beta\big[4\pi\int_0^\infty\omega F'+\iint\mu_S\big],
$$
and the bracket is $\fn=\Jc$ by Lemma~\ref{LemCenteringIntegral}. Finally, $x-\widetilde\Theta$ is odd in $x$ while $f^{st}$, $f^{odd}$ and $b_S(0)$ are even in $x$, so that the second condition in \eqref{CenteringConditions} becomes 
$$
\iint(x-\widetilde\Theta)f_0=\alpha\iint(x-\widetilde\Theta)\tau_S=-\alpha\Jc.
$$
This proves existence and uniqueness. The integrability follows from $\vert\langle f_0\rangle(H)\vert\lesssim\langle H\rangle^{-3/2}\Vert\langle v\rangle^3f_0\Vert_{L^\infty}$ and $\iint\langle\HH_\eps\rangle^{-3}dxdv<\infty$, and from $\vert F'\vert\lesssim\langle e\rangle^{-2}$. When $f_0$ is even in $v$, $\langle f_0\rangle_{odd}=0$ and $\iint vf_0=0$, so $\beta=0$ and $\tilde g=0$.
\end{proof}

\begin{remark}\label{RemModulationBGHP}
This is \cite[Theorems 2.5, 7.8 and D.6]{BGHP} for the HMF model. There, the stationary part is obtained by inverting the operator $\mathfrak T_{(F,\psi)}$ of \cite[(7.12)]{BGHP} on the potentials, which involves the Abel transform; here the potential is one-dimensional and $\mathfrak T$ is the number $\dc(0)$. The conditions \eqref{CenteringConditions} are the ``centering of frame'' conditions \cite[(7.21)]{BGHP}, and $\Jc=\fn$ is the computation of \cite[(7.29)]{BGHP}; the fact that both $\alpha$ and $\beta$ are normalized by the same number is special to even steady states, see Section~\ref{SecNonEven}.
\end{remark}

\subsection{Damping of the well-prepared part}\label{SecDampingProof}
The evolution of the four first terms of \eqref{ModulationDecomposition} is explicit: $f^{st}$ and $f^{odd}$ are time-independent solutions of \eqref{LVHMF}, with potentials $a\cos x$ and $0$, and $\alpha\tau_S+\beta b_S(t)$ is a solution with potential $(\alpha+\beta t)\partial_x\psi_\eps$. By linearity, the decomposition \eqref{Decomposition} holds with $f^{gal}=[\alpha\partial_x+\beta(\partial_v+t\partial_x)]\mu_S$ and $f^{dyn}$ the solution of \eqref{LVHMF} with datum $w$, and the whole question is whether the magnetization of $f^{dyn}$ is square integrable in time.

\begin{proposition}[damping under a lower bound on the dispersion functions]\label{PropDampingAbstract}
Let $\mu_S=F(\HH_\eps)$ with $\Vert F\Vert_{\ED([-2\eps,\infty))}\le M$, and assume that there are $m_c>0$, $\theta_0>0$ and $m_1,m_2>0$ such that, for all $\Im\theta\le0$,
\begin{equation}\label{AbstractLowerBounds}
\vert\dc(\theta)\vert\ge m_c,\qquad\vert\ds(\theta)\vert\ge m_1\vert\theta\vert^2\ \text{ if }\vert\theta\vert\le\theta_0,\qquad\vert\ds(\theta)\vert\ge m_2\ \text{ if }\vert\theta\vert\ge\theta_0 .
\end{equation}
Then for every well-prepared $w\in L^2(\T\times\R)$ satisfying \eqref{CenteringConditions}, the solution $f^{dyn}$ of \eqref{LVHMF} with datum $w$ satisfies
\begin{equation}\label{AbstractDamping}
\int_0^\infty\vert\CC[f^{dyn}](t)\vert^2dt\lesssim m_c^{-2}\Vert w\Vert_{L^2}^2,\qquad
\int_0^\infty\vert\SS[f^{dyn}](t)\vert^2dt\lesssim\big(m_1^{-2}\eps^{-2}+m_2^{-2}\big)\Vert w\Vert_{L^2}^2,
\end{equation}
with constants depending only on the universal weights. In particular, if moreover $\dc(0)\ne0$ and $\Jc\ne0$, then $\mu_S$ is linearly stable up to modulation.
\end{proposition}

\begin{proof}
Let $(\CC,\SS)(t)$ be the magnetization of $f^{dyn}$ and $(\CC^o,\SS^o)$ that of the free evolution of $w$. By Lemma~\ref{LemFreeMagn} and the well-preparedness, $\CC^o=\CC^d$ and $\SS^o=\SS^d$ are in $L^2(0,\infty)$ with norms $\lesssim\Vert w\Vert_{L^2}$. By Proposition~\ref{PropDispersionRelation}, $\widehat\CC=\widehat{\CC^o}/\dc$ and $\widehat\SS=\widehat{\SS^o}/\ds$ for $\Im\theta\ll-1$.

\emph{The cosine channel.} The function $\widehat{\CC^o}/\dc$ is holomorphic in $\Cm$ and, by \eqref{AbstractLowerBounds}, 
$$
\sup_{b>0}\int_\R\vert\widehat{\CC^o}/\dc\vert^2(x-ib)dx\le m_c^{-2}\sup_b\int\vert\widehat{\CC^o}(x-ib)\vert^2dx\le2\pi m_c^{-2}\Vert\CC^o\Vert_{L^2}^2.
$$
By the Paley--Wiener theorem it is the Laplace transform of a function in $L^2(0,\infty)$, which coincides with $\CC$ by uniqueness of the Laplace transform on $\{\Im\theta\ll-1\}$. This gives the first bound.

\emph{The sine channel.} Here we need the second-order vanishing of $\widehat{\SS^o}$ at the origin. Since $w$ is well prepared, for each orbit there is a unique function $\mathsf h(\cdot,H)$ on $\T$ with zero mean such that $\partial_\varphi^2\mathsf h=w\circ\Phi^{-1}$, namely $\mathsf h_n=-n^{-2}(w\circ\Phi^{-1})_n$ for $n\ne0$. Define
\begin{equation}\label{DefCtilde}
\widetilde{\mathsf C}(t):=\frac1\pi\int_{\mathfrak M}\int_\T\frac1{\omega^2}\sin X(\varphi,H)\,\mathsf h(\varphi-t\omega,H)\,d\varphi\,\frac{dH}\omega,
\end{equation}
so that 
$$
\partial_t^2\widetilde{\mathsf C}(t)=\frac1\pi\int_{\mathfrak M}\int_\T\sin X(\varphi,H)(w\circ\Phi^{-1})(\varphi-t\omega,H)d\varphi\frac{dH}\omega=\SS^o(t).
$$
The equations of motion $\ddot x=-\eps\sin x$ give, in angle-energy coordinates, $\omega^2\partial_\varphi^2X=-\eps\sin X$ and $\omega\partial_\varphi V=-\eps\sin X$. Hence, integrating by parts twice in $\varphi$ on each orbit (where $\partial_\varphi^2X=\partial_\varphi^2[(x-\widetilde\Theta)\circ\Phi^{-1}]$ is periodic, see \eqref{PositionAngle}),
\[
\widetilde{\mathsf C}(0)=-\frac1{\pi\eps}\int_{\mathfrak M}\int_\T\partial_\varphi^2X\,\mathsf h\,d\varphi\frac{dH}\omega=-\frac1{\pi\eps}\iint(x-\widetilde\Theta)\,w\,dxdv=0,
\]
\[
\widetilde{\mathsf C}'(0)=\frac1{\pi\eps}\int_{\mathfrak M}\int_\T\partial_\varphi V\,\partial_\varphi\mathsf h\,d\varphi\frac{dH}\omega=-\frac1{\pi\eps}\iint v\,w\,dxdv=0,
\]
by \eqref{CenteringConditions}. Consequently $\widehat{\SS^o}(\theta)=-\theta^2\,\widehat{\widetilde{\mathsf C}}(\theta)$ for $\Im\theta<0$ (the boundary terms of the two integrations by parts in $t$ vanish). Moreover $\widetilde{\mathsf C}\in L^2(\R)$: as in the proof of Lemma~\ref{LemFreeMagn}, with $\ell:=w\circ\Phi^{-1}$ and $\mathsf h_{-n}=-n^{-2}\ell_{-n}$,
\[
\widetilde{\mathsf C}(t)=-2\sum_{n\ne0}\int_{\mathfrak M}\frac{s_n(H)\,\ell_{-n}(H)}{n^2\omega(H)^2}e^{int\omega(H)}\frac{dH}\omega,\qquad
\]
\[
\Vert\widetilde{\mathsf C}\Vert_{L^2_t}^2\lesssim\sup_{\tau>0}\Big[\sum_{n\ge1}\frac1n\sum_\sharp\frac{\vert s_n\vert^2\vert\widetilde D\vert}{n^4\omega^4}\Big(\frac\tau n\Big)\Big]\Vert w\Vert_{L^2}^2=\sup_{\tau>0}\frac{W_s(\tau/\sqrt\eps)}{\tau^4}\Vert w\Vert_{L^2}^2\lesssim\eps^{-2}\Vert w\Vert_{L^2}^2,
\]
since $n\omega=\tau$ on the support and $W_s(r)=O(e^{-c/r})$ as $r\to0$ (Lemma~\ref{LemWeights}(i)). Now, for $\vert\theta\vert\le\theta_0$ we write $\widehat\SS=-\theta^2\widehat{\widetilde{\mathsf C}}/\ds$ and use $\vert\ds\vert\ge m_1\vert\theta\vert^2$, while for $\vert\theta\vert\ge\theta_0$ we write $\widehat\SS=\widehat{\SS^o}/\ds$ and use $\vert\ds\vert\ge m_2$. Hence $\widehat\SS$ is holomorphic in $\Cm$ with 
$$
\sup_b\int\vert\widehat\SS(x-ib)\vert^2dx\lesssim m_1^{-2}\Vert\widetilde{\mathsf C}\Vert_{L^2}^2+m_2^{-2}\Vert\SS^o\Vert_{L^2}^2,
$$
and the Paley--Wiener theorem gives the second bound of \eqref{AbstractDamping} as above. The last assertion is Theorem~\ref{ThmModulation} combined with \eqref{AbstractDamping}.
\end{proof}

\begin{remark}[Pointwise decay]\label{RemPointwise}
Under the hypotheses of Proposition~\ref{PropDampingAbstract}, the Volterra equations \eqref{Volterra} can be solved by the resolvent kernels of $-\sigma N_c'$ and of the ``regularized'' sine kernel \cite{Gripenberg}, and one may transfer pointwise decay of the free magnetization $(\CC^o,\SS^o)(t)$ to the magnetization of $f^{dyn}$ as in \cite{FHR21}.\end{remark}
\section{Non-even steady states}\label{SecNonEven}

Throughout the paper the steady states were even in $v$. This section collects
the changes needed to cover the general steady states of \eqref{VHMF}, and
proves Theorem~\ref{ThmNonEven}. The new feature is that the odd part of the
energy distribution carries a current, which couples the amplitude and position
channels: the dispersion relation becomes a full $2\times2$ matrix, with an
explicit off-diagonal entry, and this modifies the determinant at the trapping
scale by the term $-\tilde c^{\,2}\vt^2$ of \eqref{DetIntro} and produces the
drift $\alpha(t)$ of the centering. Otherwise the setting is the same as in
Section~\ref{SecSmall}: the odd part carries no density, so the stationary and
modulation theory is unchanged up to the normalization of the boost
coefficient. This is the counterpart of \cite[Appendix D]{BGHP}.

\subsection{Setting}\label{SecAsymSetting}
Since $\sgn(v)$ is a constant of the motion on the free orbits only, the general steady state of \eqref{VHMF} with the one-well potential $\psi_\eps$ is
\begin{equation}\label{AsymState}
\mu_S=F(\HH_\eps)+\sgn(v)\,G(\HH_\eps)\,\mathbf 1_{\HH_\eps>0},\qquad\partial_v\mu_S=v\,\partial_e\mu,\qquad\partial_e\mu(x,v):=F'(\HH_\eps)+\sgn(v)\,G'(\HH_\eps)\,\mathbf 1_{\HH_\eps>0},
\end{equation}
with $F$ on $[-2\eps,\infty)$ and $G$ (denoted  $\widetilde{F}$ in Section~\ref{SecIntro}) on $(0,\infty)$; we call $F$ the even part and $G$ the odd part of the energy distribution. Two elementary facts drive everything: the odd part carries no density since
$$
\int\sgn(v)G(v^2/2-\psi_\eps)dv=0,
$$
so that \eqref{SC} involves $F$ only and $\mu_S$ is a steady state for every $G$, and the odd part carries the current 
$$
\int v\mu_S\,dv=2\int_0^\infty G(e)\,de,
$$
which is independent of $x$. 

As $\eps\to0$ the states \eqref{AsymState} tend to the general homogeneous profiles $\mu_h(v)=F(v^2/2)+\sgn(v)G(v^2/2)$, and the free profile of a wave is
\begin{equation}\label{DefMuFAsym}
\mu_F(v):=F(v^2/2)+\sgn(v)\,G(v^2/2)=F(v^2/2)+g(v),
\end{equation}
where $g(v):=\sgn(v)G(v^2/2)$ is odd.

For a general profile the two modes $e^{\pm ix}$ see the two dielectric functions $\HM_\sigma[\mu_h]$ and $\HM_\sigma[\check\mu_h]$, which are related by $\HM_\sigma[\check\mu_h](\theta)=\overline{\HM_\sigma[\mu_h](-\bar\theta)}$ (substitute $v\mapsto-v$ in \eqref{DefHM}). Their half-sum and half-difference are
\begin{equation}\label{HMsplit}
\begin{gathered}
\HM^{ev}(\theta):=\tfrac12\big(\HM_\sigma[\mu_h]+\HM_\sigma[\check\mu_h]\big)(\theta)=\HM_\sigma[F(v^2/2)](\theta),\\
\HM^{odd}(\theta):=\tfrac12\big(\HM_\sigma[\mu_h]-\HM_\sigma[\check\mu_h]\big)(\theta)=-\sigma\int_\R\frac{\vert v\vert\,G'(v^2/2)}{v+\theta}\,dv=2\sigma\theta\int_0^\infty\frac{v\,G'(v^2/2)}{v^2-\theta^2}\,dv,
\end{gathered}
\end{equation}
since $g'(v)=\vert v\vert G'(v^2/2)$ is even. In the real basis $(\cos x,\sin x)$ the linearization at $\mu_h$ is governed by the matrix 
$$
\begin{pmatrix}\HM^{ev}&-i\HM^{odd}\\ i\HM^{odd}&\HM^{ev}\end{pmatrix},
$$
of determinant $\HM_\sigma[\mu_h]\HM_\sigma[\check\mu_h]$. A marginal profile is one with a real zero $\HM_\sigma[\mu_h](c)=0$. By \eqref{DefHMreal} this forces $\mu_h'(-c)=0$, and after the Galilean boost $v\mapsto v+c$ we may assume $c=0$, $\mu_h'(0)=0$. This is the \emph{wave frame}, in which the bifurcating waves are at rest, and all the hypotheses below are stated in it. In the original frame the waves travel at velocity $-c$ and $\theta$ is replaced by $\theta-c$.

\begin{definition}[Generic bifurcation germs, general case]\label{DefGermAsym}
A nonnegative profile $\mu_0=F_0(v^2/2)+\sgn(v)G_0(v^2/2)$ is a generic bifurcation germ if
\begin{enumerate}
\labelitem{(G1$'$)}{G1p} $\HM_\sigma[\mu_0](0)=0$ (equivalently $\HM_\sigma[\check\mu_0](0)=0$), which implies $\mu_0'(0)=0$;
\item[(G2)--(G3)] $\mu_0''(0)=F_0'(0)\ne0$, and $\HM_\sigma[\mu_0](\theta)\ne0$ for $\theta\in\R\setminus\{0\}$ (equivalently for $\HM_\sigma[\check\mu_0]$, whose real zeros are the opposites of those of $\HM_\sigma[\mu_0]$);
\item[(G4)] $\Vert\mu_0\Vert_{\ED}:=\Vert F_0\Vert_{\ED([0,\infty))}+\Vert G_0\Vert_{\mathcal G}<\infty$, where $G\in\mathcal G$ means, with $g$ as in \eqref{DefMuFAsym},
\begin{equation}\label{DefClassG}
g'(0)=0\qquad\text{and}\qquad\Vert G\Vert_{\mathcal G}:=\sup_{0\le a\le4}\big\Vert\langle v\rangle^2\partial_v^ag\big\Vert_{L^\infty(\R)}<\infty .
\end{equation}
\end{enumerate}
\end{definition}

In the wave frame, \ref{G1p} gives $\mu_0'(0)=0$. Since the even part has zero derivative at $v=0$, the odd part of the germ also has zero derivative there. We impose the same condition $g'(0)=0$ in \eqref{DefClassG}. Since $g$ is odd with $g'(0)=0$ and $g'''$ Lipschitz, $g(v)=c_3v^3+O(v^4)$, and as a function of the energy the odd part is only $C^{1,1/2}$ at the separatrix \cite[Lemma D.2]{BGHP}:
\begin{equation}\label{GPrimeBounds}
\vert\partial_e^kG(e)\vert\lesssim\Vert G\Vert_{\mathcal G}\,e^{3/2-k}\quad(0<e\le1),\quad\vert\partial_e^kG(e)\vert\lesssim\Vert G\Vert_{\mathcal G}\,\langle e\rangle^{-1-k/2}\quad(e\ge1),\quad0\le k\le4,
\end{equation}
since $\partial_e=v^{-1}\partial_v$ along $e=v^2/2$. In particular $G(e)=O(e^{3/2})$, $G'(e)=O(e^{1/2})$, and the function $\gamma(v):=G'(v^2/2)/\vert v\vert=g'(\vert v\vert)/v^2$ is even, bounded, Lipschitz on $\R$ and $O(v^{-4})$ at infinity, with $\gamma(0)=\frac12g'''(0)$. 
Writing 
$$
\frac{v^2}{v^2-\theta^2}=1+\frac{\theta^2}{v^2-\theta^2}
$$
in \eqref{HMsplit},
\begin{equation}\label{SlopeHM}
\HM^{odd}(\theta)=\sigma\theta\big[\tilde c-\theta\,\cE\gamma(\theta)\big],\qquad\tilde c:=\int_\R\gamma(v)\,dv=\int_0^\infty\frac{G'(e)}e\,de,\qquad\sup_{\Im\theta\le0}\vert\cE\gamma(\theta)\vert\lesssim\Vert G\Vert_{\mathcal G},
\end{equation}
by Lemma~\ref{LemCauchyHalfPlane}; the integral converges at $e=0$ precisely because of $g'(0)=0$. Hence the marginal zero of a germ is still simple, with the complex slopes
\begin{equation}\label{SlopesGerm}
\HM_\sigma[\mu_0](\theta)=\sigma\theta\big[i\pi F_0'(0)+\tilde c_0\big]+O(\theta^2),\qquad\HM_\sigma[\check\mu_0](\theta)=\sigma\theta\big[i\pi F_0'(0)-\tilde c_0\big]+O(\theta^2).
\end{equation}
Note that \eqref{SCcond} is the same condition for $\HM_\sigma[\mu_0]$ and for $\HM_\sigma[\check\mu_0]$, since $\theta\mapsto-\bar\theta$ preserves $\Cm$.

\begin{definition}[the box, general case]\label{DefBoxAsym}
Let $\mu_0$ be a germ in the sense of Definition~\ref{DefGermAsym}. A steady state \eqref{AsymState} belongs to $\BBox_{\eps_0}(\mu_0)$ if \ref{B1}--\ref{B3} of Definition~\ref{DefBox} hold with $\mu_F$ the full free profile \eqref{DefMuFAsym} in \ref{B1}, and $\Vert F\Vert_{\ED([-2\eps,\infty))}+\Vert G\Vert_{\mathcal G}\le2\Vert\mu_0\Vert_{\ED}$ in \ref{B3}.
\end{definition}

Since \eqref{SC} does not involve $G$, Lemmas~\ref{LemSagdeev}--\ref{LemBox} and Proposition~\ref{PropCurves} hold verbatim with $G$ carried along as a free parameter: every curve $(F(\cdot,\eps),\eps)$ of Proposition~\ref{PropCurves}, completed by \emph{any} curve $\eps\mapsto G(\cdot,\eps)$ in $\mathcal G$ with $G(\cdot,0)=G_0$, is a curve of steady states \eqref{AsymState} bifurcating from $\mu_0$. 

The lower bounds of Lemma~\ref{LemBox}(iii) hold for both $\HM_\sigma[\mu_F]$ and $\HM_\sigma[\check\mu_F]$. Indeed, setting $\mu_F^{(+)}=\mu_F$ and $\mu_F^{(-)}=\check{\mu}_F$, by \eqref{SlopeHM} and \eqref{HMQuadratic}, for $\Im\theta\le0$,
$$
\HM_\sigma[\mu_F^{(\pm)}](\theta)=\HM_\sigma[\mu_F](0)+\sigma\theta\big[i\pi F'(0)\pm\tilde c_F\big]+O(\theta^2),\qquad\tilde c_F:=\int_0^\infty\frac{G'(e)}e\,de,
$$
with a constant depending only on $M$ in the remainder, and $\vert i\pi F'(0)\pm\tilde c_F\vert\ge\pi\vert F'(0)\vert$ since $\tilde c_F$ is real, so that the proof of Lemma~\ref{LemBox}(iii) applies. We shall also use that $\vert\tilde c_F-\tilde c_0\vert\le\int_\R\vert\gamma_F-\gamma_0\vert\lesssim\sqrt{\eps_0M}$ by \ref{B1} and \ref{B3} (the function $\vert g_F'-g_0'\vert(v)/v^2$ is bounded by $\min\{\eps_0v^{-2},CM\}$).

\subsection{The dispersion matrix}\label{SecAsymDispersion}

Linearizing \eqref{LVHMF} at \eqref{AsymState} gives 
$$
\partial_tf+\{f,\HH_\eps\}=\{\mu_S,\psi\}=-v\,\partial_e\mu\,\partial_x\psi,
$$
and the Duhamel formula \eqref{Duhamel} holds with $F'(\HH_\eps)$ replaced by $\partial_e\mu$. Since $\partial_e\mu$ is constant along the orbits, the identity \eqref{KeyIdentity} holds with the weight $\partial_e\mu$, and the computation of Proposition~\ref{PropDispersionRelation} gives, with $N_c,N_s$ as in \eqref{DefN} (the odd part of $\partial_e\mu$ does not contribute to them, by the reflection $(x,v)\mapsto(-x,-v)$) and the \emph{cross-correlation}
\begin{equation}\label{DefNcs}
N_{cs}(t):=\frac1\pi\iint\cos\big(X(x,v,-t)\big)\,\sgn(v)\,G'(\HH_\eps)\mathbf 1_{\HH_\eps>0}\,\sin x\,dxdv,
\end{equation}
which survives the reflection, the system of Volterra equations
\begin{equation}\label{VolterraAsym}
\CC=\CC^o-\sigma N_c'*\CC+\sigma N_{cs}'*\SS,\qquad\SS=\SS^o-\sigma N_{cs}'*\CC-\sigma N_s'*\SS,
\end{equation}
where $*$ is the convolution on $[0,t]$. Here we used that the diagonal terms built on the odd part of the weight and the cross terms built on its even part vanish by the reflection $(x,v)\mapsto(-x,-v)$, and that the coefficient of $\SS$ in the first equation is $-\frac{\sigma}{\pi}\frac{d}{d\tau}\iint\sin(X(-\tau))\partial_e\mu\cos x=-\sigma\frac{d}{d\tau}[N_{cs}(-\tau)]=\sigma N_{cs}^\prime(\tau)$, by the change of variables $\Phi_\eps^{\tau}$ (the coefficient of $\CC$ in the second equation is $-\sigma N_{cs}'(\tau)$ directly from \eqref{DefNcs}). The time reversal $(x,v)\mapsto(x,-v)$ changes the sign of the odd weight and gives $N_{cs}(-t)=-N_{cs}(t)$: $N_{cs}$ is odd, $N_{cs}(0)=0$. Taking Laplace transforms, with
\begin{equation}\label{DefDcs}
\dcs(\theta):=i\sigma\theta\,\widehat{N_{cs}}(\theta),\qquad\Dm(\theta):=\begin{pmatrix}\dc(\theta)&-\dcs(\theta)\\ \dcs(\theta)&\ds(\theta)\end{pmatrix},\qquad\Dm(\theta)\begin{pmatrix}\widehat\CC\\ \widehat\SS\end{pmatrix}=\begin{pmatrix}\widehat{\CC^o}\\ \widehat{\SS^o}\end{pmatrix},
\end{equation}
and $\det\Dm=\dc\ds+\dcs^2$. In angle-energy coordinates, since $X_-=-X_+$ on the free orbits, both branches contribute equally to \eqref{DefNcs}, and with \eqref{SymmetriesCS} ($s_n=-i\vert s_n\vert$ for $n\ge1$),
\begin{equation}\label{NcsAngleEnergy}
\begin{gathered}
N_{cs}(t)=8\sum_{n\ge1}\int_0^\infty G'(H)\,c_n(H)\vert s_n(H)\vert\,\sin(nt\omega)\,\frac{dH}\omega,\\
\dcs(\theta)=8i\sigma\theta\sum_{n\ge1}\int_0^\infty G'(H)\,c_n\vert s_n\vert\,\frac{n\omega}{n^2\omega^2-\theta^2}\,\frac{dH}\omega=-4i\sigma\theta\,\cK\big[\Wc^G_{cs}\big](\theta),
\end{gathered}
\end{equation}
where, in the notation of Section~\ref{SecWeights}, the \emph{cross weights} and the \emph{cross density} are
\begin{equation}\label{DefCrossWeights}
w_{cs,f,n}(\Omega):=c_n\vert s_n\vert\big(h_f(\Omega)\big)D_f(\Omega)\le\tfrac12\big(w_{c,f,n}+w_{s,f,n}\big)(\Omega),\quad
\Wc_{cs}^G(r):=\sum_{n\ge1}\frac1nG'\big(H_f(\tfrac rn)\big)\,w_{cs,f,n}\Big(\frac r{n\sqrt\eps}\Big).
\end{equation}
For the straight-line flow, $c_{\pm1}=\frac12$, $\vert s_1\vert=\frac12$, $\omega=v$, and \eqref{NcsAngleEnergy} gives $\dcs=i\HM^{odd}$, in agreement with the homogeneous block above.

The following statements are proved exactly as in Section~\ref{SecDispersion}: $\dcs$ is holomorphic in $\Cm$, continuous on $\overline{\Cm}$, satisfies $\dcs(-\bar\theta)=\overline{\dcs(\theta)}$ (like $\dc,\ds$, since $N_{cs}$ is real), is real on $i\R_-$ while $\dcs(\theta)/\theta=i\sigma\widehat N_{cs}(\theta)$ is purely imaginary there. It tends to $0$ at infinity. Moreover, $\dcs(\theta)/\theta$ is continuous on $\overline{\Cm}$ with value $i\sigma\tilde c_\eps$ at the origin,
\begin{equation}\label{DefCtildeEps}
\tilde c_\eps:=\widehat{N_{cs}}(0)=\int_0^\infty N_{cs}(t)\,dt=8\sum_{n\ge1}\int_0^\infty G'(H)\,\frac{c_n\vert s_n\vert}{n\omega}\,\frac{dH}\omega=8\int_0^\infty\frac{\Wc_{cs}^G(r)}r\,dr ;
\end{equation}
the diagonal entries and the static values \eqref{StaticValues} are unchanged, $\ds(0)=0$ by Lemma~\ref{LemGoldstone} (whose proof only uses the translation invariance), and $\det\Dm(\theta)=\theta^2\mathfrak d(\theta)$ with $\mathfrak d$ continuous on $\overline{\Cm}$ and $\mathfrak d(0)=\dc(0)e_s(0)-\tilde c_\eps^{\,2}$.
Finally, Proposition~\ref{PropGrowingMode} holds in the form: if $\det\Dm(\theta_*)=0$ for some $\theta_*\in\Cm$ and $(a,b)\in\ker\Dm(\theta_*)\setminus\{0\}$, then $e^{i\theta_*t}(f_*,\psi_*)$ with $\psi_*=a\cos x+b\sin x$ and $f_*=\partial_e\mu\big[-\psi_*+\int_0^\infty\lambda e^{-\lambda t}\psi_*(X(\cdot,-t))dt\big]$, $\lambda=i\theta_*$, is a growing mode of \eqref{LVHMF}. Conversely a growing mode with nonzero potential forces $\det\Dm(-i\lambda)=0$.

\subsection{The two-scale expansion of the determinant}\label{SecAsymTwoScale}
Let $\mu_0$ be a germ as in Definition~\ref{DefGermAsym}, $M=\Vert\mu_0\Vert_{\ED}$, and $\mu_S\in\BBox_{\eps_0}(\mu_0)$. The diagonal entries satisfy Proposition~\ref{PropTwoScale}, whose proof only involves $F$. For the cross entry, the homogeneous density is $\frac14G'(r^2/2)$ (the term $n=1$ of \eqref{DefCrossWeights}, with $c_1\vert s_1\vert D_f\to\frac14$), and $-4i\sigma\theta\cK[\frac14G'(r^2/2)](\theta)=i\HM^{odd}[\mu_F](\theta)$ by \eqref{HMsplit}.

\begin{lemma}[the cross entry]\label{LemCrossTerm}
There is $C=C(\mu_0)$ such that, for all $\Im\theta\le0$, with $\vt=\theta/\sqrt\eps$,
\begin{equation}\label{CrossTwoScale}
\begin{gathered}
\big\vert\dcs(\theta)-i\HM^{odd}[\mu_F](\theta)\big\vert\le C\eps\,\vert\log\eps\vert\min\{\vert\vt\vert,1\},\\
\text{hence}\qquad\dcs(\theta)=i\sigma\theta\big[\tilde c_F+O(\vert\theta\vert+\sqrt\eps\,\vert\log\eps\vert\min\{1,\vert\vt\vert^{-1}\})\big],
\end{gathered}
\end{equation}
where 
$$
\tilde c_F=\int_0^\infty G'(e)e^{-1}de
$$ 
is the slope \eqref{SlopeHM} of the free part; in particular $\tilde c_\eps=\tilde c_F+O(\sqrt\eps)$, and $\dcs(\sqrt\eps\vt)=i\sigma\sqrt\eps\,\vt\,[\tilde c_F+O_K(\sqrt\eps\,\vert\log\eps\vert)]$ for $\vert\vt\vert\le K$. 
\end{lemma}
\begin{proof}
By \eqref{NcsAngleEnergy}, the scale invariance $\cK[g](\sqrt\eps\vt)=\cK[g(\sqrt\eps\,\cdot)](\vt)$ and \eqref{DefCrossWeights},
\[
\dcs(\theta)-i\HM^{odd}[\mu_F](\theta)=-4i\sigma\theta\,\cK[\mathcal R_{cs}](\vt),\quad
\mathcal R_{cs}(s):=\sum_{n\ge1}\frac1nG'\big(\eps h_f(\tfrac sn)\big)w_{cs,f,n}\Big(\frac sn\Big)-\frac14G'\Big(\frac{\eps s^2}2\Big),
\]
and \eqref{CauchyHalfPlaneBounds} gives 
$$
\vert\theta\,\cK[\mathcal R_{cs}](\vt)\vert\lesssim\sqrt\eps\vert\vt\vert\min\{1,\vert\vt\vert^{-1}\}N_1(\mathcal R_{cs}).
$$
We claim that $N_1(\mathcal R_{cs})\lesssim M\sqrt\eps\,\vert\log\eps\vert$, which gives the first bound. The proof follows that of Lemma~\ref{LemTrappingScale}, with $F'(\eps h)-F'(0)=O(\eps\langle h\rangle)$ replaced by $G'(\eps h)=O(\min\{(\eps h)^{1/2},\langle\eps h\rangle^{-3/2}\})$ and $G''(e)=O(e^{-1/2})$ for $e\le1$ by \eqref{GPrimeBounds}: in the free term $n=1$, $w_{cs,f,1}(s)=\frac14+O(\langle s\rangle^{-4})$ (as $c_1$ and $\vert s_1\vert$ are both $\frac12+O(\Omega^{-4})$ and $D_f=1+O(\Omega^{-4})$, see the proof of Lemma~\ref{LemWeights}(iv) in Appendix~\ref{AppPendulum}), and 
$$
\vert G'(\eps h_f(s))-G'(\eps s^2/2)\vert\lesssim\eps\,\vert\eta(s)\vert\sup\vert G''\vert\lesssim M\sqrt\eps\min\{s,s^{-1}\}\langle\eps s^2\rangle^{-3/2},
$$
whose $L^1$ norm is $O(M\sqrt\eps\log(1/\eps))$ because of the range $1\le s\le\eps^{-1/2}$, where it is of size $\sqrt\eps/s$ (this is the only source of the logarithm), while its $L^\infty$ norm, $\sup_ss\vert\cdot\vert$, $\Vert s^{-1}\cdot\Vert_{L^\infty(0,1)}$ and the weighted derivative norm are $O(M\sqrt\eps)$ (the derivative bound uses $\vert G'''(e)\vert\lesssim e^{-3/2}$ together with the factor $\eps\eta'(s)$), and $s\mathcal R_{cs}\in L^2(1,\infty)$. For the free terms $n\ge2$ one uses $\vert G'(\eps h_f(\Omega))\vert\lesssim M\sqrt\eps\,\Omega\langle\Omega\rangle$ (since $h_f(\Omega)\lesssim\Omega^2\langle\Omega\rangle^2$) and 
$$
w_{cs,f,n}(\Omega)\le\frac12(w_{c,f,n}+w_{s,f,n})\le a_n\langle\Omega\rangle^{-4},
$$
together with 
$$
\vert\partial_\Omega[G'(\eps h_f)]\vert w_{cs,f,n}\lesssim\sqrt\eps\,\Omega D_f\,w_{cs,f,n}/\sqrt{h_f(\Omega)},
$$
which is bounded by $\sqrt\eps\,a_n'\langle\Omega\rangle^{-4}$ with $\sum_nn\,a_n'<\infty$ (Appendix~\ref{AppPendulum}: near the separatrix $w_{cs,f,n}=O(\Omega^{-1}e^{-2\pi/\Omega})$ while $h_f\simeq32e^{-2\pi/\Omega}$); there are no trapped terms. The second form of \eqref{CrossTwoScale} follows from \eqref{SlopeHM}, and the expansion of $\tilde c_\eps$ from $\tilde c_\eps-\tilde c_F=8\int_0^\infty\mathcal R_{cs}(s)s^{-1}ds$ (by \eqref{DefCtildeEps}), where the integral is $O(\sqrt\eps)$ without logarithm, since $\int_0^\infty\min\{s,s^{-1}\}s^{-1}ds<\infty$.
\end{proof}

\begin{proposition}[the determinant at the trapping scale]\label{PropDetExpansion}
Uniformly for $\Im\vt\le0$, with the constants $F'(0)$ and $\tilde c_F$ of the wave,
\begin{equation}\label{DetExpansion}
\det\Dm(\sqrt\eps\,\vt)=\eps\,\vt^2\big[\Delta(\vt)+O(\sqrt\eps\,\vert\log\eps\vert\langle\vt\rangle^2)\big],\qquad\Delta(\vt):=F'(0)^2\,\qs(\vt)\,\pc(\vt)-\tilde c_F^{\,2},
\end{equation}
and \eqref{DetIntro} holds; replacing $F'(0),\tilde c_F$ by the constants of the germ costs a further $O(\eps\sqrt{\eps_0}\langle\vt\rangle^{2}\vert\vt\vert^2)$.
\end{proposition}
\begin{proof}
By \eqref{SoftForm}, $\dc\ds=\eps\vt^2F'(0)^2\pc\qs+O(\eps^{3/2}\vert\vt\vert^2\langle\vt\rangle^2)$, and by Lemma~\ref{LemCrossTerm}, $\dcs^2=-\eps\vt^2[\tilde c_F+O(\sqrt\eps\,\vert\log\eps\vert\langle\vt\rangle)]^2$; the last assertion is Lemma~\ref{LemBox}(i) and the bound on $\tilde c_F-\tilde c_0$ above.
\end{proof}

\begin{proposition}[the bracket]\label{PropBracket}
Let $A\ne0$ and $B$ be real numbers and $\Delta(\vt):=A^2\qs(\vt)\pc(\vt)-B^2$. Then $\Delta$ is continuous on $\overline{\Cm}$, $\Delta(0)=A^2\kappa\qs(0)-B^2<0$, $\Delta(\vt)\to-\pi^2A^2-B^2$ as $\vert\vt\vert\to\infty$, and there is $c=c(A,B)>0$ with $\vert\Delta(\vt)\vert\ge c$ for all $\Im\vt\le0$; the constant $c$ may be taken uniform for $(A,B)$ in a compact subset of $(\R\setminus\{0\})\times\R$.
\end{proposition}
\begin{proof}
Continuity and the limits are Proposition~\ref{PropCoercivity}(i) ($\qs\simeq i\pi/\vt$, $\pc\simeq i\pi\vt$ at infinity). On the imaginary axis $\qs<0<\pc$ by \eqref{UniversalImaginaryAxis}, so $\Delta\le-B^2-A^2\vert\qs\pc\vert<0$. Off the imaginary axis, and on $\R\setminus\{0\}$ for the boundary values, $\Im\qs$ and $\Im\pc$ are nonzero with the same sign (Proposition~\ref{PropCoercivity}(ii)), so $\qs$ and $\pc$ lie in the same open half-plane $\{\pm\Im>0\}$, their arguments lie in $(0,\pi)$ or in $(-\pi,0)$, the argument of the product lies in $(0,2\pi)$ or $(-2\pi,0)$, and $\qs\pc\notin[0,\infty)$; hence $A^2\qs\pc\ne B^2$. The lower bound follows by compactness and the limit at infinity, and its uniformity in $(A,B)$ from the joint continuity of $(A,B,\vt)\mapsto\Delta(\vt)$ on $(\R\setminus\{0\})\times\R\times(\overline{\Cm}\cup\{\infty\})$.
\end{proof}

\subsection{Modulation theory}\label{SecAsymModulation}
The Galilean modes of a non-even state are $\tau_S=\eps\,\partial_e\mu\sin x$ and $b_S(t)=\partial_e\mu\,(v-t\partial_x\psi_\eps)$, and the stationary solutions of Lemma~\ref{LemStationary} become $f=g(\HH_\eps)+\sgn(v)\tilde g(\HH_\eps)\mathbf 1_{\HH_\eps>0}-\partial_e\mu\,(a\cos x+b\sin x)$, with the same constraint \eqref{TangentConstraint} on $a$ (the same computation applies, $\{\partial_e\mu\cos x,\HH_\eps\}=-v\,\partial_e\mu\sin x$, and the odd part of $\partial_e\mu$ has zero density). The centering integral $\Jc$ of \eqref{DefCenteringIntegral} is unchanged, since $\partial_x\widetilde\Theta$ is even in $v$. What changes is that the boost mode is no longer well prepared up to an odd direction: its free averages are
\begin{equation}\label{BoostAveragesAsym}
\langle b_S(0)\rangle_\pm(H)=\pm\omega(H)F'(H)+\omega(H)G'(H),
\end{equation}
and the branch-even part $\omega G'$ has a nonzero density, which must be absorbed by the stationary part. Let
\begin{equation}\label{DefMfrak}
\mathfrak m:=\int_0^\infty G'(e)\,c_0(e)\,de,\qquad\text{so that}\qquad\CC\big[\omega(\HH_\eps)G'(\HH_\eps)\mathbf 1_{\HH_\eps>0}\big]=\frac1\pi\int_0^\infty\omega G'\cdot2\cdot2\pi c_0\,\frac{dH}\omega=4\mathfrak m .
\end{equation}

\begin{theorem}[modulation decomposition, general case]\label{ThmModulationAsym}
Let $\mu_S$ be as in \eqref{AsymState} with $\Vert F\Vert_{\ED}+\Vert G\Vert_{\mathcal G}<\infty$, $\dc(0)\ne0$, $\Jc\ne0$ and
\begin{equation}\label{DefNfrak}
\mathfrak N:=\Jc-\frac{16\pi\sigma\,\mathfrak m^2}{\dc(0)}\ne0 .
\end{equation}
Every $f_0$ with $\langle v\rangle^3f_0\in L^\infty$ decomposes uniquely as $f_0=f^{st}+f^{odd}+\alpha\tau_S+\beta b_S(0)+w$, where $f^{st}=g(\HH_\eps)-a\,\partial_e\mu\cos x$ is stationary with potential $a\cos x$, $f^{odd}=\sgn(v)\tilde g(\HH_\eps)\mathbf 1_{\HH_\eps>0}$, and $w$ is well prepared and satisfies \eqref{CenteringConditions}. Explicitly, $\alpha=-\Jc^{-1}\iint(x-\widetilde\Theta)f_0$ as in \eqref{ModulationFormulas}, $(a,\beta)$ solve the linear system
\begin{equation}\label{SystemAsym}
\dc(0)\,a-4\sigma\mathfrak m\,\beta=-\sigma\,\CC^{st}[f_0],\qquad-4\pi\mathfrak m\,a+\Jc\,\beta=4\pi\int_0^\infty\langle f_0\rangle_{odd}(e)\,de-\iint vf_0\,dxdv,
\end{equation}
of determinant $\dc(0)\mathfrak N\ne0$, and $g=\langle f_0\rangle_{ev}+aF'c_0-\beta\omega G'\mathbf 1_{H>0}$, $\tilde g=\langle f_0\rangle_{odd}+aG'c_0-\beta\omega F'$ on $H>0$. For even waves $\mathfrak m=0$, $\mathfrak N=\Jc$, and the system is diagonal: this is Theorem~\ref{ThmModulation}.
\end{theorem}
\begin{proof}
As in the proof of Theorem~\ref{ThmModulation}, the orbit averages of the terms are $\langle f^{st}\rangle_\tau=g-aF'c_0$, $\langle f^{st}\rangle_\pm=g-a(F'\pm G')c_0$, $\langle f^{odd}\rangle_\pm=\pm\tilde g$, $\langle\tau_S\rangle=0$ and \eqref{BoostAveragesAsym}; the well-preparedness of $w$ determines $g$ and $\tilde g$ as stated, for any $(a,\alpha,\beta)$. The constraint \eqref{TangentConstraint}, $a\Lambda_F=-\sigma\CC[g(\HH_\eps)]$, gives $a\dc(0)=-\sigma\CC^{st}[f_0]+\beta\sigma\CC[\omega G'\mathbf 1_{H>0}]$ by \eqref{StaticValues} and \eqref{DefMfrak}, which is the first equation. For the momentum, 
$$
\iint vf^{st}=-a\iint_{\{H>0\}}\vert v\vert G'(\HH_\eps)\cos x=-2a\int_\T\cos x\,dx\int_0^\infty G'=0,
$$
$\iint vf^{odd}=4\pi\int_0^\infty\tilde g$, $\iint v\tau_S=0$ and $\iint vb_S(0)=-\iint\mu_S=-\iint F(\HH_\eps)$; inserting $\tilde g$ and $\fn=\Jc$ (Lemma~\ref{LemCenteringIntegral}), the condition $\iint vw=0$ is the second equation. The centering condition $\iint(x-\widetilde\Theta)w=0$ becomes $\iint(x-\widetilde\Theta)f_0=-\alpha\Jc$, since $x-\widetilde\Theta$ is odd in $x$ while $f^{st}$, $f^{odd}$ and $b_S(0)$ are even in $x$. Eliminating $a$ from \eqref{SystemAsym} gives 
$$
\beta\,\mathfrak N=4\pi\int\langle f_0\rangle_{odd}-\iint vf_0-4\pi\sigma\mathfrak m\,\CC^{st}[f_0]/\dc(0)
$$
and ends the proof.
\end{proof}

\begin{lemma}\label{LemNormalizationAsym}
For $\mu_S\in\BBox_{\eps_0}(\mu_0)$, $\mathfrak m=-\frac\eps4\tilde c_F+O(\eps^{3/2})$ and
\begin{equation}\label{NfrakSmall}
\mathfrak N=-\frac{\eps^{3/2}}{F'(0)}\Big[2^{3/2}\mathfrak J\,F'(0)^2+\frac\pi\kappa\,\tilde c_F^{\,2}\Big]+O(\eps^2),
\end{equation}
so that $\mathfrak N\ne0$ for $\eps$ small, with the sign of $-F'(0)$, whatever the odd part is.
\end{lemma}
\begin{proof}
By \eqref{FreeFormulas} and the expansions of $E,K$ for small modulus, 
$$
c_0(h)=-\frac1{8a^2}+O(a^{-4})=-\frac1{4h}+O(h^{-2})
$$ as $h\to\infty$ (the average of $\cos x$ along a fast orbit), while $\vert c_0\vert\le1$. Hence 
\begin{align*}
\mathfrak m &=\eps\int_0^\infty G'(\eps h)c_0(h)dh=-\frac\eps4\int_\eps^\infty G'(e)e^{-1}de+O\big(\eps\int_0^1\vert G'(\eps h)\vert dh\big)+O\big(\eps\int_1^\infty\vert G'(\eps h)\vert h^{-2}dh\big)
\\
&=-\frac\eps4\tilde c_F+O(\eps^{3/2}).
\end{align*}
Then \eqref{NfrakSmall} follows from \eqref{CenteringSmall} and $\dc(0)=\kappa\sigma\sqrt\eps F'(0)+O(\eps)$. Thus
$$
16\pi\sigma\mathfrak m^2/\dc(0)=\pi\eps^{3/2}\tilde c_F^{\,2}/(\kappa F'(0))+O(\eps^2).
$$
Both terms of the bracket are nonnegative and the first is positive.
\end{proof}

This is the HMF form of \cite[Lemma D.7]{BGHP}: the boost coefficient is normalized by $\mathfrak N$, the momentum of the well-prepared part of the boost mode, and the current of the wave contributes to it at the same order $\eps^{3/2}$ as the even part, with the same sign.

\subsection{Proof of Theorem~\ref{ThmNonEven}}\label{SecAsymProof}
For non-even states the notion of linear stability up to modulation of Section~\ref{SecStabIntro} has to be weakened, because the centering of the wave drifts: we say that $\mu_S$ is linearly stable up to modulation if every solution $f$ of \eqref{LVHMF} with $\langle v\rangle^3f_0\in L^\infty$ decomposes as $f=f^{st}+f^{odd}+f^{gal}+f^{dyn}$ with $f^{st}$, $f^{odd}$ as in Section~\ref{SecStabIntro}, $f^{gal}=[(\alpha+\alpha(t))\partial_x+\beta(\partial_v+t\partial_x)]\mu_S$ for constants $\alpha,\beta$ and a continuous function $\alpha(t)$ with $\alpha(0)=0$, $\vert\alpha(t)\vert\lesssim\sqrt t$, where $f^{gal}+f^{dyn}$ is a solution of \eqref{LVHMF} and the magnetization of $f^{dyn}$ is square integrable in time. Since $\partial_t[\alpha(t)\tau_S]=\alpha'(t)\tau_S$, neither $f^{gal}$ nor $f^{dyn}$ is a solution by itself unless $\alpha(t)\equiv0$, which is the even case. The magnetization then satisfies \eqref{MagnetizationAsymptotics} with $\alpha$ replaced by $\alpha+\alpha(t)$.

Let $\mu_0$ be a germ in the sense of Definition~\ref{DefGermAsym}, $\eps_0\le\eps_1(\mu_0)$ small, and $\mu_S\in\BBox_{\eps_0}(\mu_0)$.

\medskip\noindent{\em Lower bounds.} Assume that \eqref{SCcond} fails. In the homogeneous region $\vert\theta\vert\ge K\sqrt\eps$, $\vert\HM_\sigma[\mu_F^{(\pm)}](\theta)\vert\ge c_1\min\{1,\vert\theta\vert\}$ by the extension of Lemma~\ref{LemBox}(iii) noted in Section~\ref{SecAsymSetting}, and
\begin{equation*}
\begin{split}
\det\Dm-\HM_\sigma[\mu_F]\HM_\sigma[\check\mu_F]&=(\dc-\HM^{ev})\ds+\HM^{ev}(\ds-\HM^{ev})+(\dcs-i\HM^{odd})(\dcs+i\HM^{odd})\\&={O\big(\sqrt\eps\,(\vert\theta\vert+\sqrt\eps)\big)+O\big(\eps\vert\log\eps\vert\,\vert\theta\vert\big),\qquad K\sqrt\eps\le|\theta|\le1,}
\end{split}
\end{equation*}
by Proposition~\ref{PropTwoScale}(i) and Lemma~\ref{LemCrossTerm}, since 
$$
\vert\ds\vert+\vert\HM^{ev}\vert+\vert\HM^{odd}\vert\lesssim\vert\theta\vert+\sqrt\eps
$$ 
for $\vert\theta\vert\le1$ (Lemma~\ref{LemHMQuadratic}, \eqref{SlopeHM}) and all the entries are bounded. {On $K\sqrt\eps\le|\theta|\le1$ this gives
\[
 \frac{|\det\Dm-\HM_\sigma[\mu_F]\HM_\sigma[\check\mu_F]|}{|\theta|^2} \lesssim \frac{\sqrt\eps+\eps|\log\eps|}{|\theta|}\le \frac{1+\sqrt\eps|\log\eps|}{K}.
\]
The middle bound is largest at $|\theta|=K\sqrt\eps$. Choosing $K$ large and then $\eps$ small makes the relative error at most $c_1^2/2$. For $|\theta|\ge1$ the absolute error is
$O(\sqrt\eps+\eps|\log\eps|)$.} Hence $\vert\det\Dm(\theta)\vert\ge\frac12c_1^2\min\{\vert\theta\vert^2,1\}$ there, for $K$ large and $\eps$ small. In the trapping region $\vert\vt\vert\le K$, Propositions~\ref{PropDetExpansion} and~\ref{PropBracket} (with $A=F'(0)$, $B=\tilde c_F$, whose lower bound $c$ is uniform over the box by Lemma~\ref{LemBox}(i) and the bound on $\tilde c_F-\tilde c_0$) give $\vert\det\Dm(\theta)\vert\ge\frac c2\vert\theta\vert^2$. Altogether
\begin{equation}\label{DetLowerBound}
\vert\det\Dm(\theta)\vert\ge c_2\min\{\vert\theta\vert^2,1\}\qquad\text{for all }\Im\theta\le0,
\end{equation}
and in the trapping region the entries satisfy $\vert\dc\vert\lesssim\sqrt\eps\langle\vt\rangle$, $\vert\ds\vert\lesssim\vert\theta\vert^2/\sqrt\eps$, $\vert\dcs\vert\lesssim\vert\theta\vert$, while for $\vert\theta\vert\ge K\sqrt\eps$ they are $O(\vert\theta\vert+\sqrt\eps)=O(\vert\theta\vert)$ when $\vert\theta\vert\le1$ and bounded otherwise.

\medskip\noindent{\em The stable case.} By Proposition~\ref{PropTwoScale}(iii), $\dc(0)\ne0$; $\Jc\ne0$ and $\mathfrak N\ne0$ (Lemma~\ref{LemNormalizationAsym}), so Theorem~\ref{ThmModulationAsym} decomposes the datum, and it remains to study the solution $f^d$ of \eqref{LVHMF} with the well-prepared datum $w$, whose free magnetization satisfies $\Vert\CC^o\Vert_{L^2}\lesssim\Vert w\Vert_{L^2}$ and $\widehat{\SS^o}=-\theta^2\widehat{\widetilde{\mathsf C}}$ with $\Vert\widetilde{\mathsf C}\Vert_{L^2}\lesssim\eps^{-1}\Vert w\Vert_{L^2}$ (Lemma~\ref{LemFreeMagn} and the proof of Proposition~\ref{PropDampingAbstract}, which only use the well-preparedness and \eqref{CenteringConditions}). Inverting \eqref{DefDcs},
\begin{equation}\label{InverseAsym}
\widehat\CC=\frac{\ds\,\widehat{\CC^o}+\dcs\,\widehat{\SS^o}}{\det\Dm},\qquad
\widehat\SS=\frac{-\dcs\,\widehat{\CC^o}+\dc\,\widehat{\SS^o}}{\det\Dm}.
\end{equation}
For $\vert\theta\vert\le K\sqrt\eps$ we substitute $\widehat{\SS^o}=-\theta^2\widehat{\widetilde{\mathsf C}}$ and use the bounds $\vert\ds/\det\Dm\vert\lesssim\eps^{-1/2}$, $\vert\dcs\theta^2/\det\Dm\vert\lesssim\vert\theta\vert\le K\sqrt\eps$ and $\vert\dc\theta^2/\det\Dm\vert\lesssim\sqrt\eps\langle K\rangle$, which follow from \eqref{DetLowerBound} and the bounds on the entries; for $\vert\theta\vert\ge K\sqrt\eps$ we keep $\widehat{\SS^o}$ and use 
$$
\vert\ds/\det\Dm\vert+\vert\dc/\det\Dm\vert+\vert\dcs/\det\Dm\vert\lesssim\min\{\vert\theta\vert,1\}^{-1}\le(K\sqrt\eps)^{-1}.
$$
Hence, by the Paley--Wiener theorem, $\CC\in L^2(0,\infty)$ and the second term of $\widehat\SS$ is the transform of an $L^2$ function, both with norms $\lesssim\eps^{-1/2}\Vert w\Vert_{L^2}$. The first term of $\widehat\SS$ has a simple pole at the origin: writing $\Gamma(\theta):=\theta\dcs(\theta)/\det\Dm(\theta)=(\dcs/\theta)/\mathfrak d$, which is continuous on $\overline{\Cm}$ with
\begin{equation}\label{DefGamma0}
\Gamma(0)=i\sigma\Gamma_0,\qquad\Gamma_0:=\frac{\tilde c_\eps}{\dc(0)e_s(0)-\tilde c_\eps^{\,2}}=\frac{\tilde c_F}{\Delta(0)}+O(\sqrt\eps)\in\R,
\end{equation}
and such that $\vert\Gamma(\theta)-\Gamma(0)\vert\le C\eps^{-1/2}\vert\theta\vert$ on $\overline{\Cm}$ (for $\vert\theta\vert\ge K\sqrt\eps$ both values are $O(1)$ and $\vert\theta\vert^{-1}\le(K\sqrt\eps)^{-1}$; for $\vert\theta\vert\le K\sqrt\eps$ it follows from $\vert\mathfrak d\vert\ge c$ there, from $\vert\dc(\theta)-\dc(0)\vert\lesssim\eps^{-1/2}\vert\theta\vert^2\le K\vert\theta\vert$ (by \eqref{TwoScaleSoftBis} and $\pc(\vt)-\pc(0)=2\vt^2\cK[W_c/s](\vt)=O(\vert\vt\vert^2)$), and from the identity $\cC[h](\theta)-\cC[h](0)=\theta\,\cC[h/u](\theta)$ of \eqref{CauchyDivision} applied to the Cauchy representations of $e_s=\ds/\theta^2$ and $\dcs/\theta$: their densities vanish at $u=0$ and, divided by $u$, are $\Wc_s^F(\vert u\vert)/u^2$ and $\Wc^G_{cs}(\vert u\vert)/\vert u\vert$ up to constants, whose Cauchy transforms are at most $O(\eps^{-1})$ and $O(\eps^{-1/2})$ by the scaling $u=\sqrt\eps s$ and Lemma~\ref{LemCauchyBound} (using \eqref{GPrimeBounds} for $\Wc^G_{cs}$), so that $\dc$, $e_s$ and $\dcs/\theta$ satisfy $\vert g(\theta)-g(0)\vert\lesssim_K C_g\vert\theta\vert$ with $C_g=1,\eps^{-1},\eps^{-1/2}$ respectively, while $\dc(0)=O(\sqrt\eps)$, $e_s=O(\eps^{-1/2})$ and $\dcs/\theta=O(1)$), we have
\[
-\frac{\dcs\,\widehat{\CC^o}}{\det\Dm}=-\Gamma(0)\frac{\widehat{\CC^o}(\theta)}\theta-\frac{\Gamma(\theta)-\Gamma(0)}{\theta}\widehat{\CC^o}(\theta),
\]
where the second term is the transform of an $L^2$ function of norm $\lesssim\eps^{-1/2}\Vert w\Vert_{L^2}$, and the first is $\sigma\Gamma_0$ times the Laplace transform of $\int_0^t\CC^o(s)ds$, since $\widehat{\CC^o}/\theta=i\,\widehat{\int_0^\cdot\CC^o}$. Define
\begin{equation}\label{DefDrift}
\alpha(t):=\frac{\Gamma_0}\eps\int_0^t\CC^o(s)\,ds,\qquad\vert\alpha(t)\vert\le\frac{\vert\Gamma_0\vert}\eps\sqrt t\,\Vert\CC^o\Vert_{L^2}\lesssim\eps^{-1}\sqrt t\,\Vert w\Vert_{L^2},\qquad f^{dyn}:=f^d-\alpha(t)\,\tau_S .
\end{equation}
Since $\SS[\tau_S]=\sigma\eps$ and $\CC[\tau_S]=0$, the magnetization of $f^{dyn}$ is $(\CC,\SS-\sigma\Gamma_0\int_0^t\CC^o)$, which is in $L^2(0,\infty)$ with norm $\lesssim\eps^{-1/2}\Vert w\Vert_{L^2}$. This proves \ref{S} with the drifting centering $\alpha+\alpha(t)$, and the bound \eqref{DampingQuant} for $f^{dyn}$. For even waves $\dcs\equiv0$, $\Gamma_0=0$, $\alpha(t)\equiv0$, and we recover Section~\ref{SecProofMain}. When $\CC^o\in L^1(0,\infty)$, which holds for data with additional regularity along the orbits, $\alpha(t)$ converges to the finite shift $\Gamma_0\eps^{-1}\int_0^\infty\CC^o$.

\medskip\noindent{\em The unstable case.} Assume \eqref{SCcond}. The zero set $Z$ of $\HM_\sigma[\mu_0]\HM_\sigma[\check\mu_0]$ in $\Cm$ is finite, symmetric under $\theta\mapsto-\bar\theta$, and bounded away from the real axis by (G3) of Definition~\ref{DefGermAsym} and \eqref{SlopesGerm}. With $\rho$ and $\mathcal K_\rho$ as in the proof of Theorem~\ref{ThmMain}, $\vert\HM_\sigma[\mu_0]\HM_\sigma[\check\mu_0]\vert\ge c_\rho$ on $\partial D(\theta_*,\rho)$ and on $\mathcal K_\rho$, while $\sup_{\Im\theta\le0}\vert\det\Dm-\HM_\sigma[\mu_0]\HM_\sigma[\check\mu_0]\vert\lesssim\sqrt{\eps_0}\vert\log\eps_0\vert$ by Proposition~\ref{PropTwoScale}(i), Lemma~\ref{LemCrossTerm} and \ref{B1} (all the entries being bounded). Rouch\'e's theorem gives a zero $\theta_\eps$ of $\det\Dm$ in $D(\theta_*,\rho)$ for every $\theta_*\in Z$, with the multiplicity of $\theta_*$, and no zero in $\mathcal K_\rho$; the growing mode of Section~\ref{SecAsymDispersion} built on $\ker\Dm(\theta_\eps)$ has $\Re\lambda=\vert\Im\theta_\eps\vert$, and the growth rate \eqref{GrowthRate}, with the zeros of $\HM_\sigma[\mu_0]$ (or of $\HM_\sigma[\check\mu_0]$, which have the same imaginary parts), is maximal as before. This proves \ref{I} and completes the proof of Theorem~\ref{ThmNonEven}.
\qed

\subsection*{Acknowledgments}

D. Bian was partially supported by NSFC grant 12271032. B. Pausader and W. Huang were supported by NSF grant DMS-2452275. E. Grenier and B. Pausader are grateful to F. Rousset for interesting discussions on the Vlasov-HMF model.

\subsection*{Use of AI}
Generative AI tools (Claude, Anthropic; Gemini, Google) were used to assist with the verification of computations, numerical checks, the literature search and the editing of the manuscript. The authors reviewed all of the material and take full responsibility for the content of the paper.

\appendix
\section{The pendulum}\label{AppPendulum}

We collect the facts about the normalized pendulum \eqref{NormalizedPendulum} which are used in the paper, prove Lemma~\ref{LemWeights}, and record the numerical values of the universal constants. 

The explicit formulas \eqref{FreeFormulas}--\eqref{TrappedFormulas} are classical and can be found in  \cite{Byrd-Friedman}, \cite[Section 7]{FHR21}, \cite[Appendix A]{BGHP}. They follow from the explicit solution 
$$
\mathcal X=2\,\mathrm{am}(K(1/a)\varphi/\pi,1/a)
$$ 
on free orbits and 
$$
\mathcal X=2\arcsin(a\,\mathrm{sn}(2K(a)\varphi/\pi,a))
$$ 
on trapped orbits, and from the Fourier series of the classical Jacobi functions $\mathrm{am}$ and $\mathrm{sn}$ \cite[22.11]{NIST}.  We define the parameter $a=\sqrt{1+h/2}$, the modulus $k=1/a$ (in the free case) or $k=a$ (in the trapped case), the complementary modulus $k'=\sqrt{1-k^2}$ and the nome $q=e^{-\pi K(k')/K(k)}$. Following \cite[19.5, 19.12]{NIST}, we have, as $k\to0$, 
\begin{equation}\label{EllipticExpansions}
K(k)=\frac\pi2\Big[1+\frac{k^2}4+\frac{9k^4}{64}+O(k^6)\Big],\quad E(k)=\frac\pi2\Big[1-\frac{k^2}4-\frac{3k^4}{64}+O(k^6)\Big],\quad q=\frac{k^2}{16}+\frac{k^4}{32}+O(k^6),
\end{equation}
and as $k \to 1$,
\begin{equation}\label{EllipticExpansionsOne}
K(k)=\log\frac4{k'}+O(k'^2\log k'),\qquad E(k)=1+O(k'^2\log k'),\qquad K(k')=\frac\pi2\big(1+O(k'^2)\big).
\end{equation}

\subsection{Asymptotics of the orbit quantities}

\begin{lemma}\label{LemPendulumEstimates}
We have the following expansions.
\begin{enumerate}
\item[(i)] (fast free orbits) As $\Omega\to\infty$, with $h=h_f(\Omega)$ and $a^2=1+h/2$,
\[
h_f(\Omega)=\frac{\Omega^2}2-1+\frac3{4\Omega^2}+O(\Omega^{-4}),\quad D_f(\Omega)=1-\frac3{2\Omega^4}+O(\Omega^{-6}),\quad c_0(h)=-\frac1{8a^2}+O(a^{-4})=-\frac1{4h}+O(h^{-2}),
\]
\[
c_1(h)=\frac12+O(\Omega^{-4}),\qquad\vert s_1(h)\vert=\frac12+O(\Omega^{-4})
\]
\[  c_n(h)=2n\,4^{-n}\Omega^{2-2n}\big(1+O(\Omega^{-2})\big)\quad(n\ge2),
\qquad 
\vert s_n(h)\vert = 
2n\,4^{-n}\Omega^{2-2n}\big(1+O(\Omega^{-2})\big)\quad(n\ge2).
\]
In particular 
$$
\vert c_n(h)\vert+\vert s_n(h)\vert\le Cn\,\Omega^2(C/\Omega^2)^n
$$ 
for $n\ge2$,
and the same expansions hold for the derivatives in $\Omega$, term by term.
\item[(ii)] (near the separatrix) As $\Omega\to0^+$,
\[
\begin{gathered}
h_f(\Omega)=32e^{-2\pi/\Omega}(1+o(1)),\qquad D_f(\Omega)=\frac{64\pi}{\Omega^3}e^{-2\pi/\Omega}(1+o(1)),\\ h_\tau(\Omega)=-32e^{-\pi/\Omega}(1+o(1)),\qquad D_\tau(\Omega)=-\frac{32\pi}{\Omega^3}e^{-\pi/\Omega}(1+o(1)),
\end{gathered}
\]
and the nomes satisfy 
$$
q_f=e^{-\pi\Omega/2}(1+o(1)), \qquad q_\tau=e^{-\pi\Omega}(1+o(1)).
$$
The prefactors in \eqref{FreeFormulas}--\eqref{TrappedFormulas} are 
$$
\frac{2\pi^2a^2}{K^2}=2\Omega^2(1+o(1)),
\qquad
\frac{2\pi^2}{K^2}=8\Omega^2(1+o(1)).
$$
\item[(iii)] (bottom of the well) As $\Omega\to1^-$,
\[
\begin{gathered}
h_\tau(\Omega)=-2+8(1-\Omega)+O((1-\Omega)^2),\qquad D_\tau(\Omega)=-8+O(1-\Omega),\\ q_\tau=\frac{1-\Omega}4\big(1+O(1-\Omega)\big),\qquad\vert s_1\vert^2=4(1-\Omega)+O((1-\Omega)^2).
\end{gathered}
\]
\item[(iv)] (global bounds) We have
\begin{itemize}
    \item $h_f$ is increasing from $0$ to $\infty$, with $h_f(\Omega)\le \Omega^2/2$ for all $\Omega>0$; 
    \item $\vert h_\tau\vert$ is increasing on $(0,1)$ with $\vert h_\tau(\Omega)\vert\le C\Omega^2$; 
    \item $0<D_f\le C$ on $(0,\infty)$ and $0<-D_\tau\le C$ on $(0,1)$; 
    \item the nomes satisfy $q_f(\Omega)\le e^{-c\Omega}$ for $\Omega\le1$ and $q_f(\Omega)\le C\Omega^{-2}$ for $\Omega\ge1$, $q_\tau(\Omega)\le e^{-c\Omega}$; 
    \item $\sum_{n\in\Z}\vert b_n^j\vert^2\le1$ on every orbit.
    \end{itemize}
\end{enumerate}
\end{lemma}

\begin{proof}
(i) With $k=1/a\to0$, \eqref{EllipticExpansions} gives 
$$
\Omega=\frac{\pi a}{K}=2a 
\Bigl[1-\frac1{4a^2}-\frac5{64a^4}+O(a^{-6})\Bigr],
$$
hence 
$$
\Omega^2=4a^2-2-\frac3{8a^2}+O(a^{-4})=2h+2-\frac3{4h}+O(h^{-2}),
$$
which gives the expansion of $h_f$ by inversion.  Differentiating we obtain 
$$
D_f= \frac{1}{\Omega} \frac{dh}{d\Omega}=1-\frac3{2\Omega^4}+O(\Omega^{-6}).
$$
From 
$$
\frac{E}{K}=1-\frac{k^2}2-\frac{k^4}{16}+O(k^6),
$$ 
we get 
$$
c_0=1+2a^2 \Bigl(\frac{E}{K}-1 \Bigr)=-\frac1{8a^2}+O(a^{-4}).
$$
For $c_1$, we use 
$$
\frac{2\pi^2a^2}{K^2}=8a^2 \Bigl[1-\frac1{2a^2}+O(a^{-4}) 
\Bigr]
$$ 
and 
$$
\frac q{1-q^2}=\frac1{16a^2} \Bigl[1+\frac1{2a^2}+O(a^{-4}) \Bigr],
$$
whose product is $1/2+O(a^{-4})$. The computation for $\vert s_1\vert$ is the same with $q/ (1+q^2)$. For $n\ge2$, we use ${nq^n}/(1\mp q^{2n})\le2nq^n$, 
$$
q=\frac1{16a^2}(1+O(a^{-2}))=\frac1{4\Omega^2}(1+O(\Omega^{-2}))
$$ 
and the prefactor is 
$$
\frac{2\pi^2a^2}{K^2}=8a^2(1+O(a^{-2}))=2\Omega^2(1+O(\Omega^{-2})).
$$
The expansions are those of analytic functions of $k^2$, so they may be differentiated.

(ii) On free orbits $k'=\sqrt{1-a^{-2}}=\sqrt{h/2}\,(1+O(h))$, so 
$$
K=\frac12\log(32/h)+O(h\log h),
$$
$$
\Omega=\pi a/K=2\pi/\log(32/h)\,(1+O(h)),
$$
which gives $h_f$, and $D_f=\Omega^{-1}dh/d\Omega$ follows. 

On trapped orbits $k'=\sqrt{1-a^2}=\sqrt{-h/2}$, 
$$
K(a)=\frac12\log(32/\vert h\vert)+O(h\log\vert h\vert)
$$ 
and $\Omega=\pi/(2K)$. 

The nomes are $q=e^{-\pi K(k')/K(k)}$ with $K(k')=\frac\pi2(1+O(h))$ and $K(k)=\pi a/\Omega$ (free), $\pi/(2\Omega)$ (trapped). The prefactors follow from $K=\pi a/\Omega$ and $K=\pi/(2\Omega)$.

(iii) With $k=a\to0$, 
$$
\Omega= \frac{\pi}{2K(a)}=1-\frac{a^2}4-\frac{5a^4}{64}+O(a^6),
$$
so $a^2=4(1-\Omega)+O((1-\Omega)^2)$ and $h=2a^2-2$. Moreover, $q=a^2/16+O(a^4)$ and $\vert s_1\vert=(\pi^2/K^2)q^{1/2}/(1+q)=a+O(a^3)$.

(iv) The monotonicity of $h_f,h_\tau$ in $\Omega$ is the monotonicity of the period in the energy: the frequency increases from $0$ to $\infty$ on the free orbits and decreases from $1$ to $0$ on the trapped ones. On a free orbit the period satisfies $2\pi/\Omega=\int_\T [2(h+1+\cos x)]^{-1/2}\,dx\le2\pi/\sqrt{2h}$, giving $h_f(\Omega)\le\Omega^2/2$.
The other bounds follow from (i)--(iii) and compactness. Moreover $\sum_n\vert b_n\vert^2=\langle b^2\rangle\le1$ is Parseval's identity on each orbit.
\end{proof}

\subsection{Proof of Lemma~\ref{LemWeights}}
We write $w_{j,\sharp,n}(\Omega)=\vert b_n^j(h_\sharp(\Omega))\vert^2\vert D_\sharp(\Omega)\vert$ as in \eqref{DefSmallWeights}, and we first prove (iv).

\emph{Free orbits, $n\ge2$, large frequencies.} By Lemma~\ref{LemPendulumEstimates}(i), for $\Omega\ge\Omega_1:=\sqrt{2C}$ one has 
$$
\vert b_n\vert^2\le C^2n^2\Omega^4(C\Omega^{-2})^{2n}\le C^2n^2\Omega^4(C\Omega^{-2})^4\,2^{-(2n-4)},
$$
so that $w_{j,f,n}(\Omega)\le C'n^24^{-n}\Omega^{-4}$ there (with $\Omega^{-8}$ for $n\ge3$), and the same bound (with another constant) holds for $\partial_\Omega w_{j,f,n}$, since the partial derivative with respect to $\Omega$ of the explicit formulas produces an extra polynomial factor in $n$ and the derivative $dq/d\Omega=O(\Omega^{-3})$.

\emph{Free orbits, $n\ge2$, bounded frequencies.} On a compact subset of $(0,\infty)$ the nome is bounded by some $q_0<1$, $D_f$ and the prefactor are bounded, and $\vert b_n\vert\le Cnq_0^n$. The weights and their derivatives are $O(n^Cq_0^n)$. 

Near the separatrix, by Lemma~\ref{LemPendulumEstimates}(ii), $\vert c_n\vert\simeq2\Omega^2\,ne^{-\pi n\Omega/2}/(1-e^{-\pi n\Omega})$, which is $O(\Omega)$ for $n\Omega\le1$ and $O(n\Omega^2e^{-\pi n\Omega/2})$ for $n\Omega\ge1$, while $D_f\simeq64\pi\Omega^{-3}e^{-2\pi/\Omega}$. Hence, for $\Omega\le1$,
\begin{equation}\label{SeparatrixWeights}
\begin{aligned}
w_{j,f,n}(\Omega)
&\lesssim \Omega^{-1}e^{-2\pi/\Omega}
\begin{cases}
1, & n\Omega\le1,\\
n^2\Omega^2e^{-c n\Omega}, & n\Omega\ge1,
\end{cases}\\
&\le
\begin{cases}
Cn e^{-2\pi n}, & 0<\Omega\le 1/n,\\
Cn^2e^{-2\pi/\Omega-c n\Omega}
\le Cn^2e^{-2\sqrt{2\pi cn}},
& 1/n\le\Omega\le1.
\end{cases}
\end{aligned}
\end{equation}
since $\Omega^{-1}e^{-2\pi/\Omega}$ is increasing on $(0,1/n]$ for $n\ge1$ and $\min_\Omega(2\pi/\Omega+cn\Omega)=2\sqrt{2\pi cn}$. Here the asymptotics of $\vert c_n\vert$ near the separatrix are not uniform in $n$, but \eqref{FreeFormulas} gives $\vert c_n\vert^2\lesssim n^2\Omega^4e^{-cn\Omega}$ for $n\Omega\ge1$ and $\Omega\le1$, uniformly in $n$: $q^2=e^{-c(\Omega)\Omega}$ with $c(\Omega)=2K(\sqrt{1-k^2})/a$, which is continuous and tends to $\pi$ at the separatrix, and we take $c:=\inf_{\Omega\le1}c(\Omega)\approx3.12$. The same holds for the $s$-weights and for the derivatives (differentiating in $\Omega$ costs a factor $O(n+\Omega^{-2})$). Altogether $a_n\le Ce^{-c\sqrt n}$ for $n\ge2$, and the same three regimes show that $a_1<\infty$.

\emph{Trapped orbits.} Near the bottom of the well, $q_\tau\simeq(1-\Omega)/4$ and $D_\tau\to-8$, so that $w_{c,\tau,2m}\lesssim m^2((1-\Omega)/4)^{2m}$ and $w_{s,\tau,2m-1}\lesssim(2m-1)^2((1-\Omega)/4)^{2m-1}$. On compact subsets of $(0,1)$ the nome is bounded away from $1$. Near the separatrix the same computation as \eqref{SeparatrixWeights}, with $q_\tau\simeq e^{-\pi\Omega}$ and $\vert D_\tau\vert\simeq32\pi\Omega^{-3}e^{-\pi/\Omega}$, gives $w_{j,\tau,n}(\Omega)\lesssim\Omega^{-1}e^{-\pi/\Omega}(1+n\Omega)^2e^{-c n\Omega}\le Cn^2e^{-c\sqrt n}$ (the odd and even harmonics of the trapped orbits carry $q_\tau^{n/2}$, see \eqref{TrappedFormulas}). Hence $b_n\le Ce^{-c\sqrt n}$, which completes the proof of the bounds on \eqref{WeightsTailBounds}. The statements of (iv) on the term $n=1$ are Lemma~\ref{LemPendulumEstimates}(i): 
$$
2w_{j,f,1}=2\vert b_1\vert^2D_f=2(\frac14+O(\Omega^{-4}))(1+O(\Omega^{-4})).
$$
We also record, for the proof of Lemma~\ref{LemCrossTerm}, that $\sqrt{h_f(\Omega)}\simeq\sqrt{32}e^{-\pi/\Omega}$ near the separatrix, so that 
$$
\Omega D_f\,w_{j,f,n}/\sqrt{h_f}\lesssim\Omega^{-3}e^{-3\pi/\Omega}(1+n\Omega)^2e^{-cn\Omega}
$$ 
obeys the same bounds as \eqref{SeparatrixWeights}, with $\sum_{n \ge 2} n\sup_\Omega\langle\Omega\rangle^4(\cdots)<\infty$.

\emph{(i)--(ii).} Each term of \eqref{DefWeights} is nonnegative, and $W_j(r)=\sum_{n\ge1}\frac1n[2w_{j,f,n}+w_{j,\tau,n}](r/n)$ converges uniformly with its derivative on compact subsets of $(0,\infty)$ by (iv), the individual weights being smooth in $\Omega$ except at the endpoints of their ranges, where they are continuous and have one-sided derivatives: $W_j$ is Lipschitz, with a corner at $r=1$ coming from $w_{s,\tau,1}(\Omega)=\vert s_1\vert^2\vert D_\tau\vert=32(1-\Omega)_++O((1-\Omega)_+^2)$ (Lemma~\ref{LemPendulumEstimates}(iii)). 
The other trapped weights vanish at least quadratically at $\Omega=1$. 

As $r\to0$ every term has $\Omega=r/n\le r$, and 
$$
W_j(r)\le\sum_n\frac1n[2D_f+\vert D_\tau\vert](r/n)\lesssim\sum_n\frac1n\Big(\frac nr\Big)^3e^{-\pi n/r}\lesssim r^{-3}e^{-\pi/r}
$$ 
by Parseval and Lemma~\ref{LemPendulumEstimates}(ii), which gives $W_j(r)=O(e^{-c/r})$. The positivity $W_j>0$ on $(0,\infty)$ and the lower bound on compacts come from the term $2w_{j,f,1}(r)=2\vert b_1^j(h_f(r))\vert^2D_f(r)$, which is continuous and positive by \eqref{FreeFormulas}. As $r\to\infty$, the terms $n\ge2$ and the trapped terms are bounded by 
$$
\sum_{n\ge2}\frac{a_n}n\langle r/n\rangle^{-4}+\sum_{n>r}\frac{b_n}n\lesssim r^{-4}\sum_{n\le\sqrt r}a_nn^3+\sum_{n>\sqrt r}a_n+\sum_{n>r}b_n=O(r^{-4}),
$$
since $a_n,b_n\le Ce^{-c\sqrt n}$, and similarly for the derivatives (with $r^{-5}$).
The term $n=1$ is $\frac12+O(r^{-4})$ with derivative $O(r^{-5})$ by (iv). This proves (i) and (ii). 

\emph{(iii) The sum rules.} Let $R\to\infty$. By \eqref{DefWeights} and the change of variables $r=n\Omega$,
\[
\int_0^RW_j(r)\,dr=\sum_{n\ge1}\int_0^{R/n}\big[2w_{j,f,n}+w_{j,\tau,n}\big](\Omega)\,d\Omega=\sum_{n\ge1}\int_{\{n\Omega\le R\}}\vert b_n^j\vert^2\,\frac{dh}\Omega,
\]
the last integral being over the orbit space $\mathfrak M$ of the normalized pendulum (both free families, hence the factor $2$). By (iv) the terms $n\ge2$ and the trapped terms converge absolutely as $R\to\infty$, so that the cutoff may be replaced, up to $o(1)$, by the energy cutoff $h\le h_f(R)=:R'$ on all of them.
By Parseval's identity on each orbit, 
$$
\sum_{n\ge1}\vert b_n^j\vert^2=\frac12[\langle(b^j)^2\rangle-\vert b_0^j\vert^2],
$$
and by \eqref{Liouville}, 
$$
\int_{\{h\le R'\}}\langle(b^j)^2\rangle\frac{dh}\Omega=\frac1{2\pi}\iint_{\{h\le R'\}}b^j(x)^2\,dxdw=\frac1\pi\int_\T b^j(x)^2\sqrt{2(R'+1+\cos x)}\,dx.
$$
Thus we have
\[
\int_0^RW_j(r)\,dr=\frac12\sqrt{2R'}\Big(1+\frac1{2R'}\Big)-\frac12\int_{\{h\le R'\}}\vert b_0^j\vert^2\frac{dh}\Omega+O(R'^{-3/2})+o(1),
\]
while 
$$
R=\Omega_f(R')=\sqrt{2R'}(1+\frac1{2R'})+O(R'^{-3/2})
$$
by Lemma~\ref{LemPendulumEstimates}(i). Hence
\[
\int_0^R\Big(W_j-\frac12\Big)dr=-\frac12\int_{\{h\le R'\}}\vert b_0^j\vert^2\frac{dh}\Omega+o(1).
\]
For $j=s$, $s_0=0$ and the limit is $0$.
For $j=c$ the limit is $-\frac12\int_{\mathfrak M}\vert c_0\vert^2\frac{dh}\Omega=-\frac\kappa4$, the integral converging since $c_0(h)=O(h^{-1})$ and $dh/\Omega\simeq dh/\sqrt{2h}$ at infinity. This proves \eqref{WeightsSumRules} since $\kappa>0$ is clear.
\qed

\subsection{Numerical values}\label{SecNumerics}
All the numerical values of this paper are computed from \eqref{FreeFormulas}--\eqref{TrappedFormulas} with the complete elliptic integrals of the \texttt{scipy} library, the series in $n$ being truncated at $n=4000$ and the integrals over the orbit space computed in the logarithmic variable $\log\vert h\vert$ to resolve the separatrix. The formulas were validated against direct quadrature of \eqref{DefOrbitFourierIntro} along numerically integrated orbits. We find
\begin{equation}\label{NumericalTable}
\begin{gathered}
\kappa=2\int_{\mathfrak M}\vert c_0\vert^2\frac{dh}\Omega=1.645412\ldots,\qquad
\qs(0)=-4\sum_{n\ge1}\int_{\mathfrak M}\frac{\vert s_n\vert^2}{n^2\Omega^2}\frac{dh}\Omega=-6.17153\ldots,\\
\int_0^\infty k(h)\,dh=2.58311\ldots,\qquad\mathfrak J=2^{-3/2}\Big[\frac{128}9+2\int_0^\infty k(h)\,dh\Big]=6.85485\ldots,
\end{gathered}
\end{equation}
which are the numerical values of the constants $\kappa$, $q_e(0)$ and $\mathfrak J$ of \cite{BGHP} evaluated on the pendulum (Remark~\ref{RemUniversalBGHP}). 

The first identity in \eqref{NumericalTable} is \eqref{DefUniversalIntro}, the second is \eqref{DefQs} at $\vt=0$ together with \eqref{WeightsIdentity}, and the third is \eqref{CenteringSmall}. For the latter we used the closed form $k(h)=2a\big[4E(1/a)-\pi^2/K(1/a)\big]$ which follows from $2(h+1+\cos x)=4a^2(1-a^{-2}\sin^2 (x/2))$ and \eqref{FreeFormulas}, and the asymptotics $k(h)=\frac\pi8a^{-3}(1+O(a^{-2}))$ for the tail of the integral. 

We also computed the sum rules \eqref{WeightsSumRules} directly from the tabulated weights, as a check of the numerical integration: $\int_0^\infty(W_s-\frac12)dr$ and $\int_0^\infty(W_c-\frac12)dr+\frac\kappa4$ are both smaller than $10^{-5}$ in absolute value, once the tail $r\to\infty$ of the tables is taken into account.

\medskip

The universal weights and functions are plotted in Figures~\ref{FigWeights} and~\ref{FigSoft}. The weight $W_s$ has a pronounced maximum, $W_s\approx2.05$ at $r\approx0.85$, followed by the corner at $r=1$, where the trapped $n=1$ weight $32(1-\Omega)_+$ ends.
The weight $W_c$ is smoother, with a maximum $\approx0.66$ at $r\approx1.5$ coming from the harmonics $c_2$ of the trapped orbits and $c_1$ of the slow free orbits. 
On the real axis, $\Im\mathfrak p_j(x-i0)=2\pi xW_j(\vert x\vert)>0$ for $x>0$, and the Nyquist curves $x\mapsto\mathfrak p_j(x-i0)$, $x>0$, stay in the upper half-plane, as Proposition~\ref{PropCoercivity}(ii) asserts. They do not wind around $0$ (for $\pc$ or $\ps / x^2$). Numerically,
\begin{equation}\label{NumericalMinima}
\inf_{\Im\vt\le0}\vert\pc(\vt)\vert=\inf_{x\in\R}\vert\pc(x-i0)\vert\approx0.198\quad(\text{at }x\approx\pm0.705),\qquad
\inf_{\Im\vt\le0}\frac{\vert\ps(\vt)\vert}{\min\{\vert\vt\vert^2,1\}}\approx2.28\quad(\text{at }x\approx\pm1.22),
\end{equation}
the first infimum being attained on the real axis by the maximum principle applied to $1/\pc$, which is holomorphic in $\Cm$, continuous on $\overline{\Cm}$ and tends to $0$ at infinity. For the second we checked the values on a grid of the half-plane $\{\vert\Re\vt\vert\le8,\ 0<-\Im\vt\le4\}$, where the ratio is larger than on the real axis. 

\section{Cauchy transforms in the closed lower half-plane}\label{AppCauchy}

We collect the elementary facts on the Cauchy transform \eqref{DefCauchy} which are used throughout. They can be found in \cite[Lemmas C.1 and C.2]{BGHP}, to which we refer for the proofs; the uniform continuity up to the boundary is the Plemelj--Privalov theorem \cite{Muskhelishvili}.

\begin{lemma}\label{LemCauchyBound}
Let $f\in L^1\cap C^{0,\gamma}(\R)$ for some $\gamma\in(0,1]$. Then $\cC f$ is holomorphic in $\Cm$, extends continuously to $\overline{\Cm}$ with the Plemelj boundary values \eqref{DefCauchy}, and for every $\rho>0$,
\begin{equation}\label{ElemBound}
\sup_{\Im\theta\le0}\vert\cC f(\theta)\vert\le\frac{2\rho^\gamma}{\gamma}\Vert f\Vert_{\dot C^{0,\gamma}}+\pi\Vert f\Vert_{L^\infty}+\rho^{-1}\Vert f\Vert_{L^1},\qquad\sup_{\Cm}\vert\cC f\vert=\sup_\R\vert\cC f\vert .
\end{equation}
The modulus of continuity of $\cC f$ on $\overline{\Cm}$ depends only on $\Vert f\Vert_{C^{0,\gamma}}$ and $\Vert f\Vert_{L^1}$. 

The same holds for $f\in(L^1+L^2)\cap C^{0,\gamma}$, the term $\rho^{-1}\Vert f\Vert_{L^1}$ being replaced by $\rho^{-1}\Vert f_1\Vert_{L^1}+(2/\rho)^{1/2}\Vert f_2\Vert_{L^2}$ for a decomposition $f=f_1+f_2$.
\end{lemma}

For functions $g$ defined on $(0,\infty)$ we use the even and odd Cauchy transforms
\begin{equation}\label{DefEK}
\cE g(\alpha):=\int_0^\infty\frac{2\alpha}{\alpha^2-u^2}\,g(u)\,du=\cC[g_e](\alpha),\quad\cK g(\alpha):=\int_0^\infty\frac{2u}{\alpha^2-u^2}\,g(u)\,du=\cC[g_o](\alpha),\quad\Im\alpha<0,
\end{equation}
where $g_e(u)=g(\vert u\vert)$ and $g_o(u)=\sgn(u)g(\vert u\vert)$, and the norms
\begin{equation}\label{DefNormN}
N(g):=\Vert g\Vert_{L^1(0,\infty)}+\Vert g\Vert_{L^\infty}+\Vert ug\Vert_{L^\infty}+\Vert(1+u^2)\partial_ug\Vert_{L^\infty},\quad N_j(g):=N(g)+\Vert u^{-j}g\Vert_{L^\infty(0,1)},\quad j=1,2 .
\end{equation}
In this paper the functions $g$ are Lipschitz on $(0,\infty)$ but not necessarily $C^1$ (the weights have a corner at the frequency of the bottom of the well), and the derivative bounds are understood almost everywhere. The proofs in \cite{BGHP} only use the Lipschitz, or H\"older, bounds which follow from them (for instance $N_2(g)<\infty$ gives $u^{-1}g\in C^{0,1/2}$ near $0$, which is what Lemma~\ref{LemCauchyBound} requires).

\begin{lemma}\label{LemCauchyHalfPlane}
Let $g:(0,\infty)\to\C$ be Lipschitz with $N(g)<\infty$ and $ug\in L^2(1,\infty)$ (the latter only serves to define $\cC[ug_o]$ in \eqref{CauchyShift}). Then $\cE g$ is holomorphic in $\Cm$, continuous on $\overline{\Cm}$, with boundary values 
$$
\cE g(x-i0)=\pv\!\int_0^\infty\frac{2x}{x^2-u^2}g(u)du+i\pi g(\vert x\vert).
$$
If $N_1(g)<\infty$ (so that $g(0^+)=0$ and $g_o$ is continuous), the same holds for $\cK g$, with boundary values 
$$
\cK g(x-i0)=\pv\!\int_0^\infty\frac{2u}{x^2-u^2}g(u)du+i\pi\sgn(x)g(\vert x\vert).
$$ 
For $\Im\alpha\le0$,
\begin{equation}\label{CauchyHalfPlaneBounds}
\begin{gathered}
\vert\cE g(\alpha)\vert\lesssim N(g)\min\{1,\vert\alpha\vert^{-1}\},\qquad
\vert\cE g(\alpha)\vert\lesssim N_2(g)\min\{\vert\alpha\vert,\vert\alpha\vert^{-1}\}\ \text{ if }N_2(g)<\infty,\\
\vert\cK g(\alpha)\vert\lesssim N_1(g)\min\{1,\vert\alpha\vert^{-1}\}\ \text{ if }N_1(g)<\infty .
\end{gathered}
\end{equation}
Moreover, for $h\in L^1(\R)$ with $uh\in L^1+L^2$, and for $h$ even and continuous with $h(0)=0$ and $u^{-1}h\in L^1$ (so that $\cC[h](0)=0$),
\begin{equation}\label{CauchyShift}
\alpha\,\cC[h](\alpha)=\int_\R h\,du+\cC[uh](\alpha),\qquad\frac{\cC[h](\alpha)}{\alpha}=\cC[u^{-1}h](\alpha),\qquad\Im\alpha<0 .
\end{equation}
\end{lemma}

In particular, by \eqref{CauchyShift}, 
$$
\int_0^\infty\frac{2\alpha^2}{\alpha^2-u^2}g(u)du=\alpha\,\cE g(\alpha)=2\int_0^\infty g+\cK[ug](\alpha)
$$ 
and 
$$
\int_0^\infty\frac{2g(u)}{\alpha^2-u^2}du=\alpha^{-1}\cE g(\alpha)=\cC[u^{-1}g_e](\alpha)=\cK[u^{-1}g](\alpha),
$$
which are the forms in which the universal functions \eqref{DefUniversalIntro} appear.

Finally, we use the following elementary computation: for $\Im\alpha<0$,
\begin{equation}\label{ElementaryIntegral}
\int_0^\infty\frac{\alpha^2}{\alpha^2-u^2}\,du=\frac{i\pi}2\,\alpha,\qquad
\int_0^R\frac{u^2}{\alpha^2-u^2}du=\frac{i\pi}2\alpha-R+o(1)
\end{equation}
as $R\to\infty$. Note that the first integral is absolutely convergent, and the identity follows from 
$$
\frac{\alpha}{\alpha^2-u^2}=\frac12\Bigl[\frac1{\alpha-u}+\frac1{\alpha+u}\Bigr],
\qquad
\lim_{R\to\infty}\int_{-R}^R\frac{du}{\alpha-u}=i\pi
$$ 
for $\Im\alpha<0$.

We also record two elementary identities. First, if $f\in L^1\cap C^{0,1}(\R)$ is real and odd, the substitution $u\mapsto-u$ gives
\begin{equation}\label{OddSymmetry}
\overline{\cC f(\theta)}=\cC f(-\bar\theta)\quad(\Im\theta\le0),\qquad\cC f(-i\beta)=-\int_\R\frac{u\,f(u)}{\beta^2+u^2}\,du\in\R\quad(\beta\ge0).
\end{equation}
Second, for every $f\in L^1\cap C^{0,1}(\R)$ and $\Im\alpha<0$,
\begin{equation}\label{CauchyDivision}
\cC f(\alpha)-\cC f(0)=\alpha\,\cC[f^\flat](\alpha),\qquad f^\flat(u):=\frac{f(u)-f(0)}u,
\end{equation}
where $\cC f(0)$ is the boundary value \eqref{DefCauchy}: $\cC f(0)=i\pi f(0)$ if $f$ is even, and $\cC f(0)=-\int_\R f(u)u^{-1}du$ if $f(0)=0$ (for even $f$ with $f(0)=0$ this is the second identity in \eqref{CauchyShift}). Indeed, $f^\flat\in L^\infty\cap(L^1+L^2)$, and by \eqref{DefCauchy},
$$
\cC f(\alpha)-\cC f(0)=\pv\!\!\int_\R f(u)\Big[\frac1{\alpha-u}+\frac1u\Big]du-i\pi f(0)=\alpha\,\cC[f^\flat](\alpha)+f(0)\Big[\pv\!\!\int_\R\frac{\alpha\,du}{u(\alpha-u)}-i\pi\Big],
$$
and the last bracket vanishes, since $\frac{\alpha}{u(\alpha-u)}=\frac1u+\frac1{\alpha-u}$ and $\lim_{R\to\infty}\int_{-R}^R\frac{du}{\alpha-u}=i\pi$.
\section{Examples}\label{AppExamples}

We give explicit germs and branches of steady states illustrating the two halves of the alternative of Theorem~\ref{ThmMain} in each model. Recall that $\sigma=-1$ is the attractive (ferromagnetic) HMF model and $\sigma=+1$ the first-harmonic truncation of the repulsive Vlasov-Poisson system  (it is also the antiferromagnetic HMF model, whose inhomogeneous ``bicluster'' states are studied in \cite{BDR01,LFR02}).

\subsection{The Maxwell--Boltzmann branch of the attractive model}\label{SecMB}
Let $\sigma=-1$, $\beta>0$, and consider the magnetized Maxwell--Boltzmann states \cite{AntRuf,CDFR,FHR21}
\begin{equation}\label{MBstates}
\mu_S=\alpha\,e^{-\beta\HH_\eps},\qquad F(e)=\alpha e^{-\beta e},\qquad G[F](y)=\alpha\sqrt{2\pi/\beta}\,e^{\beta y}.
\end{equation}
Since 
$$
\frac1\pi\int_\T e^{z\cos x}\cos x\,dx=2I_1(z),
$$
where $I_n$ denotes the modified Bessel functions, the self-consistency relation \eqref{SC} becomes 
$$
\eps=2\alpha\sqrt{2\pi/\beta}\,e^{\beta\eps}I_1(\beta\eps),
$$
that is, every $\eps>0$ is the magnetization of exactly one state of the family, with
\begin{equation}\label{MBbranch}
\alpha(\eps)=\frac{\eps}{2\sqrt{2\pi/\beta}\,e^{\beta\eps}I_1(\beta\eps)}\ \longrightarrow\ \alpha_0:=\frac1{\sqrt{2\pi\beta}}\qquad(\eps\to0).
\end{equation}
 The limit $\mu_0=\alpha_0e^{-\beta v^2/2}$ is the Maxwellian of mass $\iint\mu_0=2\pi/\beta$, which is exactly marginal: $\sigma\int F_0'(v^2/2)dv=\beta\alpha_0\sqrt{2\pi/\beta}=1$. In the normalization of \cite{FHR21} (mass $1$ on the normalized torus), this is the Maxwellian at the critical temperature of the HMF model, $\beta_c=2$, below which the homogeneous state is unstable and the magnetized states exist \cite{AntRuf,CDFR}.
 
 The germ satisfies \ref{G1}--\ref{G4}: $F_0'(0)=-\beta\alpha_0\ne0$, and 
 $$
 \HM_{-1}[\mu_0](\theta)=1-\beta\alpha_0\int_\R ve^{-\beta v^2/2}(v+\theta)^{-1}dv
 $$ 
 is, up to normalization, the classical plasma dispersion function, whose only real zero is $\theta=0$ \cite{Pe}. 
 
 Since $F_0'<0$ on $[0,\infty)$ and $\sigma F_0'(0)>0$, Corollary~\ref{CorSign}(iii) gives $N=0$: the small magnetized Maxwell--Boltzmann states are linearly stable up to modulation. The expansions of Lemma~\ref{LemBox} can be checked by hand on this branch: with $z=\beta\eps$,
\begin{equation}\label{MBexpansions}
\HM_{-1}[\mu_F](0)=1-\frac{z}{2e^zI_1(z)}=z+O(z^2),\qquad\Lambda_F=2-\frac{zI_0(z)}{I_1(z)}=-\frac{z^2}4+O(z^4),
\end{equation}
by \eqref{DerivativesG} and 
$$
\frac1\pi\int_\T e^{z\cos x}\cos^2x\,dx=2[I_0(z)-I_1(z)/z].
$$
The whole branch is in fact stable up to modulation, for every $\eps>0$: $F$ is decreasing, so Theorem~\ref{ThmMonotone} applies, and $\dc(0)>0$ is \cite[Proposition 6.5]{FHR21}.

We used this branch (with $\beta=1$) to validate numerically the two-scale expansion of Section~\ref{SecSmall}. First, the Goldstone identity \eqref{GoldstoneIdentity} holds to machine precision. Second, the static constant $\dc(0)$ of \eqref{StaticValues}, computed from the orbit integrals, compares with its leading term $\kappa\sigma\sqrt\eps F'(0)=\kappa\sqrt\eps\,\beta\alpha(\eps)$ as follows:
\[
\begin{array}{c|ccc}
\eps&0.0025&0.01&0.04\\\hline
\dc(0)&0.03283&0.06569&0.13156\\
\kappa\sqrt\eps\,\beta\alpha(\eps)&0.03274&0.06499&0.12611
\end{array}
\]
the difference ($0.00009$, $0.00070$, $0.00545$) being in fact $\approx0.7\,\eps^{3/2}$, within the $O(\eps)$ of Proposition~\ref{PropTwoScale}(iii). 

\begin{figure}[ht]
\centering
\includegraphics[width=\textwidth]{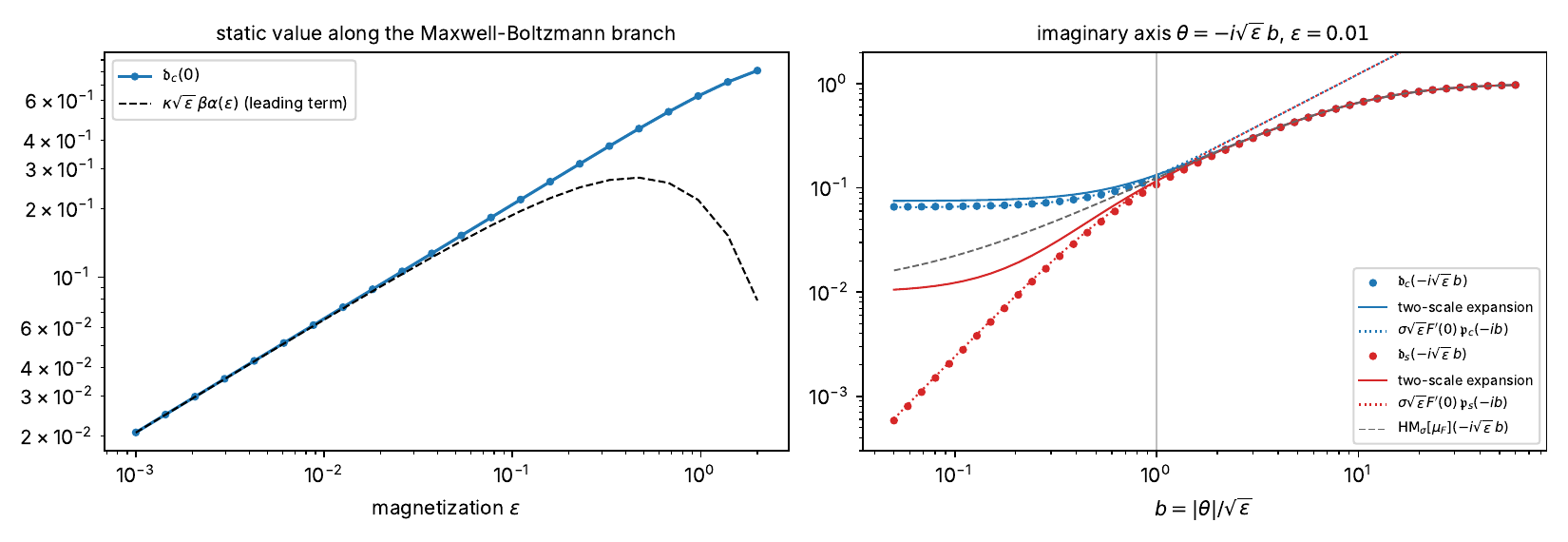}
\caption{The Maxwell-Boltzmann branch, $\beta=1$. Left: the static value $\dc(0)$, which is positive on the whole branch, and its leading term for small $\eps$. Right: $\dc$ and $\ds$ on the imaginary axis for $\eps=0.01$ (dots), the two-scale expansion \eqref{TwoScaleUniformBis} (solid), the trapping-scale form \eqref{SoftForm} (dotted) and the dielectric function of the free part (dashed). The trapping-scale form is accurate for $\vert\theta\vert\lesssim\sqrt\eps$, where $\ds$ vanishes quadratically while $\dc$ tends to $\dc(0)>0$; for $\vert\theta\vert\gg\sqrt\eps$ both functions follow $\HM_\sigma[\mu_F]$.}
\label{FigMB}
\end{figure}

Figure~\ref{FigMB} shows the static value along the branch and the dispersion functions on the imaginary axis; there the error of the two-scale expansion \eqref{TwoScaleUniformBis} is at most $0.01=\eps$ for $\eps=0.01$.

\subsection{Stable germs of the repulsive model: the double Poisson family}\label{SecDoublePoisson}
Let $\sigma=+1$. 
Following \cite[Appendix B]{BGHP}, we consider the combination of the first two Poisson kernels
\begin{equation}\label{DoublePoisson}
\mu_\alpha(v)=\frac1{\pi(1-\alpha)}\,\frac{1-2\alpha+v^2}{(1+v^2)^2},\qquad F(e,\alpha)=\frac1{\pi(1-\alpha)}\,\frac{1-2\alpha+2e}{(1+2e)^2},\qquad\frac14<\alpha\le\frac12,
\end{equation}
for which $F(\cdot,\alpha)\ge0$, $\partial_eF(0,\alpha)=\frac{2(4\alpha-1)}{\pi(1-\alpha)}>0$, and $\partial_eF(\cdot,\alpha)$ changes sign exactly once on $(0,\infty)$, at $e_1=2\alpha-\frac12$ (a dimple at $v=0$ between two humps; for $\alpha=\frac12$ the profile vanishes at $v=0$). The dielectric function is explicit \cite[Appendix B.1]{BGHP}: with $z=1+i\theta$,
\begin{equation}\label{DoublePoissonHM}
\HM_{+1}[\mu_\alpha](\theta)=1-\frac1{(\theta-i)^2}-\frac{2i\alpha}{(1-\alpha)(\theta-i)^3}=\frac{Q_\alpha(z)}{z^3},\qquad Q_\alpha(z)=z^3+z-\frac{2\alpha}{1-\alpha},
\end{equation}
so that $\HM_{+1}[\mu_\alpha](0)=\frac{2-4\alpha}{1-\alpha}$ vanishes exactly for $\alpha=\frac12$. 

There is no scaling symmetry in \eqref{VHMF}, but the velocity rescaling $\mu_\lambda(v):=\lambda\mu(\lambda v)$ acts on the dielectric function by 
$$
\HM_\sigma[\mu_\lambda](\theta)=1-\lambda^2+\lambda^2\HM_\sigma[\mu](\lambda\theta),
$$
so that $\mu_{\alpha,\lambda}$ is marginal if and only if $\lambda^2=\frac{1-\alpha}{3\alpha-1}$, which is possible for $\frac13<\alpha\le\frac12$.

The zeros of $\HM_{+1}[\mu_{\alpha,\lambda}]$ are then the $\theta$ with $\HM_{+1}[\mu_\alpha](\lambda\theta)=\HM_{+1}[\mu_\alpha](0)$, i.e.\ with $z=1+i\lambda\theta$ a root of the cubic 
$$
z^3+\frac{1-\alpha}{3\alpha-1}z-\frac{2\alpha}{3\alpha-1},
$$
whose roots are $z=1$ and two conjugate roots with real part $-\frac12$; since $\Re z=1-\lambda\Im\theta$, the only zero in $\overline{\Cm}$ is $\theta=0$. 

Hence, for every $\alpha\in(\frac13,\frac12]$, $\mu_{\alpha,\lambda}$ is a germ with $\sigma F_0'(0)>0$ and $N=0$ (\ref{G3} and \ref{G4} hold, the profile decaying exactly like $\langle e\rangle^{-1}$, the slowest decay allowed by \eqref{DefEDnorm}): all the small steady states of \eqref{VHMF} with $\sigma=+1$ bifurcating from it are linearly stable up to modulation, although the germ has a dimple at $v=0$. This is the situation of \cite[Appendix B.1]{BGHP}, where the two-stream profiles of \cite[Appendix B.3]{BGHP} give further examples of the same kind.

\subsection{Unstable germs}\label{SecUnstableGerms}
By Corollary~\ref{CorSign}(i), every germ with $\sigma F_0'(0)<0$ is unstable, with an odd number of zeros in $\Cm$, and so are all the small steady states near it. In the repulsive model this means a maximum of the profile at $v=0$ together with enough positive slope elsewhere for the marginality $\int F_0'(v^2/2)dv=1$ to hold like a bump-on-tail profile. 

For instance, with $\mathcal N(v;m,s)=e^{-(v-m)^2/(2s^2)}$,
\begin{equation}\label{BumpOnTail}
\mu_0(v)=a\,\mathcal N(v;0,1)+b\big[\mathcal N(v;u,s)+\mathcal N(v;-u,s)\big],\qquad(b,u,s)=(3,\tfrac32,\tfrac3{10}),
\end{equation}
is marginal for $a=a_*\approx0.526$ (the marginality integral is affine in $a$), has $F_0'(0)=\mu_0''(0)\approx-0.52<0$, and its Nyquist curve $x\mapsto\HM_{+1}[\mu_0](x-i0)$ winds once around the origin: $N=1$, the zero lying on the negative imaginary axis, where $\HM_{+1}[\mu_0](-i\beta)$ changes sign once. 

In the attractive model, $\sigma F_0'(0)<0$ means a dimple at $v=0$, as for a symmetric two-stream profile
\begin{equation}\label{AttractiveDimple}
\mu_0(v)=\frac a2\big[\mathcal N(v;u,1)+\mathcal N(v;-u,1)\big],\qquad u=\tfrac65>1,
\end{equation}
marginal for $a=a_*\approx4.57$, with $F_0'(0)\approx0.98>0$ and $N=1$. 

In both cases the instability of the small waves is inherited from the germ (the zero $\theta_*=-i\beta_*$ of the dielectric function, a non-oscillatory growing mode), as described in Theorem~\ref{ThmMain}\ref{I}, and it is not produced by the trapped particles.

Finally, as in \cite[Appendix B.4]{BGHP}, one can build germs with $\sigma F_0'(0)>0$ and $N=2$ by adding two symmetric bumps in the tails of a stable profile, so that the dimple criterion of Corollary~\ref{CorSign} is not a characterization of stability: the condition \eqref{SCcond} is. 

In the attractive model this already happens with two sign changes of $F_0'$, which is why Corollary~\ref{CorSign}(iii) is not symmetric in $\sigma$. The profile \eqref{BumpOnTail} with $\sigma=-1$ and $(b,u,s)=(\frac3{10},3,\frac3{10})$ is marginal for $a=a_*\approx0.4196$, is decreasing near $v=0$ ($F_0'(0)\approx-0.42<0$, so that $\sigma F_0'(0)>0$), has exactly two sign changes of $F_0'$ (at the two bumps), and its Nyquist curve winds twice around the origin.
Thus, $N=2$, with the conjugate pair of zeros $\theta_*\approx\pm2.981-0.203\,i$, and the small magnetized states near it are unstable with an \emph{oscillatory} growing mode, $\lambda\approx0.203\pm2.981\,i$.

\end{document}